\documentclass[11pt,reqno]{amsart}
\usepackage{amsmath,amssymb,amsthm}
\usepackage[margin=2.7cm]{geometry}
\usepackage{microtype}
\usepackage[colorlinks=true,linkcolor=blue,citecolor=red,urlcolor=blue!69!black]{hyperref}

\newtheorem{theorem}{Theorem}[section]
\newtheorem{lemma}[theorem]{Lemma}
\newtheorem{proposition}[theorem]{Proposition}
\newtheorem{corollary}[theorem]{Corollary}
\theoremstyle{definition}
\newtheorem{definition}[theorem]{Definition}
\newtheorem{hypothesis}[theorem]{Hypothesis}
\theoremstyle{remark}
\newtheorem{remark}[theorem]{Remark}

\numberwithin{equation}{section}

\newcommand{\R}{\mathbb{R}}
\newcommand{\PV}{\mathrm{P.V.}}
\newcommand{\sgn}{\operatorname{sgn}}
\newcommand{\Lc}{\mathcal L_c}

\title[Traveling waves for a mixed local and non-local monostable equation]{Traveling waves for a mixed local and non-local reaction-diffusion equation with a degenerate monostable nonlinearity of power type}

\author{Bego\~na Barrios}
\address{Departamento de An\'alisis Matem\'atico, Universidad de La Laguna, C/.~Astrof\'isico Francisco S\'anchez s/n, 38200 La Laguna, Tenerife, Spain}
\email{bbarrios@ull.edu.es}
\author{Bryan Pichucho}
\address{Departamento de Matem\'atica, Universidad T\'ecnica Federico Santa Mar\'ia, Avenida Espa\~na 1680, Valpara\'iso, Chile}
\email{bpichucho@usm.cl}
\author{Alexander Quaas}
\address{Departamento de Matem\'atica, Universidad T\'ecnica Federico Santa Mar\'ia, Avenida Espa\~na 1680, Valpara\'iso, Chile}
\email{alexander.quaas@usm.cl}


\begin{document}

\begin{abstract}
We study traveling fronts of $-u''+(-\Delta)^su+c\,u'=f(u)$ in $\R$, with $u(-\infty)=0$ and $u(+\infty)=1$, where $s\in(0,1)$ and $f$ is a monostable nonlinearity with $A_1u^p\le f(u)\le A_2u^p$ near $u=0$, for some $p>1$. We prove that fronts exist if and only if $p>2$ and $s\ge s(p):=\frac{p}{2(p-1)}$, the threshold found by Gui and Huan for the fractional Laplacian, and that outside this range there is no solution with these limits and values in $[0,1]$, monotone or not. In this range the set of speeds is a half-line $[c^*,\infty)$, and every front of speed $c$ has an algebraic tail at $-\infty$, with $\liminf_{x\to-\infty}|x|^{2s-1}u(x)\ge c_{1,s}/(2s(2s-1)c)$. For $s>s(p)$, every front either decays like $|x|^{1-2s}$ or decays more slowly than every power $|x|^{-q}$ with $q>\frac1{p-1}$, and, under an additional assumption on $f'$ near $0$, every front of speed $c>c^*$ is of the second kind. When $f(u)\sim Au^p$, for every front $u$ there is $\beta\in\{2s-1,\frac1{p-1}\}$ such that $|x|^\beta u(x)$ has a positive limit at $-\infty$, which takes at most two values for each speed. For $-a\,u''+b(-\Delta)^su$ the minimal speed is comparable to $\max\{a^{1/2},b^{1/(2s)}\}$, and, as $ba^{-s}\to0$, the minimal speed divided by $a^{1/2}$ converges to the minimal speed of the local equation, while the tails remain algebraic. The main tool is an explicit primitive of the one-dimensional fractional Laplacian, which gives a local gradient bound for the mixed operator and an integrated form of the equation.
\end{abstract}

\maketitle

\section{Introduction}

Reaction-diffusion equations of Fisher--KPP type, introduced in \cite{Fisher,KPP}, describe the invasion of an unstable state by a stable one. For
\begin{equation*}
u_t-\Delta u=f(u) \quad \text{in } (0,\infty)\times\R^N
\end{equation*}
with $0<f(u)\le f'(0)u$ in $(0,1)$, there are planar fronts of every speed $c\ge c^*:=2\sqrt{f'(0)}$ and of no smaller speed, and compactly supported data spread at the speed $c^*$ \cite{AW1,AW2}. The sliding method of Berestycki and Nirenberg \cite{BN91,BN} gives the uniqueness of fronts up to translation. For convolution operators whose kernel has exponential moments, fronts with a minimal speed still exist for monostable reactions, including those with $f'(0)=0$ \cite{CD}, and their uniqueness is studied in \cite{CC,Coville}. In all these settings exponential functions provide the barriers.

For the fractional Laplacian $(-\Delta)^s$, $s\in(0,1)$, the kernel $|z|^{-N-2s}$ has no exponential moments. When $f'(0)>0$, the equation $u_t+(-\Delta)^su=f(u)$ has no traveling wave, and its level sets move exponentially fast \cite{CR}. Fronts of finite speed reappear when the reaction is weaker near $0$. For ignition nonlinearities, Mellet, Roquejoffre and Sire \cite{MRS} constructed fronts with power decay for $s\in(\frac12,1)$. For $f(u)\approx u^p$ near $0$, Gui and Huan \cite{GH} proved that fronts exist exactly when $p>2$ and
\begin{equation}\label{eq:sp-intro}
s\ge s(p):=\frac{p}{2(p-1)},
\end{equation}
that outside this range there is no monotone solution with limits $0$ and $1$, and they studied the power decay of the fronts at $\pm\infty$, see \cite[Theorem~1.3]{GH}. Outside this range the level sets of the Cauchy problem accelerate, with algebraic bounds in \cite{CGZ} and the sharp exponent in \cite{BCL}. For $(-\Delta)^s$, Fuentealba and Quaas \cite{FQ} proved that the minimal speed is attained, so that the set of speeds is a half-line, and they obtained decay estimates, the uniqueness of the fast fronts and nonexistence results for monotone fronts, see the comparison after Corollary \ref{cor:model}. Their approach is based on an integral identity for monotone fronts \cite[Lemma~3.4]{FQ}, of which Lemma \ref{lem:integrated} below is a version for the mixed operator. Bouin and Coville \cite{BC} constructed monostable fronts, given a super-solution, for pure jump operators with diffuse L\'evy measures, a class which does not contain $-\Delta+(-\Delta)^s$. For convolution operators with heavy tails, Alfaro and Coville \cite{AC} determined, according to the tail of the kernel and the degeneracy of the reaction, whether the level sets of the Cauchy problem accelerate, and in their proofs a viscous term $\varepsilon u''$ is added to the equation; see also \cite{CDM}.

The mixed operator $-a\Delta+b(-\Delta)^s$, $a,b>0$, describes a population which moves by Brownian motion and, from time to time, performs long jumps \cite{DV}. Regularity, maximum principles and spectral inequalities for it were obtained in \cite{BDVV1,BDVV2,SVWZ1,SVWZ2}, and parabolic problems, the Harnack inequality and the principal eigenvalue with a drift were studied in \cite{BPV,SV,CEF}, see also \cite{DSVZ}. In \cite{BPQ} we proved that, for a concave reaction with $f'(0)>0$, the equation
\begin{equation}\label{eq:mixed-parabolic}
u_t-\Delta u+(-\Delta)^su=f(u) \quad \text{in } (0,\infty)\times\R^N
\end{equation}
has no traveling wave and that its level sets spread exponentially fast.

Our purpose here is to study the fronts of
\begin{equation}\label{eq:mixed-parabolic-ab}
u_t-u_{xx}+(-\Delta)^su=f(u) \quad \text{in } (0,\infty)\times\R
\end{equation}
when the reaction is degenerate at the unstable state, to identify the exact range of parameters in which they exist, and to describe their speeds and their tails. The operator $-\varepsilon\partial_{xx}+(-\Delta)^s$, with $\varepsilon>0$ small, was used in the preprint \cite{FQa}, of which \cite{FQ} is a revised version, as a vanishing viscosity approximation of $(-\Delta)^s$. Two claims of \cite{FQa} are withdrawn in \cite{FQ}: the uniqueness up to translation of the fronts of every speed, and the bound $C^{-1}|x|^{1-2s}\le u(x)\le C|x|^{1-2s}$ at $-\infty$ for all the fronts, whose upper half also fails for the mixed operator under Hypothesis \ref{hyp:fprime} below, by Corollary \ref{cor:fast}. Here the local term is part of the model, with a fixed coefficient. We look for solutions $u(t,x)=U(x+ct)$ of \eqref{eq:mixed-parabolic-ab}, and we write $u$ for $U$. For $c\in\R$ we set
\begin{equation*}
\Lc u:=-u''+(-\Delta)^su+c\,u',
\end{equation*}
so that the profile solves
\begin{equation*}\label{eq:Pc}\tag{$P_c$}
\Lc u=f(u) \quad \text{in } \R, \qquad u(-\infty)=0, \qquad u(+\infty)=1.
\end{equation*}
For a bounded measurable function $u$ which is of class $C^2$ in a neighborhood of $x$,
\begin{equation}\label{eq:frac-lap}
(-\Delta)^su(x):=c_{1,s}\,\PV\int_\R\frac{u(x)-u(y)}{|x-y|^{1+2s}}\,dy,
\end{equation}
where
\begin{equation*}
c_{1,s}:=\Bigl(\int_\R\frac{1-\cos t}{|t|^{1+2s}}\,dt\Bigr)^{-1}
\end{equation*}
is the normalization constant for which the symbol of $(-\Delta)^s$ is $|\xi|^{2s}$, see \cite[Section~3]{DPV}. The principal value exists, and $(-\Delta)^su$ is continuous on every open set where $u$ is of class $C^2$, see Lemma \ref{lem:pv}. Without the term $-u''$, problem \eqref{eq:Pc} is the one studied in \cite{GH}.

\medskip\noindent\textit{General coefficients.} More generally, one may consider the equation $u_t-a\,u_{xx}+b(-\Delta)^su=f(u)$ with $a,b>0$, whose fronts solve
\begin{equation*}\label{eq:Pab}\tag{$P^{a,b}_c$}
\mathcal L^{a,b}_cu:=-a\,u''+b(-\Delta)^su+c\,u'=f(u) \quad \text{in } \R, \qquad u(-\infty)=0, \qquad u(+\infty)=1.
\end{equation*}
The results of Sections \ref{sec:prelim}--\ref{sec:speeds-tails} hold for \eqref{eq:Pab} with the same proofs, once the local terms are multiplied by $a$ and the non-local terms by $b$, and with constants depending also on $a$ and $b$ (Remark \ref{rem:general-coefficients}). We take $a=b=1$, except in Section \ref{sec:vanishing}.
\medskip

We assume that the reaction is monostable and vanishes at the unstable state faster than linearly.

\begin{hypothesis}\label{hyp:f}
The function $f$ belongs to $C^1(\R)$, and there are $\theta\in(0,1)$, $p>1$ and $A_1,A_2>0$ such that
\begin{align}
f(\tau)&>0=f(0)=f(1), \quad \tau\in(0,1), \label{eq:hyp-sign}\\
f'(1)&<0, \label{eq:hyp-fprime}\\
A_1\tau^p&\le f(\tau)\le A_2\tau^p, \quad \tau\in[0,\theta]. \label{eq:hyp-power}
\end{align}
\end{hypothesis}

This is the hypothesis of Gui and Huan \cite{GH}, restricted to $p>1$, without their condition $f'(\tau)\ge A_1\tau^{p-1}$ near $0$, which is also assumed in the existence results of \cite{FQ} and is not needed here. Since $p>1$, $f'(0)=0$, and the KPP case of \cite{BPQ} is excluded; the case $p=1$ is discussed in Proposition \ref{prop:p-one}. A model nonlinearity is $f(\tau)=(\tau^+)^p(1-\tau)$.

Since $p>1$, the number $s(p)$ in \eqref{eq:sp-intro} satisfies $s(p)>\frac12$, and $s(p)<1$ if and only if $p>2$. For $p>1$ we write
\begin{equation*}
\gamma:=\frac1{p-1}.
\end{equation*}
For $s\in(\frac12,1)$ the three inequalities
\begin{equation}\label{eq:equiv-sp}
(2s-1)p\ge2s, \qquad 2s-1\ge\gamma, \qquad s\ge s(p)
\end{equation}
are equivalent, since each of them is equivalent to $2s(p-1)\ge p$, and the same holds with strict inequalities.

\begin{definition}\label{def:front}
Let $c\in\R$ and $g\in C(\R)$. A \emph{front} of speed $c$ of the equation $\Lc u=g(u)$ is a nondecreasing function $u\in C^2(\R)$ with $0\le u\le1$, $u(-\infty)=0$ and $u(+\infty)=1$, which satisfies $\Lc u=g(u)$ pointwise in $\R$. A front of \eqref{eq:Pc} is a front for $g=f$.
\end{definition}

\begin{remark}\label{rem:monotone}
Monotonicity is part of Definition~\ref{def:front}. Nonexistence in Theorem~\ref{thm:main}(a)(ii) and (b) does not need it, and holds for every solution with values in $[0,1]$ and limits $0$ and $1$. We do not know whether for $c\ge c^*$ every solution with these limits is monotone. For $(-\Delta)^s$, under Hypothesis \ref{hyp:fprime} below, solutions of positive speed with values in $[0,1]$, limits $0$ and $1$, and $u(x)=O(|x|^{-q})$ at $-\infty$ for some $q>\gamma$ are monotone \cite[Proposition~5.3]{FQ}, by the weighted sliding argument of \cite[Proposition~5.1]{FQ} (see Proposition \ref{prop:weighted-sliding}), and we expect the same for the mixed operator.
\end{remark}

For $s\in(\frac12,1)$ and $c>0$ we set
\begin{equation*}
K_s:=\frac{c_{1,s}}{2s(2s-1)},\qquad \kappa(c):=\frac{K_s}c.
\end{equation*}

Our main result reads as follows.

\begin{theorem}\label{thm:main}
Assume Hypothesis \ref{hyp:f}.
\begin{enumerate}
\item[(a)] Let $p>2$ and $s\in[s(p),1)$. Then there is $c^*>0$, depending on $s$ and $f$, with the following properties.
\begin{enumerate}
\item[(i)] For every $c\ge c^*$, problem \eqref{eq:Pc} has a front.
\item[(ii)] For $c<c^*$, problem \eqref{eq:Pc} has no front. More precisely, every nondecreasing solution $u\in C^2(\R)$ of $\Lc u=f(u)$ in $\R$ with values in $[0,1]$ is one of the constants $0$ and $1$, and no solution $u\in C^2(\R)$ with values in $[0,1]$, monotone or not, has the limits $u(-\infty)=0$ and $u(+\infty)=1$.
\item[(iii)] Every front $u$ of \eqref{eq:Pc}, of any speed $c$, satisfies
\begin{equation*}
\liminf_{x\to-\infty}|x|^{2s-1}u(x)\ge\kappa(c),
\end{equation*}
and there are $C_u,\bar C_u>0$, depending on $u$, such that
\begin{equation*}
C_u|x|^{-(2s-1)}\le u(x)\le \bar C_u|x|^{-\gamma}, \qquad x\le-1.
\end{equation*}
Moreover $0<u'\le c\,u$ in $\R$.
\end{enumerate}
\item[(b)] If $p\le2$, or if $p>2$ and $s\in(0,s(p))$, then for no $c\in\R$ does $\Lc u=f(u)$ have a solution $u\in C^2(\R)$ with values in $[0,1]$, $u(-\infty)=0$ and $u(+\infty)=1$, monotone or not.
\end{enumerate}
\end{theorem}

Thus the set of speeds of fronts is the half-line $[c^*,\infty)$. The range of parameters in which fronts exist is the same as for the fractional Laplacian \cite{GH}, and, by the comment after \eqref{eq:Pab}, it is the same for \eqref{eq:Pab} for every $a,b>0$. The Laplacian is of higher differential order, but it does not change the power tail of the kernel, which is what determines the threshold. Our next result gives more information on the speeds and on the tails, and it describes the transition to the local equation. In part (a) we also use the following hypothesis.

\begin{hypothesis}\label{hyp:fprime}
There is $A_3>0$ such that
\begin{equation}\label{eq:hyp-deriv-upper}
f'(\tau)\le A_3\tau^{p-1}, \quad \tau\in(0,\theta).
\end{equation}
\end{hypothesis}

For $s\in(s(p),1)$ we say that a front is \emph{fast} if $u(x)=O(|x|^{1-2s})$ as $x\to-\infty$, and \emph{slow} if
\begin{equation*}
\limsup_{x\to-\infty}|x|^qu(x)=+\infty\qquad\text{for every } q>\gamma.
\end{equation*}
Since $2s-1>\gamma$ by \eqref{eq:equiv-sp}, no front is both fast and slow. A slow front decays more slowly than any power $|x|^{-q}$ with $q>\gamma$, and in particular more slowly than a fast front.

\begin{theorem}\label{thm:further}
Assume Hypothesis \ref{hyp:f}, $p>2$ and $s\in[s(p),1)$.
\begin{enumerate}
\item[(a)] Let $s\in(s(p),1)$.
\begin{enumerate}
\item[(i)] Every front is fast or slow.
\item[(ii)] If Hypothesis \ref{hyp:fprime} holds and a fast front exists, then it has speed $c^*$, and every front of speed $c^*$ is a translate of it. Under Hypothesis \ref{hyp:fprime}, every front of speed $c>c^*$ is slow, and, since fronts of every speed $c\ge c^*$ exist by Theorem \ref{thm:main}(a)(i), slow fronts exist for every $c>c^*$.
\item[(iii)] Every fast front $u$ of speed $c$ satisfies $\lim_{x\to-\infty}|x|^{2s-1}u(x)=\kappa(c)$. If $f(\tau)/\tau^p\to A>0$ as $\tau\to0^+$, then every slow front $u$ of speed $c$ satisfies
\begin{equation*}
\lim_{x\to-\infty}|x|^{\gamma}u(x)=\Bigl(\frac c{(p-1)A}\Bigr)^{\gamma}.
\end{equation*}
\end{enumerate}
\item[(b)] Let $s=s(p)$ and $A:=\liminf_{\tau\to0^+}f(\tau)/\tau^p$.
\begin{enumerate}
\item[(i)] The minimal speed satisfies
\begin{equation*}
c^*\ge(p-1)\,(pA)^{\frac1p}\,c_{1,s}^{\frac{p-1}p}.
\end{equation*}
\item[(ii)] If $f(\tau)/\tau^p\to A$ as $\tau\to0^+$, then, for every front $u$ of speed $c$, the limit $\ell:=\lim_{x\to-\infty}|x|^{2s-1}u(x)$ exists, and it is a positive root of
\begin{equation}\label{eq:root-critical}
c\,\ell=(p-1)A\ell^p+K_s.
\end{equation}
\item[(iii)] Equation \eqref{eq:root-critical} has a positive root if and only if $c\ge(p-1)(pA)^{\frac1p}c_{1,s}^{\frac{p-1}p}$, and by (i) this holds for every front. The root is unique when equality holds. Otherwise there are exactly two roots $\ell_-<\ell_+$, and we do not know which of them is the limit in (ii). Moreover, every positive root $\ell$ satisfies
\begin{equation*}
\kappa(c)<\ell<\Bigl(\frac c{(p-1)A}\Bigr)^{\gamma}.
\end{equation*}
\end{enumerate}
\item[(c)] For $0<\sigma_1<\sigma_2<1$ and $m:=\min_{[\sigma_1,\sigma_2]}f$,
\begin{equation*}
c^*\ge\max\Bigl\{\Bigl(\int_0^1\frac{f(\tau)}{\tau}\,d\tau\Bigr)^{\frac12},\ \Bigl(K_s\,m^{2s-1}\,\frac{\sigma_2-\sigma_1}{\sigma_1}\Bigr)^{\frac1{2s}}\Bigr\}.
\end{equation*}
\item[(d)] For $a,b>0$, let $c^*(a,b)$ be the minimal speed of the fronts of \eqref{eq:Pab}, so that $c^*=c^*(1,1)$.
\begin{enumerate}
\item[(i)] There are $C_2\ge C_1>0$, depending only on $s$ and $f$, such that, for every $a,b>0$,
\begin{equation*}
C_1\max\{a^{\frac12},b^{\frac1{2s}}\}\le c^*(a,b)\le C_2\max\{a^{\frac12},b^{\frac1{2s}}\}.
\end{equation*}
\item[(ii)] $a^{-\frac12}c^*(a,b)\to c^*_{\mathrm{loc}}$ as $ba^{-s}\to0$, where $c^*_{\mathrm{loc}}$ is the minimal speed of the local equation $-u''+cu'=f(u)$.
\end{enumerate}
\end{enumerate}
\end{theorem}

For $s>s(p)$ and under Hypothesis \ref{hyp:fprime}, the exponent $\gamma$ in the upper bound of Theorem \ref{thm:main}(a)(iii) cannot be improved, and the lower bound is the decay of a fast front. For $s=s(p)$ the two exponents coincide, which is the decay stated in \cite[Theorem~1.3]{GH} for $(-\Delta)^s$; as observed in \cite[Remark~1.7]{FQ}, for $s>s(p)$ the upper half of that bound cannot hold for the fronts of speed $c>c^*$ under Hypothesis \ref{hyp:fprime}. For $\mathcal L^{a,b}_c$, the first bound in (c) becomes $(a\int_0^1f(\tau)\tau^{-1}d\tau)^{1/2}$, because it comes from the Laplacian, while in the other bounds and in the constants of the tails $c_{1,s}$ is replaced by $b\,c_{1,s}$. The limit $ba^{-s}\to0$ in (d) is singular: the speeds converge, but every front keeps an algebraic tail.

For the model nonlinearity the constants in Theorem \ref{thm:further} are explicit.

\begin{corollary}\label{cor:model}
Let $p>2$, $s\in[s(p),1)$ and $f(\tau):=(\tau^+)^p(1-\tau)$. Then $f$ satisfies Hypotheses \ref{hyp:f} and \ref{hyp:fprime}, and $f(\tau)/\tau^p\to1$ as $\tau\to0^+$. Moreover, with
\begin{equation*}
m_p:=\frac{p^p\,(p+2)}{\bigl(2(p+1)\bigr)^{p+1}},
\end{equation*}
the following hold.
\begin{enumerate}
\item[(i)] $\displaystyle c^*\ge\max\Bigl\{\frac1{\sqrt{p(p+1)}},\ \bigl(K_s\,m_p^{2s-1}\bigr)^{\frac1{2s}}\Bigr\}$, \ and $\displaystyle c^*_{\mathrm{loc}}\ge\frac1{\sqrt{p(p+1)}}$.
\item[(ii)] If $s=s(p)$, then $c^*\ge(p-1)\,p^{\frac1p}\,c_{1,s}^{\frac{p-1}p}$.
\item[(iii)] If $s>s(p)$, then for every $c>c^*$ there is a front of speed $c$, and every front of speed $c>c^*$ satisfies $\displaystyle\lim_{x\to-\infty}|x|^{\gamma}u(x)=\Bigl(\frac c{p-1}\Bigr)^{\gamma}$.
\end{enumerate}
\end{corollary}

Let us compare these results with the literature. For $(-\Delta)^s$, that is, without the term $-u''$, the range of existence and the lower power bound for the tails are due to Gui and Huan \cite{GH}, and several of our results are the analogues of results of Fuentealba and Quaas \cite{FQ}; for these we follow the proofs of \cite{FQ}, with the local term as a perturbation of lower order. Precisely, \cite{FQ} contains, for $(-\Delta)^s$: the existence of fronts exactly for $c\ge c^*$ among monotone solutions \cite[Theorem~1.2, Proposition~2.1 and Theorem~2.2]{FQ}, where $c^*$ is attained by compactness, while here we use combustion approximations; the bounds for the tails in Theorem \ref{thm:main}(a)(iii) \cite[Theorem~1.3(a),(b)]{FQ}, the upper one for $s\ge s(p)$; the nonexistence of monotone fronts for $s\in(\frac12,s(p))$ \cite[Proposition~1.5]{FQ}; the second bound in (c) without the factor $\sigma_1^{-1}$ \cite[Lemma~3.4(c)]{FQ}; and parts (a)(i), (a)(ii) and the first limit in (a)(iii) \cite[Lemma~5.2, Theorem~1.3(c), Theorem~1.4 and Proposition~5.1]{FQ}. The construction of fronts of speed $c>c^*$ from a problem on a half-line is the one of \cite[Theorem~2.2]{FQ}, which goes back to Coville \cite{CovilleThesis} and to Coville and Dupaigne \cite{CD}. For the mixed operator Theorem \ref{thm:main} is new, including the nonexistence of solutions which need not be monotone and the case $s\le\frac12$. For the mixed operator, the first bound in (c), parts (b) and (d), and the existence of the limit for slow fronts in (a)(iii) are new.

We also prove that the combustion problem has exactly one speed and one front up to translation (Theorem \ref{thm:combustion}), with the exact constant in its tail (Proposition \ref{prop:exact}); for $(-\Delta)^s$, two-sided power bounds for combustion fronts are in \cite[Theorem~1.2]{MRS}.

The general strategy follows \cite{Coville,CD}, and the combustion problems follow \cite{MRS,GH}. Two features of the mixed operator require different arguments. First, there are no exponential barriers. We use instead $\Gamma(x):=|x|^{-(2s-1)}$ for $x\le-1$, extended by $1$ to $(-1,\infty)$, for which, by Lemma \ref{lem:Gamma-asymp},
\begin{equation*}
-\Gamma''+(-\Delta)^s\Gamma+c\,\Gamma'=\Bigl(c(2s-1)-\frac{c_{1,s}}{2s}\Bigr)|x|^{-2s}+o\bigl(|x|^{-2s}\bigr)\qquad\text{as } x\to-\infty,
\end{equation*}
while $f(\Gamma)$ is of order $|x|^{-(2s-1)p}$. By \eqref{eq:equiv-sp}, the reaction does not dominate the linear part exactly when $s\ge s(p)$, which is the origin of the threshold. Second, there is no extension problem adapted to the mixed operator. We replace the $s$-harmonic extension of \cite{GH} by a primitive $\mathcal P$ of the one-dimensional fractional Laplacian, related to the one-sided Marchaud derivatives of order $2s-1$ \cite{Marchaud,SKM}, which satisfies $(\mathcal P\psi)'=-(-\Delta)^s\psi$ and $\mathcal P\psi\ge0$ if $\psi$ is nondecreasing (Lemma \ref{lem:primitive}). On nondecreasing functions it is a multiple of the convolution of $\psi'$ with $|x|^{1-2s}$, and in this form the resulting identity for fractional fronts was obtained in \cite[Lemma~3.4]{FQ}. Integrating the equation with $\mathcal P$ (Lemma \ref{lem:integrated}) gives the positivity of the speed, the integrability of the reaction and the constant $\kappa(c)$, and the same primitive gives a short proof of interior regularity, by a bootstrap with Riesz potentials (Theorem \ref{thm:regularity}).

Section \ref{sec:prelim} contains the weak formulation and the maximum principles, Section \ref{sec:regularity} the regularity and the integrated equation, Section \ref{sec:combustion} the combustion fronts, and Section \ref{sec:existence} the construction of fronts. Theorem \ref{thm:main} is proved in Section \ref{sec:tails-sharp}, parts (a)--(c) of Theorem \ref{thm:further} in Section \ref{sec:speeds-tails}, and part (d) and Corollary \ref{cor:model} in Section \ref{sec:vanishing}. Section \ref{sec:final} lists some open problems.

\section{Preliminaries}\label{sec:prelim}

Throughout this section $s\in(0,1)$ and $R>0$ are fixed, and $I_R:=(-R,R)$. The truncated problems of Section \ref{sec:combustion} are posed in $I_R$, with exterior values $0$ on $(-\infty,-R]$ and $1$ on $[R,\infty)$.

\subsection{The principal value}

\begin{lemma}\label{lem:pv}
Let $s\in(0,1)$, let $U\subseteq\R$ be open and let $u:\R\to\R$ be bounded and measurable with $u\in C^2(U)$. Then the principal value in \eqref{eq:frac-lap} exists at every $x\in U$, the function $(-\Delta)^su$ is continuous in $U$, and the truncated integrals
\begin{equation*}
c_{1,s}\int_{\{|x-y|>\varepsilon\}}\frac{u(x)-u(y)}{|x-y|^{1+2s}}\,dy
\end{equation*}
converge to $(-\Delta)^su(x)$ locally uniformly in $U$ as $\varepsilon\to0$.
\end{lemma}

\begin{proof}
Let $K\subset U$ be compact and $\delta>0$ with $K+[-\delta,\delta]\subset U$. After symmetrization on $\{\varepsilon<|x-y|<\delta\}$, the integrand is bounded by $\|u''\|_{L^\infty(K+[-\delta,\delta])}|x-y|^{1-2s}$ for $x\in K$, as in \cite[Lemma~3.2]{DPV}, and the integral over $\{|x-y|\ge\delta\}$ is continuous in $x$.
\end{proof}

\subsection{Function spaces and the weak formulation}

For an open interval $U\subseteq\R$ and a measurable function $v:U\to\R$ we write
\begin{equation*}
[v]_{H^s(U)}^2:=\iint_{U\times U}\frac{\bigl(v(x)-v(y)\bigr)^2}{|x-y|^{1+2s}}\,dx\,dy.
\end{equation*}
Every function in $H^1(U)$ has a continuous representative, which we always use.

\begin{definition}\label{def:spaces}
We denote by $X_R$ the space of all $v\in H^1(\R)$ such that $v=0$ on $\R\setminus I_R$, endowed with
\begin{equation*}
\langle v,w\rangle_{X_R}:=\int_{I_R}v'w'\,dx, \qquad \|v\|_{X_R}:=\|v'\|_{L^2(I_R)}.
\end{equation*}
We fix a nondecreasing function $\chi\in C^\infty(\R)$ with $\chi=0$ on $(-\infty,-\frac12]$ and $\chi=1$ on $[\frac12,\infty)$, we put $\chi_R(x):=\chi(x/R)$, and we define the affine space
\begin{equation*}
\mathcal A_R:=\chi_R+X_R=\bigl\{u\in H^1_{\mathrm{loc}}(\R) \mid u=0 \text{ on } (-\infty,-R], \ u=1 \text{ on } [R,\infty)\bigr\}.
\end{equation*}
\end{definition}

\begin{lemma}\label{lem:Xa}
\begin{enumerate}
\item[(i)] For every $v\in X_R$ and every $x,y\in\R$,
\begin{equation}\label{eq:poincare}
\|v\|_{L^\infty(\R)}\le(2R)^{1/2}\|v\|_{X_R}, \qquad \|v\|_{L^2(\R)}\le2R\,\|v\|_{X_R}, \qquad |v(x)-v(y)|\le|x-y|^{1/2}\|v\|_{X_R}.
\end{equation}
\item[(ii)] $X_R$ is a Hilbert space whose norm is equivalent to the norm of $H^1(\R)$, and $C^\infty_c(I_R)$ is dense in $X_R$.
\item[(iii)] Every bounded sequence in $X_R$ has a subsequence which converges weakly in $X_R$ and uniformly in $\R$ to the same limit.
\end{enumerate}
\end{lemma}

\begin{proof}
Part (i) follows from $v(x)=\int_{-R}^xv'$ and the Cauchy--Schwarz inequality. Part (ii) follows from (i) and \cite[Chapter 8]{Brezis}. Part (iii) follows from the weak compactness of bounded sets, (i) and the Arzel\`a--Ascoli theorem.
\end{proof}

\begin{lemma}\label{lem:finiteness}
Let $U\subseteq\R$ be an open interval, bounded or not. For every $v\in H^1(U)$,
\begin{equation*}
[v]_{H^s(U)}^2\le\frac1{1-s}\|v'\|_{L^2(U)}^2+\frac4s\|v\|_{L^2(U)}^2.
\end{equation*}
\end{lemma}

This is \cite[Proposition~2.2]{DPV} with explicit constants, which follow from the inequality $(v(x+h)-v(x))^2\le h^2\int_0^1v'(x+th)^2\,dt$ for $|h|\le1$, and from $(v(x)-v(y))^2\le2v(x)^2+2v(y)^2$ for $|x-y|>1$.

For $c\in\R$, $\lambda\ge0$, $w\in H^1_{\mathrm{loc}}(\R)\cap L^\infty(\R)$ and $\varphi\in X_R$ we set
\begin{equation*}
\begin{split}\mathcal B_\lambda(w,\varphi):={}&\int_{I_R}w'\varphi'\,dx+\frac{c_{1,s}}2\iint_{\R\times\R}\frac{(w(x)-w(y))(\varphi(x)-\varphi(y))}{|x-y|^{1+2s}}\,dx\,dy\\&+c\int_{I_R}w'\varphi\,dx+\lambda\int_{I_R}w\varphi\,dx.\end{split}
\end{equation*}
The double integral converges absolutely, by the Cauchy--Schwarz inequality and Lemma \ref{lem:finiteness} on $I_{R+1}\times I_{R+1}$, and because $|x-y|\ge1$ when one of the two points lies in $I_R$ and the other one outside $I_{R+1}$. The same estimates show that $\varphi\mapsto\mathcal B_\lambda(w,\varphi)$ is continuous on $X_R$.

\begin{definition}\label{def:weak}
Let $c\in\R$, $\lambda\ge0$ and $h\in L^2(I_R)$. A function $w\in H^1_{\mathrm{loc}}(\R)\cap L^\infty(\R)$ is a weak solution of
\begin{equation}\label{eq:weak-eq}
-w''+(-\Delta)^sw+cw'+\lambda w=h \quad\text{in } I_R
\end{equation}
if $\mathcal B_\lambda(w,\varphi)=\int_{I_R}h\varphi$ for every $\varphi\in X_R$. It is a weak super-solution (resp. sub-solution) if $\mathcal B_\lambda(w,\varphi)\ge\int_{I_R}h\varphi$ (resp. $\le$) for every $\varphi\in X_R$ with $\varphi\ge0$.
\end{definition}

\begin{lemma}\label{lem:consistency}
Let $U\subseteq\R$ be open and $u\in L^\infty(\R)\cap C^2(U)$. Then, for every $\varphi\in C^\infty_c(U)$,
\begin{equation}\label{eq:symmetrization}
\frac{c_{1,s}}2\iint_{\R\times\R}\frac{(u(x)-u(y))(\varphi(x)-\varphi(y))}{|x-y|^{1+2s}}\,dx\,dy=\int_\R(-\Delta)^su\,\varphi\,dx.
\end{equation}
Consequently, if $u\in L^\infty(\R)\cap C^2(I_R)\cap H^1_{\mathrm{loc}}(\R)$ is a weak solution of \eqref{eq:weak-eq} with $h\in C(I_R)\cap L^2(I_R)$, then \eqref{eq:weak-eq} holds pointwise in $I_R$. Conversely, if $u\in L^\infty(\R)\cap C^2(I_R)$ satisfies \eqref{eq:weak-eq} pointwise, then $\mathcal B_\lambda(u,\varphi)=\int h\varphi$ for every $\varphi\in C^\infty_c(I_R)$.
\end{lemma}

\begin{proof}
Exchanging $x$ and $y$ in one of the two terms, \eqref{eq:symmetrization} follows from Lemma \ref{lem:pv} and dominated convergence, since the integrand is bounded by $C|x-y|^{1-2s}$ near the diagonal and by $C(|\varphi(x)|+|\varphi(y)|)|x-y|^{-1-2s}$ away from it. The other two statements follow from \eqref{eq:symmetrization} and an integration by parts in the local terms.
\end{proof}

\subsection{Maximum principles}\label{sec:linear}

The following property of $(-\Delta)^s$ at a global minimum point is used in the maximum principles below and in the proof of Lemma \ref{lem:derivative}.

\begin{lemma}\label{lem:min-point}
Let $s\in(0,1)$ and let $w:\R\to\R$ be bounded and measurable. Let $x_0\in\R$ be such that $w$ is of class $C^2$ near $x_0$ and $w(x_0)\le w(y)$ for every $y\in\R$. Then $w'(x_0)=0$, $w''(x_0)\ge0$ and
\begin{equation}\label{eq:min-point}
(-\Delta)^sw(x_0)=c_{1,s}\int_\R\frac{w(x_0)-w(y)}{|x_0-y|^{1+2s}}\,dy\in(-\infty,0],
\end{equation}
where the integral converges absolutely. Moreover $(-\Delta)^sw(x_0)=0$ if and only if $w=w(x_0)$ almost everywhere in $\R$.
\end{lemma}

\begin{proof}
The first two claims are elementary. Since $k(y):=(w(x_0)-w(y))|x_0-y|^{-1-2s}\le0$, the truncated integrals $I_\varepsilon$ of $c_{1,s}k$ over $\{|x_0-y|>\varepsilon\}$ decrease as $\varepsilon\downarrow0$, and they have a finite limit, equal to $(-\Delta)^sw(x_0)$, by Lemma \ref{lem:pv}. The monotone convergence theorem gives the absolute convergence and \eqref{eq:min-point}. Finally, $(-\Delta)^sw(x_0)=0$ if and only if $k=0$ almost everywhere.
\end{proof}

We state the pointwise maximum principle for a general open set $H$, possibly unbounded, and with minimal regularity outside $H$, since it will be applied on bounded intervals and on half-lines, and to barriers which are not of class $C^2$ away from $H$.

\begin{theorem}[Maximum principle]\label{thm:maxprinciple}
Let $s\in(0,1)$ and $c\in\R$. Let $H\subset\R$ be a nonempty open set such that $\R\setminus H$ has positive measure, and let $d:H\to[0,\infty)$. Let $w:\R\to\R$ be bounded and measurable, and assume that
\begin{enumerate}
\item[(i)] $w\in C^2(H)\cap C(\overline H)$,
\item[(ii)] $w\ge0$ in $\R\setminus H$,
\item[(iii)] if $H$ is unbounded, then $w(x)\to0$ as $|x|\to\infty$ with $x\in H$,
\item[(iv)] $-w''+(-\Delta)^sw+c\,w'+d\,w\ge0$ in $H$.
\end{enumerate}
Then $w\ge0$ in $\R$.
\end{theorem}

\begin{proof}
Suppose that $m:=\inf_\R w<0$.

We first show that $m$ is attained at a point of $H$. By (ii), $m=\inf_Hw$. Let $(x_n)\subset H$ with $w(x_n)\to m$. If $(x_n)$ had an unbounded subsequence, then $H$ would be unbounded and (iii) would give $w(x_n)\to0$ along it, which is impossible because $m<0$. Hence, up to a subsequence, $x_n\to x_0\in\overline H$, and $w(x_0)=m$ by (i). Since $w(x_0)<0$, assumption (ii) gives $x_0\notin\R\setminus H$, that is, $x_0\in H$.

We now reach a contradiction. The point $x_0$ is a global minimum of $w$, and $w$ is of class $C^2$ near $x_0$ because $H$ is open. By Lemma \ref{lem:min-point},
\begin{equation*}
w'(x_0)=0, \qquad w''(x_0)\ge0, \qquad (-\Delta)^sw(x_0)\le0.
\end{equation*}
Moreover $(-\Delta)^sw(x_0)<0$. Otherwise Lemma \ref{lem:min-point} gives $w=m<0$ almost everywhere in $\R$, which is impossible because $w\ge0$ on $\R\setminus H$, a set of positive measure. Since $d(x_0)\ge0$ and $w(x_0)<0$,
\begin{equation*}
-w''(x_0)+(-\Delta)^sw(x_0)+c\,w'(x_0)+d(x_0)w(x_0)\le(-\Delta)^sw(x_0)<0,
\end{equation*}
which contradicts (iv). Therefore $m\ge0$.
\end{proof}

Theorem \ref{thm:maxprinciple} is applied with $H$ a bounded interval in Proposition \ref{prop:combustion-existence}, and with $H$ a half-line or a union of two half-lines in Lemmas \ref{lem:comparison} and \ref{lem:half-line-liouville}. In the first case it is the maximum principle for the Dirichlet problem with exterior data, see \cite{BDVV1}, and in the second case it extends \cite[Lemma 4.4]{GH} to the mixed operator. The coefficient $d$ is only evaluated at the minimum point, so no regularity of $d$ is required.

The truncated problems are first solved in the weak sense, and comparisons between weak solutions rest on the following variational version.

\begin{lemma}\label{lem:weak-mp}
Let $s\in(0,1)$, $c\in\R$, $\lambda\ge0$, and let $w\in H^1_{\mathrm{loc}}(\R)\cap L^\infty(\R)$ satisfy $w\ge0$ in $\R\setminus I_R$. Assume that $w$ is a weak super-solution of \eqref{eq:weak-eq} with $h=0$, that is, $\mathcal B_\lambda(w,\varphi)\ge0$ for every $\varphi\in X_R$ with $\varphi\ge0$. Then $w\ge0$ in $\R$.
\end{lemma}

\begin{proof}
This is standard, see for instance \cite{BDVV1}. Let $w^-:=\max\{-w,0\}\in X_R$. Since $\int_{I_R}w'w^-=-\frac12\int_{I_R}((w^-)^2)'=0$, $\int_{I_R}ww^-\le0$ and
\begin{equation*}
\bigl(w(x)-w(y)\bigr)\bigl(w^-(x)-w^-(y)\bigr)\le-\bigl(w^-(x)-w^-(y)\bigr)^2,
\end{equation*}
we obtain $0\le\mathcal B_\lambda(w,w^-)\le-\|w^-\|_{X_R}^2$, and $w^-=0$.
\end{proof}

The sliding arguments below rest on the following pointwise comparison. At a contact point the two reaction terms coincide, so no sign condition on the reaction is needed. Let $U\subseteq\R$ be open and let $g:\R\to\R$. A bounded measurable function $v:\R\to\R$ of class $C^2$ in $U$ is a \emph{sub-solution} (resp. \emph{super-solution}) of $\Lc v=g(v)$ in $U$ if $\Lc v\le g(v)$ (resp. $\Lc v\ge g(v)$) pointwise in $U$.

\begin{lemma}\label{lem:touching}
Let $s\in(0,1)$, $c\in\R$, let $g:\R\to\R$ be any function, and let $v,w:\R\to\R$ be bounded and measurable with $v\le w$ in $\R$. Let $x_0\in\R$ with $v(x_0)=w(x_0)$, and assume that $v$ and $w$ are of class $C^2$ near $x_0$ and
\begin{equation*}
\Lc v(x_0)\le g\bigl(v(x_0)\bigr), \qquad \Lc w(x_0)\ge g\bigl(w(x_0)\bigr).
\end{equation*}
Then $v=w$ almost everywhere in $\R$, and $v\equiv w$ if $v$ and $w$ are continuous.
\end{lemma}

\begin{proof}
Let $z:=w-v\ge0$. Since $z(x_0)=0$, Lemma \ref{lem:min-point} gives $z'(x_0)=0$, $z''(x_0)\ge0$ and $(-\Delta)^sz(x_0)\le0$. Subtracting the two inequalities and using $z'(x_0)=0$, we get
\begin{equation*}
-z''(x_0)+(-\Delta)^sz(x_0)\ge g\bigl(w(x_0)\bigr)-g\bigl(v(x_0)\bigr)=0.
\end{equation*}
Since $z''(x_0)\ge0$, this gives $(-\Delta)^sz(x_0)\ge z''(x_0)\ge0$. Hence $(-\Delta)^sz(x_0)=0$, and $z=0$ almost everywhere by Lemma \ref{lem:min-point}.
\end{proof}

\subsection{The linear Dirichlet problem}\label{sec:dirichlet}

\begin{lemma}\label{lem:laxmilgram}
Let $s\in(0,1)$, $c\in\R$, $\lambda\ge0$ and $h\in L^2(I_R)$. There is exactly one $v\in X_R$ such that $\mathcal B_\lambda(v,\varphi)=\int_{I_R}h\varphi$ for every $\varphi\in X_R$, and
\begin{equation}\label{eq:lm-estimate}
\|v\|_{X_R}\le2R\,\|h\|_{L^2(I_R)}.
\end{equation}
\end{lemma}

\begin{proof}
By Lemma \ref{lem:finiteness} and \eqref{eq:poincare}, $\mathcal B_\lambda$ is continuous on $X_R\times X_R$, and $|\int_{I_R}h\varphi|\le2R\|h\|_{L^2(I_R)}\|\varphi\|_{X_R}$. Every $v\in X_R$ vanishes at $\pm R$, so $\int_{I_R}v'v=0$, and the non-local term is nonnegative when $\varphi=v$. Hence $\mathcal B_\lambda(v,v)\ge\|v\|_{X_R}^2$, the Lax--Milgram theorem \cite[Chapter 5]{Brezis} gives existence and uniqueness, and testing with $\varphi=v$ gives \eqref{eq:lm-estimate}.
\end{proof}

\begin{corollary}\label{cor:exterior}
Let $s\in(0,1)$, $c\in\R$, $\lambda\ge0$ and $h\in L^2(I_R)$. There is exactly one $u\in\mathcal A_R$ which is a weak solution of $-u''+(-\Delta)^su+cu'+\lambda u=h$ in $I_R$. Moreover
\begin{equation*}
\|u-\chi_R\|_{X_R}\le2R\bigl(\|h\|_{L^2(I_R)}+\|\mathcal L_{c,\lambda}\chi_R\|_{L^2(I_R)}\bigr),
\end{equation*}
where $\mathcal L_{c,\lambda}\chi_R:=-\chi_R''+(-\Delta)^s\chi_R+c\chi_R'+\lambda\chi_R$.
\end{corollary}

\begin{proof}
By Lemma \ref{lem:consistency}, $\mathcal B_\lambda(\chi_R,\varphi)=\int_{I_R}\mathcal L_{c,\lambda}\chi_R\,\varphi$ for $\varphi\in X_R$, and Lemma \ref{lem:laxmilgram} applies to $u-\chi_R$.
\end{proof}

The truncated nonlinear problems will be solved by monotone iteration, based on the following lemma.

\begin{lemma}\label{lem:iteration}
Let $s\in(0,1)$, $c\in\R$, let $F\in C^1(\R)$ with $F(0)=F(1)=0$, and let $\lambda\ge\|F'\|_{L^\infty(0,1)}$. For every measurable $u:\R\to[0,1]$ let $Tu\in\mathcal A_R$ be the weak solution, given by Corollary \ref{cor:exterior}, of
\begin{equation*}
-\tilde u''+(-\Delta)^s\tilde u+c\,\tilde u'+\lambda\tilde u=F(u)+\lambda u \quad\text{in } I_R.
\end{equation*}
Then $0\le Tu\le1$ in $\R$, and $Tu_1\le Tu_2$ whenever $0\le u_1\le u_2\le1$.
\end{lemma}

\begin{proof}
By the choice of $\lambda$, the map $z\mapsto F(z)+\lambda z$ is nondecreasing on $[0,1]$, so $0\le F(u)+\lambda u\le\lambda$. Since $\mathcal B_\lambda(1,\varphi)=\lambda\int_{I_R}\varphi$, for every $\varphi\in X_R$ with $\varphi\ge0$ we have
\begin{equation*}
\mathcal B_\lambda(Tu,\varphi)=\int_{I_R}\bigl(F(u)+\lambda u\bigr)\varphi\ge0, \qquad \mathcal B_\lambda(1-Tu,\varphi)=\int_{I_R}\bigl(\lambda-F(u)-\lambda u\bigr)\varphi\ge0.
\end{equation*}
Since $Tu$ and $1-Tu$ are nonnegative outside $I_R$, Lemma \ref{lem:weak-mp} gives $0\le Tu\le1$. In the same way, $\mathcal B_\lambda(Tu_2-Tu_1,\varphi)\ge0$ for $\varphi\ge0$ and $Tu_2-Tu_1=0$ outside $I_R$, so $Tu_1\le Tu_2$.
\end{proof}

\section{Interior regularity for the mixed operator}\label{sec:regularity}

In this section we prove that bounded weak solutions of the mixed equation are classical in the interior. Interior regularity for mixed local and non-local operators has been studied in \cite{BDVV1,SVWZ1,SVWZ2}, in several dimensions. In dimension one, an explicit primitive of the fractional Laplacian reduces the question to classical properties of Riesz potentials, and we give the short argument. The same primitive gives an integrated form of the equation which is used throughout the paper.

\begin{definition}\label{def:local-weak}
Let $U\subseteq\R$ be an open interval, $c\in\R$, $\lambda\ge0$ and $h\in L^\infty(U)$. A function $u\in H^1_{\mathrm{loc}}(U)\cap L^\infty(\R)$ is a local weak solution of
\begin{equation}\label{eq:local-eq}
-u''+(-\Delta)^su+cu'+\lambda u=h \quad\text{in } U
\end{equation}
if, for every $\varphi\in C^\infty_c(U)$,
\begin{equation}\label{eq:local-weak}
\begin{split}
\int_Uu'\varphi'\,dx&+\frac{c_{1,s}}2\iint_{\R\times\R}\frac{(u(x)-u(y))(\varphi(x)-\varphi(y))}{|x-y|^{1+2s}}\,dx\,dy\\
&+c\int_Uu'\varphi\,dx+\lambda\int_Uu\varphi\,dx=\int_Uh\varphi\,dx.
\end{split}
\end{equation}
\end{definition}

The double integral converges absolutely. Indeed, let $J\Subset U$ be an open interval containing $\operatorname{supp}\varphi$ and $\delta:=\operatorname{dist}(\operatorname{supp}\varphi,\R\setminus J)$. On $J\times J$ we use Lemma \ref{lem:finiteness}, since $u,\varphi\in H^1(J)$, and outside $J\times J$ the integrand is bounded by $2\|u\|_{L^\infty}(|\varphi(x)|+|\varphi(y)|)|x-y|^{-1-2s}$ with $|x-y|\ge\delta$. The resulting bound is continuous with respect to the $H^1$ norm of $\varphi$ among functions supported in a fixed compact subset of $U$, so by density \eqref{eq:local-weak} holds for every $\varphi\in H^1(\R)$ with compact support in $U$. A weak solution in the sense of Definition \ref{def:weak} with $h\in L^\infty(I_R)$ is a local weak solution in $U=I_R$, and by Lemma \ref{lem:consistency}, whose proof applies verbatim to any open interval $U$ in place of $I_R$, so is every bounded function of class $C^2(U)\cap H^1_{\mathrm{loc}}(U)$ which satisfies \eqref{eq:local-eq} pointwise.

\subsection{A Caccioppoli inequality}

\begin{lemma}\label{lem:caccioppoli}
Let $s\in(0,1)$ and let $u$ be a local weak solution of \eqref{eq:local-eq} in an open interval $U$. Let $x_0\in\R$ and $r\in(0,1]$ with $(x_0-2r,x_0+2r)\subseteq U$. Then
\begin{equation*}
\int_{x_0-r}^{x_0+r}|u'|^2\,dx\le C\Bigl(\|h\|_{L^\infty(U)}\|u\|_{L^\infty(\R)}+\|u\|_{L^\infty(\R)}^2\Bigr),
\end{equation*}
where $C$ depends only on $s$, $r$ and an upper bound for $|c|$.
\end{lemma}

\begin{proof}
Let $\eta\in C^\infty_c((x_0-2r,x_0+2r))$ be a dilation of a fixed profile with $0\le\eta\le1$ and $\eta=1$ on $(x_0-r,x_0+r)$, and test \eqref{eq:local-weak} with $\varphi=\eta^2u$. By Young's inequality,
\begin{equation*}
\int u'(\eta^2u)'\ge\frac12\int\eta^2|u'|^2-2\int|\eta'|^2u^2, \qquad \Bigl|c\int u'\eta^2u\Bigr|\le\frac14\int\eta^2|u'|^2+c^2\int\eta^2u^2,
\end{equation*}
and the term with $\lambda$ is nonnegative. For the non-local term we use the identity
\begin{equation*}
(t_1-t_2)\bigl(\eta_1^2t_1-\eta_2^2t_2\bigr)=(\eta_1t_1-\eta_2t_2)^2-t_1t_2(\eta_1-\eta_2)^2
\end{equation*}
with $t_1=u(x)$, $t_2=u(y)$, $\eta_1=\eta(x)$ and $\eta_2=\eta(y)$. Both terms on the right-hand side are integrable by Lemma \ref{lem:finiteness}, since $\eta u,\eta\in H^1(\R)$. Discarding the first one, which is nonnegative, the non-local term is bounded from below by $-\frac{c_{1,s}}2\|u\|_{L^\infty}^2[\eta]_{H^s(\R)}^2$, and $[\eta]_{H^s(\R)}$ depends only on $s$ and $r$. Collecting these estimates,
\begin{equation*}
\begin{split}
\frac14\int\eta^2|u'|^2\le{}&\|h\|_{L^\infty(U)}\|u\|_{L^\infty}\int\eta^2\\
&+\Bigl(2\|\eta'\|_{L^2}^2+c^2\|\eta\|^2_{L^2}+\frac{c_{1,s}}2[\eta]_{H^s(\R)}^2\Bigr)\|u\|_{L^\infty}^2.
\end{split}\qedhere
\end{equation*}
\end{proof}

\subsection{A primitive of the fractional Laplacian}

From now on, and until the end of this section, $s\in(\frac12,1)$. For a bounded measurable function $\psi:\R\to\R$ we set
\begin{equation}\label{eq:primitive}
\mathcal P\psi(x):=\frac{c_{1,s}}{2s}\int_\R\bigl(\psi(x+z)-\psi(x)\bigr)\sgn(z)\,|z|^{-2s}\,dz
\end{equation}
at every point $x$ where the integral converges absolutely. Since $2s>1$, the integral over $\{|z|\ge1\}$ always converges absolutely, and the integral over $\{|z|<1\}$ converges absolutely at every $x$ near which $\psi$ is H\"older continuous of some order larger than $2s-1$. For $\alpha\in(0,1]$ we write $[\psi]_\alpha$ for the $\alpha$-H\"older seminorm of $\psi$ on $\R$.

In the language of fractional calculus, $\mathcal P$ is a multiple of the difference of the one-sided fractional derivatives of order $2s-1$. For $\alpha\in(0,1)$ the Marchaud derivatives of a bounded function $\psi$ are
\begin{equation*}
D_\pm^\alpha\psi(x):=\frac{\alpha}{\Gamma_{\mathrm E}(1-\alpha)}\int_0^\infty\frac{\psi(x)-\psi(x\mp t)}{t^{1+\alpha}}\,dt,
\end{equation*}
where $\Gamma_{\mathrm E}$ denotes Euler's Gamma function, see \cite{Marchaud} and \cite[(5.57)--(5.58)]{SKM}, and \cite{Ferrari} for the history of these operators. Splitting the integral in \eqref{eq:primitive} into $z>0$ and $z<0$, we obtain, with $\alpha=2s-1$,
\begin{equation*}
\mathcal P\psi=K_s\,\Gamma_{\mathrm E}(2-2s)\bigl(D_+^{2s-1}\psi-D_-^{2s-1}\psi\bigr)
\end{equation*}
wherever the integral in \eqref{eq:primitive} converges absolutely. In dimension one, $(-\Delta)^s$ is the Riesz fractional derivative of order $2s$, which is a linear combination of the one-sided derivatives of order $2s$, and for $2s\in(1,2)$ these are the derivatives of the one-sided derivatives of order $2s-1$, see \cite{SKM}. Part (ii) of the next lemma is a local form of these classical relations. We include a proof, because we need it for functions which are only bounded in $\R$ and of class $C^2$ in an interval, and because the sign property (i) and the limits (iii), which are used throughout the paper, are specific to $\mathcal P$.

\begin{lemma}\label{lem:primitive}
Let $s\in(\frac12,1)$ and $\psi\in L^\infty(\R)$.
\begin{enumerate}
\item[(i)] If $\psi$ is nondecreasing, then $\mathcal P\psi\ge0$ wherever it is defined, and $\mathcal P\psi>0$ unless $\psi$ is constant.
\item[(ii)] If $I\subseteq\R$ is an open interval and $\psi\in C^2(I)$, then $\mathcal P\psi\in C^1(I)$ and $(\mathcal P\psi)'=-(-\Delta)^s\psi$ in $I$.
\item[(iii)] If $\psi$ is nondecreasing and Lipschitz on $(-\infty,x_1)$ for some $x_1\in\R$, then $\mathcal P\psi(x)\to0$ as $x\to-\infty$. The same holds as $x\to+\infty$ if $\psi$ is nondecreasing and Lipschitz on $(x_1,\infty)$.
\end{enumerate}
\end{lemma}

\begin{proof}
(i) If $\psi$ is nondecreasing, the integrand in \eqref{eq:primitive} is nonnegative. If moreover $\psi(x+z_0)\ne\psi(x)$ for some $z_0\ne0$, then by monotonicity the integrand is positive for every $z$ beyond $z_0$ on the same side of $0$.

(ii) Fix $x\in I$ and $\delta>0$ with $[x-2\delta,x+2\delta]\subseteq I$, and write
\begin{equation*}
\mathcal P\psi=\frac{c_{1,s}}{2s}\bigl(\mathcal N_\delta+\mathcal F_\delta\bigr),
\end{equation*}
where $\mathcal N_\delta$ and $\mathcal F_\delta$ are the integrals in \eqref{eq:primitive} over $\{|z|<\delta\}$ and $\{|z|\ge\delta\}$, respectively. Since $\int_{|z|\ge\delta}\sgn(z)|z|^{-2s}dz=0$,
\begin{equation*}
\mathcal F_\delta(x')=\int_\delta^\infty\bigl(\psi(x'+z)-\psi(x'-z)\bigr)z^{-2s}\,dz.
\end{equation*}
For $h\ne0$ small, the change of variables $w=z+h$ gives
\begin{align*}
\frac1h\int_\delta^\infty\bigl(\psi(x'+h+z)-\psi(x'+z)\bigr)z^{-2s}\,dz={}&\int_{\delta+h}^\infty\psi(x'+w)\,\frac{(w-h)^{-2s}-w^{-2s}}h\,dw\\
&-\frac1h\int_\delta^{\delta+h}\psi(x'+w)\,w^{-2s}\,dw,
\end{align*}
and the analogous identity holds for the term with $\psi(x'-z)$. Since $\psi$ is bounded and continuous near $x\pm\delta$, dominated convergence shows that $\mathcal F_\delta$ is differentiable near $x$, with
\begin{equation*}
\mathcal F_\delta'(x)=2s\int_{|y-x|\ge\delta}\psi(y)|y-x|^{-1-2s}\,dy-\delta^{-2s}\bigl(\psi(x+\delta)+\psi(x-\delta)\bigr).
\end{equation*}
For $|x'-x|<\delta$ and $|z|<\delta$ we have $|\psi'(x'+z)-\psi'(x')|\le\|\psi''\|_{L^\infty(x-2\delta,x+2\delta)}|z|$, so we may differentiate $\mathcal N_\delta$ under the integral sign, and
\begin{equation*}
\mathcal N_\delta'(x)=\int_{|z|<\delta}\bigl(\psi'(x+z)-\psi'(x)\bigr)\sgn(z)|z|^{-2s}\,dz.
\end{equation*}
We write
\begin{equation*}
\psi'(x+z)-\psi'(x)=\partial_z\bigl[\psi(x+z)-\psi(x)-z\psi'(x)\bigr]
\end{equation*}
and integrate by parts on $(0,\delta)$ and on $(-\delta,0)$. The boundary terms at $z=0$ vanish because the bracket is $O(z^2)$, and the odd term $z\psi'(x)|z|^{-1-2s}$ has zero principal value, so that
\begin{equation*}
\mathcal N_\delta'(x)=\delta^{-2s}\bigl(\psi(x+\delta)+\psi(x-\delta)-2\psi(x)\bigr)+2s\,\PV\int_{|z|<\delta}\frac{\psi(x+z)-\psi(x)}{|z|^{1+2s}}\,dz.
\end{equation*}
Adding $\mathcal N_\delta'$ and $\mathcal F_\delta'$ and using the identity $2\delta^{-2s}=2s\int_{|z|\ge\delta}|z|^{-1-2s}dz$, we obtain
\begin{equation*}
\mathcal N_\delta'(x)+\mathcal F_\delta'(x)=-\frac{2s}{c_{1,s}}(-\Delta)^s\psi(x).
\end{equation*} Hence $(\mathcal P\psi)'=-(-\Delta)^s\psi$ in $I$, and $\mathcal P\psi\in C^1(I)$ because $(-\Delta)^s\psi$ is continuous in $I$.

(iii) Let $L$ be the Lipschitz constant of $\psi$ on $(-\infty,x_1)$. As $x\to-\infty$ the integrand in \eqref{eq:primitive} tends to $0$ for every $z$, because $\psi$ has a limit at $-\infty$. For $x<x_1-1$ it is bounded by $L|z|^{1-2s}$ if $|z|<1$ and by $2\|\psi\|_{L^\infty}|z|^{-2s}$ if $|z|\ge1$, and dominated convergence gives the claim. The case $x\to+\infty$ is identical.
\end{proof}

The next lemma collects the estimates on $\mathcal P$ which are used in the proof of interior regularity.

\begin{lemma}\label{lem:primitive-est}
Let $s\in(\frac12,1)$ and $\psi\in L^\infty(\R)$.
\begin{enumerate}
\item[(i)] If $\psi$ is locally absolutely continuous, then, for almost every $x\in\R$,
\begin{equation}\label{eq:primitive-Lq}
|\mathcal P\psi(x)|\le K_s\Bigl(\bigl(k_s*|\psi'|\bigr)(x)+4\|\psi\|_{L^\infty}\Bigr), \qquad k_s(y):=|y|^{1-2s}\mathbf 1_{\{|y|<1\}}.
\end{equation}
Moreover $k_s\in L^m(\R)$ for every $m\in[1,\frac1{2s-1})$.
\item[(ii)] If $\psi\in H^1(\R)$ has compact support, then $\mathcal P\psi\in L^1_{\mathrm{loc}}(\R)$ and, for every $\varphi\in C^\infty_c(\R)$,
\begin{equation}\label{eq:primitive-weak}
\int_\R\mathcal P\psi\,\varphi'\,dx=\frac{c_{1,s}}2\iint_{\R\times\R}\frac{(\psi(x)-\psi(y))(\varphi(x)-\varphi(y))}{|x-y|^{1+2s}}\,dx\,dy.
\end{equation}
\end{enumerate}
\end{lemma}

\begin{proof}
(i) For $|z|<1$ we have
\begin{equation*}
|\psi(x+z)-\psi(x)|\le|z|\int_0^1|\psi'(x+tz)|\,dt.
\end{equation*}
By Tonelli's theorem and the change of variables $y=tz$,
\begin{equation*}
\int_{|z|<1}|z|^{1-2s}\int_0^1|\psi'(x+tz)|\,dt\,dz=\int_{|y|<1}|y|^{1-2s}|\psi'(x+y)|\int_{|y|}^1t^{2s-2}\,dt\,dy\le\frac{\bigl(k_s*|\psi'|\bigr)(x)}{2s-1},
\end{equation*}
since $k_s$ is even. The integral over $\{|z|\ge1\}$ is bounded by $2\|\psi\|_{L^\infty}\int_{|z|\ge1}|z|^{-2s}dz=\frac{4}{2s-1}\|\psi\|_{L^\infty}$. Since $k_s*|\psi'|\in L^1_{\mathrm{loc}}(\R)$, it is finite almost everywhere. Finally, $k_s\in L^m$ if and only if $(1-2s)m>-1$.

(ii) By (i) and Young's inequality, $\mathcal P\psi\in L^2(\R)+L^\infty(\R)$. For $\varepsilon>0$ let $\mathcal P_\varepsilon$ be defined as in \eqref{eq:primitive}, with the integral restricted to $\{|z|>\varepsilon\}$. Since $|z|^{-2s}\mathbf 1_{\{|z|>\varepsilon\}}$ is integrable and $\psi,\varphi'\in L^1(\R)\cap L^\infty(\R)$, Fubini's theorem applies to each of the two terms of $\mathcal P_\varepsilon\psi$. The term with $\psi(x)$ vanishes because $\sgn(z)|z|^{-2s}$ is odd, and the change of variables $y=x+z$, followed by $z\mapsto-z$, gives
\begin{equation*}
\int_\R\mathcal P_\varepsilon\psi\,\varphi'\,dx=-\int_\R\psi\,\mathcal P_\varepsilon(\varphi')\,dx.
\end{equation*}
We let $\varepsilon\to0$. On the left-hand side,
\begin{equation*}
\int_\R|\mathcal P\psi-\mathcal P_\varepsilon\psi|\,|\varphi'|\,dx\le\frac{c_{1,s}}{2s}\|\varphi'\|_{L^\infty}\|\psi'\|_{L^1}\int_{|z|<\varepsilon}|z|^{1-2s}\,dz\to0,
\end{equation*}
and on the right-hand side $\mathcal P_\varepsilon(\varphi')\to\mathcal P(\varphi')$ uniformly, because $\varphi''$ is bounded. Differentiating \eqref{eq:primitive} under the integral sign gives $\mathcal P(\varphi')=(\mathcal P\varphi)'$, which equals $-(-\Delta)^s\varphi$ by Lemma \ref{lem:primitive}(ii). Hence $\int\mathcal P\psi\,\varphi'=\int\psi\,(-\Delta)^s\varphi$. The symmetrization argument in the proof of Lemma \ref{lem:consistency}, with the roles of $\psi$ and $\varphi$ exchanged, shows that this integral equals the right-hand side of \eqref{eq:primitive-weak}. Here the truncations of $(-\Delta)^s\varphi$ converge uniformly on $\R$, $\psi\in L^1(\R)$, and the full integrand is integrable by Lemma \ref{lem:finiteness}.
\end{proof}

\subsection{Interior regularity}\label{subsec:interior}

For $\sigma\in(0,1)$ and $g\in L^\infty(\R)$ with compact support we write $\mathcal I_\sigma g:=g*|\cdot|^{-\sigma}$. This is, up to a constant, the Riesz potential of order $1-\sigma$ in $\R$, and a multiple of the sum of the two Riemann--Liouville integrals of order $1-\sigma$ on the line. If $g$ vanishes outside $[-L,L]$, these coincide on $[-L,L]$ with the Riemann--Liouville integrals on this interval, and since $g(\pm L)=0$ no boundary term appears in the results on intervals. We use the following classical facts, in which the constants also depend on the length of an interval containing the support of $g$.
\begin{enumerate}
\item[(T1)] $\mathcal I_\sigma g\in C^{0,1-\sigma}(\R)$, with $[\mathcal I_\sigma g]_{1-\sigma}\le C\|g\|_{L^\infty}$. Indeed, by the change of variables $t=|k|\tau$,
\begin{equation*}
|\mathcal I_\sigma g(x+k)-\mathcal I_\sigma g(x)|\le\|g\|_{L^\infty}|k|^{1-\sigma}\int_\R\bigl||\tau\pm1|^{-\sigma}-|\tau|^{-\sigma}\bigr|\,d\tau.
\end{equation*}
\item[(T2)] If moreover $g\in C^{0,\beta}(\R)$ with $\beta\in(0,1)$, then $\mathcal I_\sigma g\in C^{0,\beta+1-\sigma}_{\mathrm{loc}}(\R)$ if $\beta<\sigma$, and $\mathcal I_\sigma g\in C^{1,\beta-\sigma}_{\mathrm{loc}}(\R)$ if $\beta>\sigma$, with norms bounded by $C\|g\|_{C^{0,\beta}(\R)}$. For $\beta<\sigma$ this is the theorem of Hardy and Littlewood on fractional integrals of H\"older functions: the Riemann--Liouville integral of order $\alpha\in(0,1)$ on an interval maps the H\"older functions of order $\lambda$ vanishing at the initial point isomorphically onto those of order $\lambda+\alpha$, if $\lambda+\alpha<1$, see \cite[Theorem~13.13]{SKM} with the trivial weight. For $\beta>\sigma$, the same theorem gives $g=I^{\sigma}\phi$ with $\phi$ H\"older of order $\beta-\sigma$, for each of the two Riemann--Liouville integrals $I$, so that $I^{1-\sigma}g=I^1\phi$ is of class $C^{1,\beta-\sigma}$. Since H\"older spaces are nested on bounded intervals, the borderline case $\beta=\sigma$ is avoided by decreasing $\beta$ slightly.
\item[(T3)] If $g\in C^1(\R)$, then $\mathcal I_\sigma g\in C^1(\R)$ and $(\mathcal I_\sigma g)'=\mathcal I_\sigma(g')$.
\end{enumerate}
Moreover, if $w\in W^{1,\infty}(\R)$ has compact support, then, splitting \eqref{eq:primitive} into $z>0$ and $z<0$ and writing $w(x+z)-w(x)=\int_0^zw'(x+t)\,dt$, Fubini's theorem, which applies because $\int_\R|w'(x+t)||t|^{1-2s}\,dt<\infty$, gives
\begin{equation}\label{eq:P-Riesz}
\mathcal Pw=K_s\,\mathcal I_{2s-1}(w').
\end{equation}
In the proof of Theorem \ref{thm:regularity} we first use $\mathcal P$ to show that $u'$ is locally bounded, and then we use \eqref{eq:P-Riesz} and (T1)--(T3) in a localized form of the equation.

\begin{theorem}\label{thm:regularity}
Let $s\in(\frac12,1)$, $c\in\R$, $\lambda\ge0$, let $U$ be an open interval and let $u$ be a local weak solution of \eqref{eq:local-eq} in $U$.
\begin{enumerate}
\item[(a)] If $h\in L^\infty(U)$, then $u\in C^{1,\alpha}_{\mathrm{loc}}(U)$ for every $\alpha\in(0,1)$, and for every open interval $U'\Subset U$,
\begin{equation*}
\|u\|_{C^{1,\alpha}(\overline{U'})}\le C\bigl(\|h\|_{L^\infty(U)}+\|u\|_{L^\infty(\R)}\bigr).
\end{equation*}
\item[(b)] If moreover $h\in C^{0,\alpha}_{\mathrm{loc}}(U)$ for some $\alpha\in(0,1)$, then $u\in C^{2,\alpha}_{\mathrm{loc}}(U)$, equation \eqref{eq:local-eq} holds pointwise in $U$, and for all open intervals $U'\Subset U''\Subset U$,
\begin{equation*}
\|u\|_{C^{2,\alpha}(\overline{U'})}\le C\bigl(\|h\|_{C^{0,\alpha}(\overline{U''})}+\|h\|_{L^\infty(U)}+\|u\|_{L^\infty(\R)}\bigr).
\end{equation*}
\end{enumerate}
The constants depend only on $s$, $\alpha$, $\lambda$, an upper bound for $|c|$, and the lengths of the intervals and their mutual distances.
\end{theorem}

\begin{proof}
 All the estimates below are linear in $\|h\|$ and $\|u\|_{L^\infty(\R)}$, and the constants depend only on the quantities listed in the statement. For $W\Subset U$, covering $\overline W$ by finitely many intervals as in Lemma \ref{lem:caccioppoli} and using that $t_1t_2+t_2^2\le(t_1+t_2)^2$ for $t_1,t_2\ge0$, we obtain
\begin{equation*}
\|u'\|_{L^2(W)}\le C\bigl(\|h\|_{L^\infty(U)}+\|u\|_{L^\infty(\R)}\bigr).
\end{equation*}

We first derive a localized form of the equation. Let $V\Subset W\Subset U$ be open intervals, let $V_1$ be an open interval with $V\Subset V_1\Subset W$, and let $\eta\in C^\infty_c(W)$ with $0\le\eta\le1$ and $\eta=1$ on $V_1$. Put $w:=\eta u\in H^1(\R)$ and
\begin{equation*}
\mathcal R(x):=-c_{1,s}\int_\R\frac{(1-\eta(y))u(y)}{|x-y|^{1+2s}}\,dy, \qquad x\in V.
\end{equation*}
If $x\in V$ and $\eta(y)\ne1$, then $|x-y|\ge\operatorname{dist}(V,\R\setminus V_1)>0$, so $\mathcal R\in C^\infty(\overline V)$ with bounds depending only on $\|u\|_{L^\infty}$ and this distance. Let $\varphi\in C^\infty_c(V)$. We split the double integral in \eqref{eq:local-weak} according to $u=w+(1-\eta)u$. By Lemma \ref{lem:primitive-est}(ii), the part with $w$ equals $\int\mathcal Pw\,\varphi'$. The function $(1-\eta)u$ vanishes on $V_1\supseteq\operatorname{supp}\varphi$, so in the part with $(1-\eta)u$ the integrand is nonzero only when one point lies in $\operatorname{supp}\varphi$ and the other one outside $V_1$, and by symmetry
\begin{equation*}
\frac{c_{1,s}}2\iint_{\R\times\R}\frac{\bigl((1-\eta)u(x)-(1-\eta)u(y)\bigr)\bigl(\varphi(x)-\varphi(y)\bigr)}{|x-y|^{1+2s}}\,dx\,dy=\int_V\mathcal R\,\varphi\,dx.
\end{equation*}
Writing $c\int u'\varphi=-c\int u\varphi'$, we obtain
\begin{equation*}
\int_V\bigl(u'+\mathcal Pw-cu\bigr)\varphi'\,dx=\int_V\bigl(h-\lambda u-\mathcal R\bigr)\varphi\,dx \qquad\text{for every }\varphi\in C^\infty_c(V).
\end{equation*}
Let $x_V$ be the midpoint of $V$ and $Q(x):=\int_{x_V}^x(h-\lambda u-\mathcal R)\,dt$, which is Lipschitz on $V$. The distributional derivative of $u'+\mathcal Pw-cu+Q$ vanishes in $V$, so there is a constant $C_V$ with
\begin{equation}\label{eq:localized}
u'=cu-\mathcal Pw-Q+C_V \qquad\text{a.e. in } V,
\end{equation}
and $|C_V|$ is controlled by the $L^1(V)$ norms of the other terms.

Next we prove that $u'\in L^\infty_{\mathrm{loc}}(U)$. Assume that $u'\in L^q(W)$ for some $q\in[2,\infty)$. Then $w'=\eta'u+\eta u'\in L^q(\R)$ has compact support, and by \eqref{eq:primitive-Lq} it suffices to estimate $k_s*|w'|$. Since $\frac1s<\frac1{2s-1}$, Lemma \ref{lem:primitive-est}(i) gives $k_s\in L^{1/s}(\R)$. Young's inequality for convolutions gives
\begin{equation*}
k_s*|w'|\in L^r(\R), \qquad \frac1r:=\max\Bigl\{\frac1q-(1-s),\,0\Bigr\},
\end{equation*}
where in the case $\frac1q\le1-s$ we use that $w'\in L^{1/(1-s)}(\R)$, because it has compact support. By \eqref{eq:localized}, $u'\in L^r(V)$. Each step decreases $\frac1q$ by $1-s$, so starting from $q=2$, after at most $\lceil\frac1{2(1-s)}\rceil$ steps we obtain $u'\in L^\infty$ on a smaller interval. Since every step passes from an interval $W$ to a smaller interval $V\Subset W$ and their number depends only on $s$, we conclude that for every open interval $W'\Subset U$
\begin{equation}\label{eq:gradient-bound}
\|u'\|_{L^\infty(W')}\le C\bigl(\|h\|_{L^\infty(U)}+\|u\|_{L^\infty(\R)}\bigr).
\end{equation}

We now prove (a). Let $U'\Subset U$ be an open interval, choose open intervals $U'\Subset V\Subset W\Subset U$, and let $\eta$, $w=\eta u$, $\mathcal R$ and $Q$ be as in the derivation of \eqref{eq:localized}, with $V_1$ between $V$ and $W$. By \eqref{eq:gradient-bound}, $w\in W^{1,\infty}(\R)$, so by \eqref{eq:P-Riesz} and (T1), $\mathcal Pw\in C^{0,2-2s}(\R)$. Since $u$ and $Q$ are Lipschitz on $V$, \eqref{eq:localized} gives $u'\in C^{0,\beta}(\overline V)$ with $\beta=2-2s$. If $u'\in C^{0,\beta}$ on an interval, for some $\beta\in(0,1)$, then $w'=\eta'u+\eta u'\in C^{0,\beta}(\R)$ for a cut-off $\eta$ supported in that interval, and by \eqref{eq:P-Riesz} and (T2), with $\sigma=2s-1$, $\mathcal Pw\in C^{0,\beta+2-2s}$ on a smaller interval, as long as $\beta<2s-1$. By \eqref{eq:localized}, written with the new cut-off, and since $u$ is absolutely continuous, $u'$ gains the H\"older exponent $2-2s$ at each step. Once $\beta>2s-1$, (T2) gives $\mathcal Pw\in C^1$ on a smaller interval, and then $u'$ is Lipschitz there, so that $u'\in C^{0,\alpha}$ for every $\alpha<1$. After finitely many steps, whose number depends only on $s$ and $\alpha$, we obtain (a), and all the estimates are linear in $\|h\|_{L^\infty(U)}+\|u\|_{L^\infty(\R)}$.

Finally, we prove (b). Assume that $h\in C^{0,\alpha}_{\mathrm{loc}}(U)$, and take the intervals above inside $U''$. Then $Q'=h-\lambda u-\mathcal R\in C^{0,\alpha}(\overline V)$. By (a), $u'\in C^{0,\beta}$ for every $\beta<1$, and we fix $\beta\in(2s-1,1)$. By \eqref{eq:P-Riesz} and (T2), $\mathcal Pw\in C^{1,\beta+1-2s}$ on a smaller interval, and \eqref{eq:localized} gives $u\in C^2$ there, with
\begin{equation*}
u''=c\,u'-(\mathcal Pw)'-Q'\in C^{0,\varpi}, \qquad \varpi:=\min\{\beta+1-2s,\alpha\}.
\end{equation*}
If $\varpi<\alpha$, then $w''\in C^{0,\varpi}(\R)$ for a new cut-off, and by \eqref{eq:P-Riesz}, (T3) and (T2), $(\mathcal Pw)'=K_s\,\mathcal I_{2s-1}(w'')$ belongs to $C^{0,\varpi+2-2s}$ if $\varpi+2-2s<1$, and is Lipschitz otherwise, on a smaller interval, where \eqref{eq:localized} is written with the new cut-off. Thus $u''$ gains the exponent $2-2s$ at each step, and after finitely many steps $u''\in C^{0,\alpha}(\overline{U'})$, with the estimate in (b). Covering $U$ by such intervals, $u\in C^{2,\alpha}_{\mathrm{loc}}(U)$, and since $h$ is continuous, Lemma \ref{lem:consistency}, which applies verbatim in $U$, shows that \eqref{eq:local-eq} holds pointwise in $U$.
\end{proof}

\begin{corollary}\label{cor:nonlinear}
Let $s\in(\frac12,1)$, $c\in\R$, $g\in C^1(\R)$, let $U$ be an open interval and let $u\in H^1_{\mathrm{loc}}(U)\cap L^\infty(\R)$ be a local weak solution of $\Lc u=g(u)$ in $U$. Then $u\in C^{2,\alpha}_{\mathrm{loc}}(U)$ for every $\alpha\in(0,1)$, the equation holds pointwise in $U$, and for every $r\in(0,1]$ and every $x_0$ with $(x_0-3r,x_0+3r)\subseteq U$,
\begin{equation}\label{eq:uniform-bound}
\|u\|_{C^{2,\alpha}([x_0-r,x_0+r])}\le C,
\end{equation}
where $C$ depends only on $s$, $\alpha$, $r$, an upper bound for $|c|$, $M:=\|u\|_{L^\infty(\R)}$ and $\|g\|_{C^1([-M,M])}$. In particular, every bounded function $u\in C^2(\R)$ which satisfies $\Lc u=g(u)$ in $\R$ belongs to $C^{2,\alpha}(\R)$, and $u'$ and $u''$ are bounded and uniformly continuous on $\R$.
\end{corollary}

\begin{proof}
Theorem \ref{thm:regularity}(a), applied with $h=g(u)$ in $(x_0-3r,x_0+3r)$, bounds $u$ in $C^{1,\frac12}([x_0-2r,x_0+2r])$. Then $g(u)$ is Lipschitz on this interval, and Theorem \ref{thm:regularity}(b) in $(x_0-2r,x_0+2r)$ gives \eqref{eq:uniform-bound}. The constant does not depend on $x_0$, because the operator is invariant under translations. If $u\in C^2(\R)\cap L^\infty(\R)$ solves the equation in $\R$, then $u$ is a local weak solution in every bounded interval by Lemma \ref{lem:consistency}, and \eqref{eq:uniform-bound} with $r=1$ at every $x_0\in\R$ gives the last statement.
\end{proof}

\begin{corollary}\label{cor:compactness}
Let $s\in(\frac12,1)$, let $U$ be an open interval and let $(u_n)$ be measurable functions with $\sup_n\|u_n\|_{L^\infty(\R)}<\infty$ which converge pointwise in $\R$ to a function $u$. Assume that, for some $\alpha\in(0,1)$ and every compact set $K\subset U$, there are $n_K$ and $C_K$ such that $\|u_n\|_{C^{2,\alpha}(K)}\le C_K$ for $n\ge n_K$. Then $u\in C^2(U)$, $u_n\to u$ in $C^2_{\mathrm{loc}}(U)$, and $(-\Delta)^su_n\to(-\Delta)^su$ locally uniformly in $U$.
\end{corollary}

\begin{proof}
By the Arzel\`a--Ascoli theorem and a diagonal argument, every subsequence of $(u_n)$ has a further subsequence converging in $C^2_{\mathrm{loc}}(U)$, and its limit is $u$. Hence $u\in C^2(U)$ and the whole sequence converges in $C^2_{\mathrm{loc}}(U)$. Let $K\subset U$ be compact and $\delta>0$ with $K_\delta:=K+[-\delta,\delta]\subset U$. For $n\ge n_{K_\delta}$ the function $v_n:=u_n-u$ is of class $C^2$ on $K_\delta$, and for $x\in K$
\begin{equation*}
(-\Delta)^sv_n(x)=\frac{c_{1,s}}2\int_{|z|<\delta}\frac{2v_n(x)-v_n(x+z)-v_n(x-z)}{|z|^{1+2s}}\,dz+c_{1,s}\int_{|z|\ge\delta}\frac{v_n(x)-v_n(x+z)}{|z|^{1+2s}}\,dz.
\end{equation*}
The first integral is bounded by $C\delta^{2-2s}\|v_n''\|_{L^\infty(K_\delta)}$, which tends to $0$. In the second one, the term with $v_n(x)$ tends to $0$ uniformly on $K$, and the term with $v_n(x+z)$ is bounded by
\begin{equation*}
c_{1,s}\int_\R|u_n(y)-u(y)|\,m(y)\,dy, \qquad m(y):=\sup_{x\in K}|x-y|^{-1-2s}\mathbf 1_{\{|x-y|\ge\delta\}}.
\end{equation*}
The function $m$ is integrable, and $(u_n)$ is uniformly bounded and converges pointwise to $u$. This tends to $0$ by dominated convergence.
\end{proof}

\begin{lemma}\label{lem:derivative}
Let $s\in(\frac12,1)$, $c\in\R$, $g\in C^1(\R)$, and let $u\in C^2(\R)\cap L^\infty(\R)$ satisfy $\Lc u=g(u)$ in $\R$. Then $u\in C^3(\R)$, and $v:=u'$ is bounded, of class $C^2$, and satisfies
\begin{equation}\label{eq:linearized}
\Lc v=g'(u)\,v \quad\text{in } \R.
\end{equation}
If moreover $u$ is nondecreasing and not constant, then $u'>0$ in $\R$.
\end{lemma}

\begin{proof}
We first give a formula for $(-\Delta)^s$ on functions of class $C^{1,\alpha}$. Fix $\alpha\in(2s-1,1)$. By Corollary \ref{cor:nonlinear}, $u\in C^{2,\alpha}(\R)$. For a bounded function $\phi\in C^{1,\alpha}(\R)$ the principal value in \eqref{eq:frac-lap} equals the absolutely convergent integral
\begin{equation*}
(-\Delta)^s\phi(x)=c_{1,s}\int_\R\frac{\phi(x)-\phi(x+z)+z\phi'(x)\mathbf 1_{\{|z|<1\}}}{|z|^{1+2s}}\,dz,
\end{equation*}
because the added term is odd and the numerator is bounded by $[\phi']_\alpha|z|^{1+\alpha}$ for $|z|<1$, with $1+\alpha-1-2s>-1$.

Next we differentiate the equation. Let $D_hu:=(u(\cdot+h)-u)/h$ for $h\ne0$. By translation invariance, $(-\Delta)^sD_hu=D_h(-\Delta)^su$. Since $D_hu$ is an average of translates of $u'$,
\begin{equation*}
\|D_hu\|_{L^\infty}\le\|u'\|_{L^\infty}, \qquad [(D_hu)']_\alpha\le[u'']_\alpha,
\end{equation*}
and $D_hu\to u'$, $(D_hu)'\to u''$ uniformly on $\R$ as $h\to0$, because $u''$ is uniformly continuous. Hence the integrand in the previous formula for $(-\Delta)^s\phi$ with $\phi=D_hu$ converges pointwise to the one with $\phi=u'$, and it is bounded by $[u'']_\alpha|z|^{\alpha-2s}$ for $|z|<1$ and by $2\|u'\|_{L^\infty}|z|^{-1-2s}$ for $|z|\ge1$. By dominated convergence,
\begin{equation*}
\lim_{h\to0}D_h\bigl((-\Delta)^su\bigr)(x)=\lim_{h\to0}(-\Delta)^sD_hu(x)=(-\Delta)^su'(x) \qquad\text{for every } x\in\R,
\end{equation*}
and the same argument shows that $(-\Delta)^su'$ is continuous. Therefore $(-\Delta)^su\in C^1(\R)$ with derivative $(-\Delta)^su'$, and
\begin{equation*}
u''=(-\Delta)^su+cu'-g(u)\in C^1(\R).
\end{equation*} Differentiating the equation gives \eqref{eq:linearized}.

Finally, we prove that $u'>0$ when $u$ is nondecreasing and not constant. In this case $v\ge0$ and $v\not\equiv0$. If $v(x_0)=0$, then $x_0$ is a global minimum of $v$. Since $v$ is continuous and not identically $0$, Lemma \ref{lem:min-point} gives $v'(x_0)=0$, $v''(x_0)\ge0$ and $(-\Delta)^sv(x_0)<0$. Then $\Lc v(x_0)<0=g'(u(x_0))v(x_0)$, which contradicts \eqref{eq:linearized}.
\end{proof}

\subsection{The integrated equation}

The next lemma plays the role of \cite[Lemma~3.1 and Remark~3.1]{GH}, where the integrability of the reaction is obtained by integrating $(-\Delta)^su$ over $(-R,R)$. For monotone fronts of $(-\Delta)^s$ on the whole line, identity \eqref{eq:integrated} and the relations $c=\int g(u)$ and $c\,u\ge\mathcal Pu$ of Corollary \ref{cor:fronts} are \cite[Lemma~3.4(a),(b)]{FQ} and its proof. Here we need it on half-lines and with the local term.

\begin{lemma}\label{lem:integrated}
Let $s\in(\frac12,1)$, $c\in\R$ and $y_0\in(-\infty,+\infty]$. Let $u:\R\to\R$ be bounded, measurable and nondecreasing, of class $C^2$ in $(-\infty,y_0)$, with $u'$ and $u''$ bounded on $(-\infty,y_1)$ for every $y_1<y_0$. Assume that $\Lc u=h$ in $(-\infty,y_0)$ for a nonnegative function $h\in C((-\infty,y_0))$. Then $\ell^-:=u(-\infty)$ exists, $h\in L^1((-\infty,y))$ for every $y<y_0$, and
\begin{equation}\label{eq:integrated}
c\bigl(u(y)-\ell^-\bigr)=\int_{-\infty}^yh(x)\,dx+u'(y)+\mathcal Pu(y), \qquad y<y_0.
\end{equation}
If $y_0=+\infty$ and $u'$, $u''$ are bounded on $\R$, then $h\in L^1(\R)$ and $c\bigl(u(+\infty)-\ell^-\bigr)=\int_\R h\,dx$.
\end{lemma}

\begin{proof}
The limit $\ell^-$ exists because $u$ is monotone and bounded. For $x<y_1-1$ and $t\in(0,1]$, Taylor's formula gives
\begin{equation*}
|u'(x)|\le\frac{|u(x+t)-u(x)|}t+\frac t2\sup_{(-\infty,y_1)}|u''|.
\end{equation*}
Letting first $x\to-\infty$ and then $t\to0$, we obtain $u'(x)\to0$ as $x\to-\infty$. By Lemma \ref{lem:primitive}(ii), $\mathcal Pu\in C^1((-\infty,y_0))$ and $(\mathcal Pu)'=-(-\Delta)^su$ there. Integrating the equation over $(x,y)$, with $x<y<y_0$,
\begin{equation*}
-u'(y)+u'(x)-\mathcal Pu(y)+\mathcal Pu(x)+c\bigl(u(y)-u(x)\bigr)=\int_x^yh\,dt.
\end{equation*}
As $x\to-\infty$ we have $u'(x)\to0$, $\mathcal Pu(x)\to0$ by Lemma \ref{lem:primitive}(iii), and $u(x)\to\ell^-$. Since $h\ge0$, the right-hand side increases to $\int_{-\infty}^yh$, which is therefore finite, and \eqref{eq:integrated} follows. If $y_0=+\infty$, we let $y\to+\infty$ in \eqref{eq:integrated}, using that $u'(y)\to0$, by the same argument, and $\mathcal Pu(y)\to0$.
\end{proof}

\begin{corollary}\label{cor:fronts}
Let $s\in(\frac12,1)$, $c\in\R$, and let $g\in C^1(\R)$ with $g\ge0$ on $[0,1]$.
\begin{enumerate}
\item[(i)] Let $u\in C^2(\R)$ be a nondecreasing solution of $\Lc u=g(u)$ in $\R$ with values in $[0,1]$, and let $\ell^\pm:=u(\pm\infty)$. Then $g(u)\in L^1(\R)$, $g(\ell^-)=g(\ell^+)=0$ and $c(\ell^+-\ell^-)=\int_\R g(u)\,dx$.
\item[(ii)] If $u$ is a front of $\Lc u=g(u)$ and $g$ is positive somewhere in $(0,1)$, then
\begin{equation*}
c=\int_\R g\bigl(u(x)\bigr)\,dx>0, \qquad c\,u(y)\ge\mathcal Pu(y) \qquad\text{and}\qquad u'(y)\le c\,u(y) \quad\text{for every } y\in\R.
\end{equation*}
\end{enumerate}
\end{corollary}

\begin{proof}
By Corollary \ref{cor:nonlinear}, $u'$ and $u''$ are bounded on $\R$, so Lemma \ref{lem:integrated} applies with $y_0=+\infty$ and $h=g(u)$. Since $g(u(x))\to g(\ell^\pm)$ as $x\to\pm\infty$ and $g(u)\in L^1(\R)$, we get $g(\ell^\pm)=0$, which proves (i). In (ii), $\ell^-=0$ and $\ell^+=1$, and $u$ takes every value in $(0,1)$, so $g(u)$ is positive on a nonempty open set and $c=\int g(u)>0$. Finally, \eqref{eq:integrated} with $\ell^-=0$, together with $g(u)\ge0$ and $u'\ge0$, gives $cu(y)\ge\mathcal Pu(y)$. The same identity, together with $g(u)\ge0$ and $\mathcal Pu\ge0$, gives $u'\le cu$.
\end{proof}

\section{Barriers and combustion fronts}\label{sec:combustion}

In this section we construct the barriers used in the rest of the paper, and we solve the combustion problem, which is the first step in the construction of fronts in Section \ref{sec:existence}. Throughout this section $s\in(\frac12,1)$.

\subsection{The barrier with power decay}

Let
\begin{equation*}
\Gamma(x):=\begin{cases}|x|^{-(2s-1)}, & x\le-1,\\[2pt] 1, & x>-1.\end{cases}
\end{equation*}
The function $\Gamma$ is continuous, nondecreasing and smooth on $\R\setminus\{-1\}$, and for $x<-1$
\begin{equation}\label{eq:Gamma-derivatives}
\Gamma'(x)=(2s-1)|x|^{-2s}, \qquad \Gamma''(x)=2s(2s-1)|x|^{-2s-1}.
\end{equation}

Part (i) of the next lemma is \cite[Lemma~2.2]{MRS} with $\beta=2s-1\in(0,1)$, see also \cite[Lemma~3.6]{GH}. In \cite{MRS} the expansion is stated for $(-\Delta)^s\Gamma+c\,\Gamma'$, with the normalization \eqref{eq:frac-lap}, and the term $c\,\Gamma'(x)=c(2s-1)|x|^{-2s}$ is explicit.

\begin{lemma}\label{lem:Gamma-asymp}
Let $s\in(\frac12,1)$.
\begin{enumerate}
\item[(i)] As $x\to-\infty$,
\begin{equation*}
(-\Delta)^s\Gamma(x)=-\frac{c_{1,s}}{2s}|x|^{-2s}+O\bigl(|x|^{1-4s}\bigr).
\end{equation*}
\item[(ii)] There is $D_\Gamma>0$, depending only on $s$, such that $(-\Delta)^s\Gamma(x)\ge-D_\Gamma$ for every $x<-1$.
\item[(iii)] $(-\Delta)^s\Gamma(x)\ge0$ for every $x>-1$.
\end{enumerate}
\end{lemma}

Since $1-4s<-2s$, part (i) says that $(-\Delta)^s\Gamma(x)=-\frac{c_{1,s}}{2s}|x|^{-2s}+o(|x|^{-2s})$ as $x\to-\infty$.

\begin{proof}
(ii) Let $\eta\in C^\infty(\R)$ with $0\le\eta\le1$, $\eta=1$ near $0$ and $\eta=0$ on $[1,\infty)$, and
\begin{equation*}
\omega(t):=(2s-1)\bigl(1+2s(t+1)\bigr)\eta(t+1), \qquad t\ge-1.
\end{equation*}
Then $\omega\ge0$, $\omega=0$ on $[0,\infty)$, $\omega(-1)=2s-1$ and $\omega'(-1)=2s(2s-1)$. Let
\begin{equation*}
\mathcal G(x):=\begin{cases}\Gamma(x), & x\le-1,\\[2pt] 1+\displaystyle\int_{-1}^x\omega(t)\,dt, & x>-1.\end{cases}
\end{equation*}
By \eqref{eq:Gamma-derivatives}, $\mathcal G\in C^2(\R)$, and $\mathcal G$, $\mathcal G''$ are bounded. Splitting at $|z|=1$,
\begin{equation*}
|(-\Delta)^s\mathcal G(x)|\le\frac{c_{1,s}}2\|\mathcal G''\|_{L^\infty}\int_{|z|<1}|z|^{1-2s}\,dz+2c_{1,s}\|\mathcal G\|_{L^\infty}\int_{|z|\ge1}\frac{dz}{|z|^{1+2s}}=:D_\Gamma
\end{equation*}
for every $x\in\R$. For $x<-1$ we have $\Gamma(x)=\mathcal G(x)$ and $\Gamma\le\mathcal G$, so $(-\Delta)^s\Gamma(x)\ge(-\Delta)^s\mathcal G(x)\ge-D_\Gamma$.

(iii) For $x>-1$, $\Gamma$ is constant near $x$ and $\Gamma(x)=1\ge\Gamma(y)$ for every $y$, so $(-\Delta)^s\Gamma(x)=c_{1,s}\int(1-\Gamma(y))|x-y|^{-1-2s}\,dy\ge0$.
\end{proof}

\begin{proposition}\label{prop:Gamma-super}
Let $s\in(\frac12,1)$, $q>1$ with $(2s-1)q\ge2s$, and $A>0$. Let $g\in C([0,1])$ satisfy
\begin{equation}\label{eq:g-hyp}
0\le g(\tau)\le A\tau^q \quad\text{for } \tau\in[0,1], \qquad g(1)=0.
\end{equation}
There is $c_\Gamma=c_\Gamma(s,A)>0$, independent of $q$ and $g$ and nondecreasing with respect to $A$, such that, for every $c\ge c_\Gamma$ and every $x\in\R\setminus\{-1\}$,
\begin{equation}\label{eq:Gamma-super}
-\Gamma''(x)+(-\Delta)^s\Gamma(x)+c\,\Gamma'(x)-g\bigl(\Gamma(x)\bigr)\ge0.
\end{equation}
\end{proposition}

\begin{proof}
By Lemma \ref{lem:Gamma-asymp}(i) there is $\Lambda_0\ge4$, depending only on $s$, such that
\begin{equation}\label{eq:A0}
(-\Delta)^s\Gamma(x)\ge-\Bigl(\frac{c_{1,s}}{2s}+\frac14\Bigr)|x|^{-2s} \qquad\text{for every } x\le-\Lambda_0.
\end{equation}
Let $\Lambda_1:=\max\{\Lambda_0,8s(2s-1)\}$ and
\begin{equation*}
c_\Gamma:=\max\Bigl\{\frac1{2s-1}\Bigl(\frac{c_{1,s}}{2s}+\frac14+A+1\Bigr),\ \frac{\Lambda_1^{2s}}{2s-1}\bigl(2s(2s-1)+D_\Gamma+A\bigr)\Bigr\}.
\end{equation*}
Both quantities are nondecreasing with respect to $A$. Let $c\ge c_\Gamma$.

Let first $x\le-\Lambda_1$. We have $\Gamma(x)\le1$, and since $(2s-1)q\ge2s$, \eqref{eq:g-hyp} gives
\begin{equation*}
g\bigl(\Gamma(x)\bigr)\le A|x|^{-(2s-1)q}\le A|x|^{-2s}.
\end{equation*}
By \eqref{eq:Gamma-derivatives}, \eqref{eq:A0}, $c(2s-1)\ge\frac{c_{1,s}}{2s}+\frac14+A+1$ and $|x|\ge8s(2s-1)$,
\begin{equation*}
\begin{split}
-\Gamma''(x)+{}&(-\Delta)^s\Gamma(x)+c\,\Gamma'(x)-g\bigl(\Gamma(x)\bigr)\\
&\ge\Bigl(c(2s-1)-\Bigl(\frac{c_{1,s}}{2s}+\frac14\Bigr)-A\Bigr)|x|^{-2s}-2s(2s-1)|x|^{-2s-1}\\
&\ge\Bigl(1-\frac{2s(2s-1)}{|x|}\Bigr)|x|^{-2s}\ge\frac34|x|^{-2s}.
\end{split}
\end{equation*}
This covers both the case $(2s-1)q>2s$, in which the reaction is of lower order, and the critical case $(2s-1)q=2s$, in which it has the same order as the linear terms.

Let now $-\Lambda_1<x<-1$. By \eqref{eq:Gamma-derivatives} and Lemma \ref{lem:Gamma-asymp}(ii),
\begin{equation*}
\Gamma''(x)\le2s(2s-1), \qquad \Gamma'(x)\ge(2s-1)\Lambda_1^{-2s}, \qquad (-\Delta)^s\Gamma(x)\ge-D_\Gamma,
\end{equation*}
and $g(\Gamma(x))\le A$. Hence, by the choice of $c_\Gamma$,
\begin{equation*}
-\Gamma''(x)+(-\Delta)^s\Gamma(x)+c\,\Gamma'(x)-g\bigl(\Gamma(x)\bigr)\ge c(2s-1)\Lambda_1^{-2s}-2s(2s-1)-D_\Gamma-A\ge0.
\end{equation*}

Finally, let $x>-1$. Here $\Gamma'(x)=\Gamma''(x)=0$ and $g(\Gamma(x))=g(1)=0$, so the left-hand side of \eqref{eq:Gamma-super} equals $(-\Delta)^s\Gamma(x)$, which is nonnegative by Lemma \ref{lem:Gamma-asymp}(iii).
\end{proof}

\begin{remark}\label{rem:admissible-g}
Proposition \ref{prop:Gamma-super} applies to the following nonlinearities.
\begin{enumerate}
\item[(a)] If $f$ satisfies Hypothesis \ref{hyp:f} and $s\ge s(p)$, then every $g\in C([0,1])$ with $0\le g\le f$ satisfies \eqref{eq:g-hyp} with $q=p$ and $A=\bar A:=\max\{A_2,\theta^{-p}\max_{[0,1]}f\}$. Indeed $f(\tau)\le A_2\tau^p$ on $[0,\theta]$, $f(\tau)\le\max f\,(\tau/\theta)^p$ on $[\theta,1]$, and $(2s-1)p\ge2s$ by \eqref{eq:equiv-sp}.
\item[(b)] Let $F\in C^1(\R)$ vanish on $(-\infty,\rho]$ for some $\rho\in(0,1)$, be positive on $(\rho,1)$ and satisfy $F(1)=0$. Then $g=F$ satisfies \eqref{eq:g-hyp} with $q=\frac{2s}{2s-1}$ and $A=\rho^{-q}\max_{[0,1]}F$, since $F(\tau)\le\max F\,(\tau/\rho)^q$ on $[\rho,1]$.
\end{enumerate}
\end{remark}

\begin{lemma}\label{lem:scaled}
Let $s\in(\frac12,1)$ and $\underline c>0$. There is $\varepsilon\in(0,1]$, depending only on $s$ and $\underline c$, such that $\Gamma_\varepsilon(x):=\Gamma(\varepsilon x)$ satisfies, for every $c\ge \underline c$,
\begin{equation}\label{eq:scaled}
-\Gamma_\varepsilon''(x)+(-\Delta)^s\Gamma_\varepsilon(x)+c\,\Gamma_\varepsilon'(x)\ge0 \qquad\text{for every } x<-\frac1\varepsilon.
\end{equation}
\end{lemma}

\begin{proof}
A change of variables gives
\begin{equation*}
(-\Delta)^s\Gamma_\varepsilon(x)=\varepsilon^{2s}\bigl((-\Delta)^s\Gamma\bigr)(\varepsilon x),\qquad \Gamma_\varepsilon'(x)=\varepsilon\Gamma'(\varepsilon x),\qquad \Gamma_\varepsilon''(x)=\varepsilon^2\Gamma''(\varepsilon x).
\end{equation*} Since $\Gamma'\ge0$, it suffices to consider $c=\underline c$. Let $y:=\varepsilon x<-1$. If $y\le-\Lambda_0$, by \eqref{eq:Gamma-derivatives} and \eqref{eq:A0} the left-hand side of \eqref{eq:scaled} is at least
\begin{equation*}
|y|^{-2s}\Bigl(\underline c(2s-1)\varepsilon-\Bigl(\frac{c_{1,s}}{2s}+\frac14\Bigr)\varepsilon^{2s}-2s(2s-1)\varepsilon^2\Bigr).
\end{equation*}
If $-\Lambda_0<y<-1$, by \eqref{eq:Gamma-derivatives} and Lemma \ref{lem:Gamma-asymp}(ii) it is at least
\begin{equation*}
\underline c(2s-1)\Lambda_0^{-2s}\varepsilon-D_\Gamma\varepsilon^{2s}-2s(2s-1)\varepsilon^2.
\end{equation*}
Since $1<2s<2$, both quantities are positive for $\varepsilon$ small.
\end{proof}

\subsection{The truncated combustion problem}\label{subsec:truncated}

A function $F\in C^1(\R)$ is of combustion type if there is $\rho\in(0,1)$ such that
\begin{equation}\label{eq:combustion-type}
F=0 \ \text{ on } (-\infty,\rho], \qquad F>0 \ \text{ in } (\rho,1), \qquad F(1)=0, \qquad F'(1)<0.
\end{equation}
The values of $F$ outside $[0,1]$ play no role, since all the functions we consider take values in $[0,1]$. We consider the combustion problem
\begin{equation*}\label{eq:combustion-eq}\tag{$C_c$}
\Lc u=F(u) \quad\text{in } \R, \qquad u(-\infty)=0, \qquad u(+\infty)=1.
\end{equation*}

\begin{theorem}\label{thm:combustion}
Let $s\in(\frac12,1)$ and let $F$ be of combustion type. There is exactly one $c_F\in\R$ for which \eqref{eq:combustion-eq} has a front. Moreover $c_F>0$, the front is unique up to translation and strictly increasing, and $c_F\le c_\Gamma(s,A)$ whenever $F$ satisfies \eqref{eq:g-hyp} for some $A>0$ and some $q>1$ with $(2s-1)q\ge2s$.
\end{theorem}

For the fractional Laplacian, existence and uniqueness are due to Mellet, Roquejoffre and Sire \cite[Theorem~1.1]{MRS}. We fix $F$ as in \eqref{eq:combustion-type}, a pair $(q,A)$ with $(2s-1)q\ge2s$ for which $F$ satisfies \eqref{eq:g-hyp}, which exists by Remark \ref{rem:admissible-g}(b), and the constant $c_\Gamma=c_\Gamma(s,A)$ of Proposition \ref{prop:Gamma-super}.

Let $R>0$ and $c\in\R$. We consider the truncated problem
\begin{equation*}\label{eq:Tac}\tag{$T_{R,c}$}
\Lc u=F(u) \quad\text{in } I_R, \qquad u=0 \ \text{ on } (-\infty,-R], \qquad u=1 \ \text{ on } [R,\infty).
\end{equation*}
A solution of \eqref{eq:Tac} is a function $u\in C(\R)\cap C^2(I_R)$ with values in $[0,1]$ which satisfies \eqref{eq:Tac}, the equation holding pointwise in $I_R$.

\begin{lemma}\label{lem:truncated-existence}
Let $R>0$ and $c\in\R$.
\begin{enumerate}
\item[(i)] Problem \eqref{eq:Tac} has exactly one solution $u_{R,c}$. Moreover $u_{R,c}\in\mathcal A_R\cap C^{2,\alpha}_{\mathrm{loc}}(I_R)$ for every $\alpha\in(0,1)$, $0<u_{R,c}<1$ in $I_R$, and $u_{R,c}$ is strictly increasing on $[-R,R]$.
\item[(ii)] If $c'<c''$, then $u_{R,c'}\ge u_{R,c''}$ in $\R$, and the map $c\mapsto u_{R,c}(0)$ is continuous.
\item[(iii)] Let $M\ge2$ satisfy $M^{-(2s-1)}<\min\{\rho,1-\rho\}$, and let $R\ge M+1$. Then
\begin{equation}\label{eq:barriers}
u_{R,c}(0)<\rho \ \text{ if } c\ge c_\Gamma, \qquad u_{R,c}(0)>\rho \ \text{ if } c\le-c_\Gamma,
\end{equation}
and there is exactly one $c(R)\in(-c_\Gamma,c_\Gamma)$ such that $u_{R,c(R)}(0)=\rho$.
\end{enumerate}
\end{lemma}

\begin{proof}
For the fractional Laplacian, (i) and (ii) are \cite[Lemma~2.4]{MRS} and \cite[Lemma~3.5]{GH}, and (iii) is \cite[Lemma~2.5]{MRS} and \cite[Lemma~3.6]{GH}. We follow these proofs, and we only detail the changes.

We first prove existence in (i). Let $\lambda:=\|F'\|_{L^\infty(0,1)}$, let $T$ be the map of Lemma \ref{lem:iteration}, and define $u_0:=0$ and $u_{n+1}:=Tu_n$, so that $0\le u_n\le u_{n+1}\le1$. By Corollary \ref{cor:exterior}, $(u_n-\chi_R)$ is bounded in $X_R$, and by Lemma \ref{lem:Xa}(iii) a subsequence converges weakly in $X_R$ and uniformly in $\R$ to $u-\chi_R$, where $u$ is the pointwise limit of $(u_n)$. Letting $n\to\infty$ in $\mathcal B_\lambda(u_{n+1},\varphi)=\int_{I_R}(F(u_n)+\lambda u_n)\varphi$, we see that $u\in\mathcal A_R$ is a local weak solution of $\Lc u=F(u)$ in $I_R$, and Corollary \ref{cor:nonlinear} gives $u\in C^{2,\alpha}_{\mathrm{loc}}(I_R)$ and the equation pointwise in $I_R$.

The rest of (i) and (ii) rests on the sliding method of \cite{BN}, as in \cite[Lemma~2.4]{MRS}, where the contact points are handled by Lemma \ref{lem:touching}. Let $w$ be a solution of \eqref{eq:Tac}, and let $v\in C(\R)\cap C^2(I_R)$ take values in $[0,1]$, with $v=0$ on $(-\infty,-R]$, $v=1$ on $[R,\infty)$ and $\Lc v\le F(v)$ in $I_R$. We claim that
\begin{equation}\label{eq:sliding-trunc}
w(\cdot+\tau)\ge v \quad\text{in } \R \text{ for every } \tau>0.
\end{equation}
By Lemma \ref{lem:touching}, applied to $0$ and $w$ and to $v$ and $1$, we have $w>0$ and $v<1$ in $I_R$. The order \eqref{eq:sliding-trunc} holds for $\tau\ge2R$. Let $\tau_*$ be the infimum of the numbers $\tau>0$ such that it holds for every $\tau'\ge\tau$, and assume that $\tau_*>0$. By continuity $w(\cdot+\tau_*)\ge v$ in $\R$, and there are $\tau_k\uparrow\tau_*$ and $x_k$ with $w(x_k+\tau_k)<v(x_k)$. Then $v(x_k)>0$ and $w(x_k+\tau_k)<1$, so that $x_k\in(-R,R-\tau_k)$, and a subsequence converges to a point $x_0\in[-R,R-\tau_*]$ with $w(x_0+\tau_*)=v(x_0)$. This is excluded at $x_0=-R$, because $w(-R+\tau_*)>0=v(-R)$, at $x_0=R-\tau_*$, because $v(x_0)<1=w(R)$, and at the other points, which lie in $I_R$ together with $x_0+\tau_*$, by Lemma \ref{lem:touching}, which would give $w(\cdot+\tau_*)\equiv v$, false at $-R$. Hence $\tau_*=0$, and \eqref{eq:sliding-trunc} holds. Applying it twice gives uniqueness, and with $v=w=u_{R,c}$ it gives $u_{R,c}(\cdot+\tau)\ge u_{R,c}$. If $u_{R,c}(x_0+\tau)=u_{R,c}(x_0)$ for some $x_0\in I_R$ and $\tau>0$, then $x_0+\tau<R$, because $u_{R,c}<1$ in $I_R$, and Lemma \ref{lem:touching} gives $u_{R,c}(\cdot+\tau)\equiv u_{R,c}$, which is false at $-R$. Hence $u_{R,c}$ is strictly increasing on $[-R,R]$. For (ii), if $c'<c''$, then $v:=u_{R,c''}$ satisfies $\mathcal L_{c'}v=F(v)+(c'-c'')v'\le F(v)$ in $I_R$, and \eqref{eq:sliding-trunc} with $w=u_{R,c'}$ gives $u_{R,c'}\ge u_{R,c''}$. If $c_n\to c$, the bound of Corollary \ref{cor:exterior} for $u_{R,c_n}-\chi_R$ is uniform in $n$, and as in the existence part a subsequence of $(u_{R,c_n})$ converges uniformly to a solution of \eqref{eq:Tac}, which is $u_{R,c}$ by uniqueness. Hence $u_{R,c_n}(0)\to u_{R,c}(0)$.

We now prove (iii). The barriers of \cite[Lemma~3.6]{GH} are replaced by the translates of $\Gamma$ and of
\begin{equation*}
\Psi(x):=1-\Gamma(-x)=\begin{cases}0, & x\le1,\\[2pt] 1-x^{-(2s-1)}, & x>1.\end{cases}
\end{equation*}
For $c\ge c_\Gamma$, Proposition \ref{prop:Gamma-super} gives $\Lc\Gamma\ge F(\Gamma)$ in $\R\setminus\{-1\}$. For $c\le-c_\Gamma$ and $x>1$, since $(-\Delta)^s$ commutes with reflections and annihilates constants, Proposition \ref{prop:Gamma-super} with speed $-c\ge c_\Gamma$ gives
\begin{equation*}
\Lc\Psi(x)=-\Bigl[-\Gamma''(-x)+(-\Delta)^s\Gamma(-x)-c\,\Gamma'(-x)\Bigr]\le-F\bigl(\Gamma(-x)\bigr)\le0\le F\bigl(\Psi(x)\bigr),
\end{equation*}
and for $x<1$ we have $\Lc\Psi(x)=-c_{1,s}\int_\R\Psi(y)|x-y|^{-1-2s}\,dy\le0=F(\Psi(x))$. We slide $\Gamma(\cdot+t-M)$ and $\Psi(\cdot+M-t)$ from $t=+\infty$ down to $t=0$, as in \cite[Lemma~3.6]{GH}. Since $R\ge M+1$, the two functions only have to be compared with $u_{R,c}$ on subsets of $[-R,R]$. At the point where a barrier is not smooth it equals $1$, respectively $0$, and the order is strict there because $0<u_{R,c}<1$ in $I_R$. At the other points Lemma \ref{lem:touching} excludes a contact. This gives
\begin{align*}
u_{R,c}(0)&\le\Gamma(-M)=M^{-(2s-1)}<\rho &&\text{if } c\ge c_\Gamma,\\
u_{R,c}(0)&\ge\Psi(M)=1-M^{-(2s-1)}>\rho &&\text{if } c\le-c_\Gamma.
\end{align*}
By (ii) and the intermediate value theorem, there is $c(R)\in(-c_\Gamma,c_\Gamma)$ with $u_{R,c(R)}(0)=\rho$. If $c'<c''$ both had this property, then $u_{R,c'}\ge u_{R,c''}$, the second function is a sub-solution at speed $c'$, and they touch at $0$. Lemma \ref{lem:touching} gives $u_{R,c'}\equiv u_{R,c''}$, and subtracting the two equations, $(c'-c'')u_{R,c'}'\equiv0$ in $I_R$, which contradicts the strict monotonicity of $u_{R,c'}$.
\end{proof}

\subsection{Passage to the limit}

The passage to the limit $R\to\infty$ follows the classical scheme of Berestycki, Larrouturou and Lions \cite{BLL} and Berestycki and Nirenberg \cite{BN} for the Laplacian, in the form adapted to the fractional Laplacian in \cite[Proposition~3.1 and Lemmas~3.3--3.5]{MRS} and \cite[Theorem~3.2]{GH}. The second normalization at the level $\frac{1+\rho}2$, which is used to show that the limiting speed is positive, is that of \cite[Lemma~3.3]{MRS}, and the comparison with a rescaled power barrier, which gives $u(-\infty)=0$, is that of \cite[Lemma~3.4]{MRS}. There are two differences. The regularity estimates are those of Corollary \ref{cor:nonlinear}, which take the Laplacian and the drift into account. Moreover, instead of the identity $\int_\R(-\Delta)^su\,dx=0$ of \cite[Lemma~3.2]{MRS}, we use the integrated equation of Lemma \ref{lem:integrated}, which also applies when the limiting equation holds only on a half-line.

\begin{proposition}\label{prop:combustion-existence}
Problem \eqref{eq:combustion-eq} has a front for some speed $c_\infty\in(0,c_\Gamma]$.
\end{proposition}

\begin{proof}
Let $M$ be as in Lemma \ref{lem:truncated-existence}(iii), $R_n\to\infty$ with $R_n\ge M+1$, $c_n:=c(R_n)$ and $u_n:=u_{R_n,c_n}$, so that $c_n\in(-c_\Gamma,c_\Gamma)$ and $u_n(0)=\rho$.

We first pass to the limit in the equation. Up to a subsequence, $c_n\to c_\infty\in[-c_\Gamma,c_\Gamma]$, and by Helly's selection theorem $u_n\to u$ pointwise in $\R$, where $u$ is nondecreasing, $0\le u\le1$ and $u(0)=\rho$. Each $u_n$ is a local weak solution of $\mathcal L_{c_n}u_n=F(u_n)$ in $I_{R_n}$. Given a compact set $K\subset\R$, Corollary \ref{cor:nonlinear} with $r=1$ bounds $\|u_n\|_{C^{2,\alpha}(K)}$ independently of $n$ as soon as $K+[-3,3]\subset I_{R_n}$. By Corollary \ref{cor:compactness} with $U=\R$, $u\in C^2(\R)$, $u_n\to u$ in $C^2_{\mathrm{loc}}(\R)$ and $(-\Delta)^su_n\to(-\Delta)^su$ locally uniformly. Therefore $\mathcal L_{c_\infty}u=F(u)$ in $\R$.

Next we prove that $c_\infty>0$, using a second normalization. Let $\bar\rho:=\frac{1+\rho}2$. Since $u_n$ is continuous and strictly increasing on $[-R_n,R_n]$, with $u_n(0)=\rho<\bar\rho<1=u_n(R_n)$, there is a unique $x_n\in(0,R_n)$ with $u_n(x_n)=\bar\rho$. Let
\begin{equation*}
\psi_n:=u_n(x_n+\cdot).
\end{equation*}
Up to a subsequence, $R_n-x_n\to\bar R\in[0,\infty]$ and, by Helly's selection theorem, $\psi_n\to\psi$ pointwise in $\R$, where $\psi$ is nondecreasing, $0\le\psi\le1$, $\psi(0)=\bar\rho$ and $\psi=1$ on $(\bar R,\infty)$.

The function $\psi_n$ solves $\mathcal L_{c_n}\psi_n=F(\psi_n)$ in $(-R_n-x_n,R_n-x_n)$, and $-R_n-x_n\to-\infty$. For $y_1<\bar R$, the bound \eqref{eq:uniform-bound} with $r:=\min\{1,(\bar R-y_1)/4\}$, or $r=1$ if $\bar R=\infty$, bounds $\|\psi_n\|_{C^{2,\alpha}([x_0-r,x_0+r])}$ by a constant independent of $x_0\le y_1$ and of $n$, for every $n$ with $x_0-3r>-R_n-x_n$ and $y_1+3r<R_n-x_n$. Corollary \ref{cor:compactness} with $U=(-\infty,\bar R)$ shows that $\psi\in C^2((-\infty,\bar R))$, that $\mathcal L_{c_\infty}\psi=F(\psi)$ in $(-\infty,\bar R)$, and that $\psi'$ and $\psi''$ are bounded on $(-\infty,y_1)$ for every $y_1<\bar R$.

We now integrate this equation. By the properties of $\psi$ just obtained, Lemma \ref{lem:integrated} applies with $y_0=\bar R$ and $h=F(\psi)$, and since $\psi'\ge0$,
\begin{equation}\label{eq:psi-identity}
c_\infty\bigl(\psi(y)-\psi(-\infty)\bigr)\ge\int_{-\infty}^yF(\psi)\,dx+\mathcal P\psi(y), \qquad y<\bar R.
\end{equation}
 Suppose first that $\bar R=0$. For $y<0$ and $z>|y|$ we have $\psi(y+z)=1$ and $\psi(y)\le\bar\rho$. Keeping only these values of $z$ in \eqref{eq:primitive}, which is legitimate by Lemma \ref{lem:primitive}(i),
\begin{equation*}
\mathcal P\psi(y)\ge\frac{c_{1,s}}{2s}(1-\bar\rho)\int_{|y|}^\infty z^{-2s}\,dz=K_s(1-\bar\rho)|y|^{1-2s}\to+\infty \quad\text{as } y\to0^-,
\end{equation*}
whereas the left-hand side of \eqref{eq:psi-identity} is bounded by $|c_\infty|$. Hence $\bar R>0$. Then $\psi$ is continuous at $0$ with $\psi(0)\in(\rho,1)$, so $F(\psi)>0$ near $0$, and \eqref{eq:psi-identity} with $y\in(0,\bar R)$, together with $\mathcal P\psi\ge0$, gives $c_\infty(\psi(y)-\psi(-\infty))>0$. Therefore $c_\infty>0$.

Next we show that $u(-\infty)=0$, as in \cite[Lemma~3.4]{MRS}. Let $\varepsilon$ be given by Lemma \ref{lem:scaled} with $\underline c:=c_\infty/2$, and $V(x):=\Gamma(\varepsilon x-1)$. For $n$ large, $c_n\ge\underline c$, so that $\mathcal L_{c_n}V\ge0$ in $(-\infty,0)$, and $\mathcal L_{c_n}u_n=0$ in $H_n:=(-R_n,0)$, because $F(u_n)=0$ where $u_n\le\rho$. Since $V-u_n\ge0$ outside $H_n$, Theorem \ref{thm:maxprinciple} with $d=0$ gives $u_n(x)\le V(x)=(1+\varepsilon|x|)^{-(2s-1)}$ for $x\le0$. The same bound holds for $u$, and $u(-\infty)=0$.

Finally, we show that $u(+\infty)=1$. By Corollary \ref{cor:fronts}(i) with $g=F$, the limit $\ell^+=u(+\infty)$ satisfies $F(\ell^+)=0$ and $c_\infty\ell^+=\int_\R F(u)$. Since $\ell^+\ge\rho$, we have $\ell^+\in\{\rho,1\}$. If $\ell^+=\rho$, then $u\le\rho$, hence $F(u)\equiv0$ and $c_\infty\rho=0$, which contradicts $c_\infty>0$. Hence $\ell^+=1$.
\end{proof}

\subsection{Comparison with fronts and uniqueness}

The comparison argument below does not require any information on the decay of the fronts. The left tail is handled by the fact that $F$ vanishes near $0$, and the right tail by the sign of $F'$ near $1$. It adapts to the mixed operator the sliding arguments of \cite{Coville,CD} for convolution operators.

\begin{lemma}\label{lem:comparison}
Let $c\in\R$ and let $u\in C^2(\R)$ be bounded, with $0<u<1$, $u(-\infty)=0$, $u(+\infty)=1$ and $\Lc u\le F(u)$ in $\R$. Let $w\in C^2(\R)$ be uniformly continuous, with $0\le w\le1$, $w(-\infty)=0$, $w(+\infty)=1$ and $\Lc w\ge F(w)$ in $\R$. Then there is $\tau^*\in\R$ such that $w(\cdot+\tau^*)\equiv u$. In particular $\Lc u=F(u)$ and $\Lc w=F(w)$ in $\R$.
\end{lemma}

\begin{proof}
Since $F'(1)<0$, there is $\delta\in(0,1-\rho)$ such that $F$ is decreasing on $[1-\delta,1]$. Fix $x_-$ with $u\le\rho$ on $(-\infty,x_-]$. For $\tau\in\R$ let $w_\tau:=w(\cdot+\tau)$ and $z_\tau:=w_\tau-u$.

We first prove a comparison on the tails. Let $x_+>x_-$ be such that $u\ge1-\delta$ on $[x_+,\infty)$, and let $\tau\in\R$ be such that
\begin{equation}\label{eq:comparison-hyp}
z_\tau>0 \ \text{ on } [x_-,x_+] \qquad\text{and}\qquad w_\tau\ge1-\delta \ \text{ on } [x_+,\infty).
\end{equation}
We claim that $z_\tau\ge0$ in $\R$. Let $H:=(-\infty,x_-)\cup(x_+,\infty)$, $d:=0$ on $(-\infty,x_-)$, and
\begin{equation*}
d(x):=\begin{cases}-\dfrac{F(w_\tau(x))-F(u(x))}{w_\tau(x)-u(x)}, & w_\tau(x)\ne u(x),\\[8pt] 0, & w_\tau(x)=u(x),\end{cases} \qquad x\in(x_+,\infty).
\end{equation*}
Then $d\ge0$, because $w_\tau(x),u(x)\in[1-\delta,1]$ for $x>x_+$ and $F$ is decreasing on $[1-\delta,1]$. We check the assumptions of Theorem \ref{thm:maxprinciple}. The set $\R\setminus H=[x_-,x_+]$ has positive measure, and $z_\tau>0$ there by \eqref{eq:comparison-hyp}. The function $z_\tau$ is of class $C^2$ and bounded, and $z_\tau(x)\to0$ as $|x|\to\infty$. Since $\Lc z_\tau\ge F(w_\tau)-F(u)$, $F(u)=0$ in $(-\infty,x_-)$, and by the definition of $d$ in $(x_+,\infty)$,
\begin{align*}
\Lc z_\tau&\ge F(w_\tau)\ge0=-d\,z_\tau &&\text{in } (-\infty,x_-),\\
\Lc z_\tau&\ge F(w_\tau)-F(u)=-d\,z_\tau &&\text{in } (x_+,\infty).
\end{align*}
Theorem \ref{thm:maxprinciple} gives $z_\tau\ge0$.

Next we introduce the sliding set. Let $\mathcal T:=\{\tau\in\R \mid z_\tau\ge0 \text{ in } \R\}$, and fix $x_+$ as in the comparison on the tails. As $\tau\to+\infty$, $w_\tau\to1$ uniformly on $[x_-,\infty)$, and since $\max_{[x_-,x_+]}u<1$, condition \eqref{eq:comparison-hyp} holds for $\tau$ large. Hence $\mathcal T\ne\emptyset$. If $\tau_n\in \mathcal T$ and $\tau_n\to-\infty$, then $0\le z_{\tau_n}(0)=w(\tau_n)-u(0)\to-u(0)<0$, which is impossible. Hence $\mathcal T$ is bounded below, and since it is closed, $\tau^*:=\min \mathcal T$ exists.

We now conclude. If $z_{\tau^*}$ vanishes somewhere, Lemma \ref{lem:touching} gives $w_{\tau^*}\equiv u$. Suppose that $z_{\tau^*}>0$ in $\R$. Choose $x_+>x_-$ such that $u\ge1-\delta$ on $[x_+,\infty)$ and $w\ge1-\delta$ on $[x_++\tau^*-1,\infty)$, and let $m:=\min_{[x_-,x_+]}z_{\tau^*}>0$. By the uniform continuity of $w$ there is $\varepsilon_0\in(0,1)$ such that, for every $\varepsilon\in(0,\varepsilon_0)$, $z_{\tau^*-\varepsilon}>m/2$ on $[x_-,x_+]$ and $w_{\tau^*-\varepsilon}\ge1-\delta$ on $[x_+,\infty)$. By the comparison on the tails, $\tau^*-\varepsilon\in \mathcal T$, which contradicts the minimality of $\tau^*$.
\end{proof}

\begin{corollary}\label{cor:order}
Let $\bar u$ be a front of \hyperref[eq:combustion-eq]{$(C_{\bar c})$} for some $\bar c\in\R$. Let $c\in\R$ and let $w\in C^2(\R)$ be uniformly continuous, with $0\le w\le1$, $w(-\infty)=0$, $w(+\infty)=1$ and $\Lc w\ge F(w)$ in $\R$. Then $c\ge\bar c$.
\end{corollary}

\begin{proof}
Suppose that $c<\bar c$. By Lemma \ref{lem:derivative}, $\bar u'>0$, so $0<\bar u<1$ and $\Lc\bar u=F(\bar u)+(c-\bar c)\bar u'<F(\bar u)$ in $\R$. Lemma \ref{lem:comparison} with $u=\bar u$ gives $\Lc\bar u=F(\bar u)$, a contradiction.
\end{proof}

\begin{proof}[Proof of Theorem \ref{thm:combustion}]
By Proposition \ref{prop:combustion-existence}, a front exists. Let $u_1$ and $u_2$ be fronts of speeds $\hat c_1$ and $\hat c_2$. They are uniformly continuous by Corollary \ref{cor:nonlinear}, and Corollary \ref{cor:order} gives $\hat c_1\ge\hat c_2$ and $\hat c_2\ge\hat c_1$. Every front is strictly increasing by Lemma \ref{lem:derivative}, hence takes values in $(0,1)$, and Lemma \ref{lem:comparison} gives $u_1(\cdot+\tau^*)\equiv u_2$ for some $\tau^*$, and $c_F>0$ by Corollary \ref{cor:fronts}(ii). Finally, the construction of this section can be carried out with any pair $(q,A)$ with $(2s-1)q\ge2s$ for which $F$ satisfies \eqref{eq:g-hyp}, and it produces a front with speed at most $c_\Gamma(s,A)$. Since the speed is unique, $c_F\le c_\Gamma(s,A)$.
\end{proof}

In Lemma~\ref{lem:comparison} the function $w$ is not assumed to be monotone. Together with Corollary~\ref{cor:nonlinear}, this shows that every solution $u\in C^2(\R)$ of \hyperref[eq:combustion-eq]{$(C_{c_F})$} with values in $[0,1]$ is a translate of the front given by Theorem~\ref{thm:combustion}. By Corollary \ref{cor:order}, \eqref{eq:combustion-eq} has no solution, monotone or not, for $c<c_F$. Our arguments do not exclude nonmonotone solutions for $c>c_F$.

\section{Construction of fronts and the minimal speed}\label{sec:existence}

Throughout this section $f$ satisfies Hypothesis \ref{hyp:f} with $p>2$, and $s\in[s(p),1)$, so that $s\in(\frac12,1)$. Lemma \ref{lem:approximation} and the monotonicity of the speeds $c_k$ below hold for every $p>1$ and $s\in(\frac12,1)$, and we use this in Subsection \ref{sec:sharp}. We first approximate $f$ from below by combustion nonlinearities, which gives the front of minimal speed, and then we construct fronts of every speed larger than $c^*$.

\subsection{The minimal speed}

Fix a nondecreasing function $\zeta\in C^\infty(\R)$ with $\zeta=0$ on $(-\infty,1]$, $\zeta>0$ on $(1,\infty)$ and $\zeta=1$ on $[2,\infty)$, and set
\begin{equation*}
\rho_k:=\theta\,2^{-k-1}, \qquad F_k(\tau):=\zeta\Bigl(\frac \tau{\rho_k}\Bigr)f(\tau), \qquad k\ge1.
\end{equation*}

The approximation of a monostable reaction from below by combustion nonlinearities, with the minimal speed obtained as the limit of their speeds, is a classical device in the local theory, see Berestycki and Hamel \cite{BH02} and \cite{BHN05}. For non-local operators it was used by Coville \cite{CovilleThesis} and by Coville and Dupaigne \cite{CD}, and for $(-\Delta)^s$ in \cite{FQa}. The choice of $F_k$ is dictated by three requirements. First, $F_k$ is of combustion type, so that Theorem \ref{thm:combustion} gives exactly one speed $c_k$, with a front which is unique up to translation. Second, $F_k\le F_{k+1}\le f$, so that the front of $F_{k+1}$, and every solution of \eqref{eq:Pc}, is a super-solution for $F_k$, and Corollary \ref{cor:order} compares the speeds. This gives the monotonicity of $(c_k)$ and the minimality of $c^*$. Third, the functions $F_k$ are bounded in $C^1$ and satisfy \eqref{eq:g-hyp} with constants independent of $k$, which gives regularity estimates and a bound for $c_k$ that are uniform in $k$. The multiplicative cut-off $\zeta(\tau/\rho_k)$ is convenient for the last point. Differentiating it produces a factor $\rho_k^{-1}$, which is compensated by $f(\tau)\le A_2\tau^p$ with $p>1$, see Lemma \ref{lem:approximation}(d).

\begin{lemma}\label{lem:approximation}
The functions $F_k$ have the following properties.
\begin{enumerate}
\item[(a)] Each $F_k$ is of combustion type, with ignition temperature $\rho_k$.
\item[(b)] $0\le F_k\le F_{k+1}\le f$ on $[0,1]$.
\item[(c)] $\sup_{[0,1]}|f-F_k|\le A_2(2\rho_k)^p$.
\item[(d)] $\sup_k\|F_k\|_{C^1([-1,1])}<\infty$.
\end{enumerate}
\end{lemma}

\begin{proof}
(a) We have $F_k(\tau)=0$ for $\tau\le\rho_k$, and $F_k>0$ on $(\rho_k,1)$ by \eqref{eq:hyp-sign}. Since $2\rho_k<1$, $F_k=f$ near $\tau=1$, so $F_k(1)=0$ and $F_k'(1)=f'(1)<0$ by \eqref{eq:hyp-fprime}. (b) For $\tau\ge0$ we have $\tau/\rho_k\le \tau/\rho_{k+1}$, and $\zeta$ is nondecreasing with values in $[0,1]$. (c) The function $f-F_k=(1-\zeta(\tau/\rho_k))f$ vanishes for $\tau\ge2\rho_k$, and $2\rho_k\le\theta$, so \eqref{eq:hyp-power} applies. (d) We have
\begin{equation*}
F_k'(\tau)=\zeta\Bigl(\frac \tau{\rho_k}\Bigr)f'(\tau)+\frac1{\rho_k}\zeta'\Bigl(\frac \tau{\rho_k}\Bigr)f(\tau),
\end{equation*}
and the second term vanishes unless $\tau\in[\rho_k,2\rho_k]$, where, by \eqref{eq:hyp-power} and $p>1$, it is bounded by
\begin{equation*}
\|\zeta'\|_{L^\infty}A_2(2\rho_k)^p\rho_k^{-1}=2^p\|\zeta'\|_{L^\infty}A_2\rho_k^{p-1}\le2^p\|\zeta'\|_{L^\infty}A_2.
\end{equation*}
\end{proof}

By Theorem \ref{thm:combustion}, each $F_k$ has exactly one speed $c_k$. By Lemma \ref{lem:approximation}(b) and Remark \ref{rem:admissible-g}(a), every $F_k$ satisfies \eqref{eq:g-hyp} with $q=p$ and $A=\bar A$, and $(2s-1)p\ge2s$ because $s\ge s(p)$. Hence, by Theorem \ref{thm:combustion},
\begin{equation}\label{eq:ck-bound}
0<c_k\le\bar c_\Gamma:=c_\Gamma(s,\bar A) \qquad\text{for every } k.
\end{equation}
This is the only point of the construction where the assumption $s\ge s(p)$ is used.

\begin{theorem}\label{thm:existence}
Let $p>2$ and $s\in[s(p),1)$. The sequence $(c_k)$ is nondecreasing, and $c^*:=\lim_kc_k\in(0,\bar c_\Gamma]$ has the following properties.
\begin{enumerate}
\item[(i)] Problem \hyperref[eq:Pc]{$(P_{c^*})$} has a front.
\item[(ii)] For $c<c^*$, no function $u\in C^2(\R)$ with values in $[0,1]$, $u(-\infty)=0$ and $u(+\infty)=1$ solves $\Lc u=f(u)$ in $\R$, and every nondecreasing solution $u\in C^2(\R)$ of $\Lc u=f(u)$ in $\R$ with values in $[0,1]$ is constant, equal to $0$ or to $1$.
\end{enumerate}
In particular $c^*$ is the smallest $c$ for which \eqref{eq:Pc} has a front, and it does not depend on the approximating sequence $(F_k)$.
\end{theorem}

\begin{proof}
We first show that $(c_k)$ is nondecreasing. Let $v_{k+1}$ be a front of $F_{k+1}$. It is uniformly continuous by Corollary \ref{cor:nonlinear}, and $\mathcal L_{c_{k+1}}v_{k+1}=F_{k+1}(v_{k+1})\ge F_k(v_{k+1})$. Corollary \ref{cor:order} with $F=F_k$ gives $c_{k+1}\ge c_k$. By \eqref{eq:ck-bound}, the limit $c^*$ exists and $c^*\in(0,\bar c_\Gamma]$.

We now prove (i). Let $v_k$ be the front of $F_k$ normalized by $v_k(0)=\frac12$. By Lemma \ref{lem:approximation}(d), \eqref{eq:ck-bound} and Corollary \ref{cor:nonlinear}, the norms $\|v_k\|_{C^{2,\alpha}(K)}$ are bounded independently of $k$ for every compact set $K\subset\R$. By Helly's selection theorem and Corollary \ref{cor:compactness}, a subsequence converges pointwise and in $C^2_{\mathrm{loc}}(\R)$ to a nondecreasing function $u\in C^2(\R)$ with values in $[0,1]$ and $u(0)=\frac12$, and $(-\Delta)^sv_k\to(-\Delta)^su$ locally uniformly. By Lemma \ref{lem:approximation}(c),
\begin{equation*}
|F_k(v_k)-f(u)|\le A_2(2\rho_k)^p+\|f'\|_{L^\infty(0,1)}|v_k-u|\to0
\end{equation*}
locally uniformly, so $\mathcal L_{c^*}u=f(u)$ in $\R$. By Corollary \ref{cor:fronts}(i), $f(u(\pm\infty))=0$. Since $u(-\infty)\le\frac12\le u(+\infty)$ and the only zeros of $f$ in $[0,1]$ are $0$ and $1$, $u$ is a front of speed $c^*$.

Finally, we prove (ii). Let $c<c^*$ and suppose that $w\in C^2(\R)$ solves $\Lc w=f(w)$, with values in $[0,1]$, $w(-\infty)=0$ and $w(+\infty)=1$. Choose $k$ with $c_k>c$. The function $w$ is uniformly continuous, since it is continuous and has limits at $\pm\infty$, and $\Lc w=f(w)\ge F_k(w)$ by Lemma \ref{lem:approximation}(b). Corollary \ref{cor:order} with $F=F_k$ gives $c\ge c_k$, a contradiction. Finally, let $u$ be a nondecreasing solution of $\Lc u=f(u)$ with values in $[0,1]$. By Corollary \ref{cor:fronts}(i), $u(\pm\infty)\in\{0,1\}$. If $u(-\infty)=u(+\infty)$, then $u$ is constant. Otherwise $u$ is a front, which we have just excluded.
\end{proof}

\subsection{Fronts of speed larger than \texorpdfstring{$c^*$}{c*}}\label{subsec:larger}

In this subsection we prove that \eqref{eq:Pc} has a front for every $c\ge c^*$. We adapt the approach of Coville \cite[Section~2.5]{CovilleThesis} and of Coville and Dupaigne \cite{CD}, as in the proof of \cite[Theorem~2.2]{FQ} for $(-\Delta)^s$. The problem is first solved on a half-line, with a positive exterior value $\nu$ on its complement. Since $f(\nu)>0$, the constant $\nu$ is a sub-solution for every speed, and the solution increases from $\nu$ to $1$. When $\nu\to0$, a sliding argument with the front of speed $c^*$, which is a super-solution for every $c\ge c^*$, shows that the point where these solutions reach the value $\frac12$ goes to $+\infty$, and a translation gives a front in the limit.

Throughout this subsection $c\ge c^*$ is fixed, $u_*$ is a front of \hyperref[eq:Pc]{$(P_{c^*})$}, given by Theorem \ref{thm:existence}(i), and $\lambda:=\|f'\|_{L^\infty(0,1)}$. By Lemma \ref{lem:derivative} and Corollary \ref{cor:nonlinear}, $u_*$ is strictly increasing and uniformly continuous, so that $0<u_*<1$ in $\R$, and since $u_*'>0$,
\begin{equation}\label{eq:ustar-super}
\Lc u_*=f(u_*)+(c-c^*)u_*'\ge f(u_*) \quad\text{in } \R.
\end{equation}

\begin{lemma}\label{lem:limit-right}
Let $x_1\in\R$ and let $u:\R\to[0,1]$ be a nondecreasing function of class $C^2$ in $(x_1,\infty)$ such that $\Lc u=f(u)$ in $(x_1,\infty)$. Then $u(+\infty)\in\{0,1\}$.
\end{lemma}

\begin{proof}
The limit $\ell:=u(+\infty)$ exists because $u$ is monotone. By the comment after Definition \ref{def:local-weak}, $u$ is a local weak solution of $\Lc u=f(u)$ in $(x_1,\infty)$, and \eqref{eq:uniform-bound} with $r=1$ bounds $\|u\|_{C^{2,\alpha}([x_0-1,x_0+1])}$ independently of $x_0\ge x_1+3$. Let $u_m:=u(\cdot+m)$ for $m\in\mathbb N$. Then $u_m\to\ell$ pointwise in $\R$, and for every compact set $K\subset\R$ the norms $\|u_m\|_{C^{2,\alpha}(K)}$ are bounded independently of $m$ for $m$ large. By Corollary \ref{cor:compactness} with $U=\R$, $u_m\to\ell$ in $C^2_{\mathrm{loc}}(\R)$ and $(-\Delta)^su_m\to(-\Delta)^s\ell=0$ locally uniformly. Since $\Lc u_m(0)=f(u(m))$ for $m>x_1$, letting $m\to\infty$ we obtain $f(\ell)=0$. By \eqref{eq:hyp-sign}, the only zeros of $f$ in $[0,1]$ are $0$ and $1$.
\end{proof}

For $R>0$ and $\nu\in(0,1)$ we set $\chi_R^\nu:=\nu+(1-\nu)\chi_R$ and
\begin{equation*}
\mathcal A_R^\nu:=\chi_R^\nu+X_R=\bigl\{u\in H^1_{\mathrm{loc}}(\R) \mid u=\nu \text{ on } (-\infty,-R], \ u=1 \text{ on } [R,\infty)\bigr\}.
\end{equation*}

\begin{lemma}\label{lem:theta-truncated}
Let $R\ge1$ and $\nu\in(0,1)$. There is a nondecreasing function $u\in\mathcal A_R^\nu$ with $\nu\le u\le1$ such that
\begin{equation}\label{eq:theta-weak}
\mathcal B_0(u,\varphi)=\int_{I_R}f(u)\varphi\,dx \qquad\text{for every } \varphi\in X_R.
\end{equation}
Moreover $u\in C(\R)\cap C^2(I_R)$, $\Lc u=f(u)$ pointwise in $I_R$, and
\begin{equation}\label{eq:boundary-holder}
u(x)-\nu\le \bar C(x+R)^{1/2} \qquad\text{for } x\in[-R,-R+1],
\end{equation}
where $\bar C$ depends only on $s$, $c$ and $\max_{[0,1]}f$.
\end{lemma}

\begin{proof}
The construction is that of Lemma \ref{lem:truncated-existence}(i), with $\chi_R$, $\mathcal A_R$ and the lower bound $0$ replaced by $\chi_R^\nu$, $\mathcal A_R^\nu$ and $\nu$. For a measurable function $w:\R\to[\nu,1]$ let $Tw\in\mathcal A_R^\nu$ be the weak solution of
\begin{equation*}
-\tilde u''+(-\Delta)^s\tilde u+c\,\tilde u'+\lambda\tilde u=f(w)+\lambda w \quad\text{in } I_R,
\end{equation*}
given by Corollary \ref{cor:exterior}, whose proof applies because $\chi_R^\nu$ is smooth with bounded derivatives. Since $\mathcal B_\lambda(\nu,\varphi)=\lambda\nu\int_{I_R}\varphi$ and $f\ge0$ on $[0,1]$,
\begin{equation*}
\mathcal B_\lambda(Tw-\nu,\varphi)=\int_{I_R}\bigl(f(w)+\lambda(w-\nu)\bigr)\varphi\,dx\ge0 \qquad\text{for } \varphi\in X_R,\ \varphi\ge0,
\end{equation*}
and the proof of Lemma \ref{lem:iteration} gives $\nu\le Tw\le1$ and $Tw_1\le Tw_2$ whenever $w_1\le w_2$. Starting from $u_0:=\nu$, the iteration $u_{k+1}:=Tu_k$ converges, as in the proof of Lemma \ref{lem:truncated-existence}(i), to a function $u\in\mathcal A_R^\nu$ which satisfies \eqref{eq:theta-weak}, is continuous, belongs to $C^2(I_R)$ and solves $\Lc u=f(u)$ pointwise in $I_R$. It remains to prove that $u$ is nondecreasing and satisfies \eqref{eq:boundary-holder}.

We show that $Tw$ is nondecreasing in $\R$ whenever $w$ is nondecreasing in $I_R$. For a bounded open interval $J$ we denote by $X_J$ the space of all functions of $H^1(\R)$ which vanish outside $J$, and we use the form $\mathcal B_\lambda$ with $I_R$ replaced by $J$. Lemma \ref{lem:weak-mp} holds in $J$, with the same proof. Since the test functions vanish outside $J$, the local integrals in $\mathcal B_\lambda$ can be computed over $\R$, so that $\mathcal B_\lambda(v(\cdot+\tau),\varphi)=\mathcal B_\lambda(v,\varphi(\cdot-\tau))$ for $\tau\in\R$ and $\varphi\in X_J$. Let $\tilde u:=Tw$, $h:=f(w)+\lambda w$, which is nondecreasing in $I_R$, and $\tau>0$. If $\tau\ge2R$, then $\tilde u(\cdot+\tau)\ge\tilde u$, since $\tilde u=\nu$ on $(-\infty,-R]$ and $\tilde u=1$ on $[R,\infty)$. Let $\tau\in(0,2R)$ and $J:=(-R,R-\tau)$. Outside $J$ we have $\tilde u(\cdot+\tau)\ge \tilde u$, for the same reason. Let $\varphi\in X_J$ with $\varphi\ge0$. Both $\varphi$ and $\varphi(\cdot-\tau)$ belong to $X_R$, and therefore
\begin{equation*}
\mathcal B_\lambda\bigl(\tilde u(\cdot+\tau)-\tilde u,\varphi\bigr)=\int_{I_R}h(y)\varphi(y-\tau)\,dy-\int_{I_R}h(x)\varphi(x)\,dx=\int_J\bigl(h(x+\tau)-h(x)\bigr)\varphi(x)\,dx\ge0.
\end{equation*}
Lemma \ref{lem:weak-mp} in $J$ gives $\tilde u(\cdot+\tau)\ge \tilde u$. By induction, every $u_k$ is nondecreasing, and so is $u$.

Finally, we prove \eqref{eq:boundary-holder}. Fix $\eta_0\in C^\infty_c((-2,2))$ with $0\le\eta_0\le1$ and $\eta_0=1$ on $(-1,1)$, and let $\eta:=\eta_0(\cdot+R)$ and $z:=u-\nu$. Then $0\le z\le1$ and $z=0$ on $(-\infty,-R]$, and $\eta=0$ on $[R,\infty)$ because $R\ge1$. Hence $\varphi:=\eta^2z$ belongs to $X_R$. Since $u-z$ is constant, $\mathcal B_0(u,\varphi)=\mathcal B_0(z,\varphi)$, and the local integrals can be computed over $\R$. We test \eqref{eq:theta-weak} with $\varphi$ and argue as in the proof of Lemma \ref{lem:caccioppoli}, with $z$ in place of $u$. Since $0\le z\le1$, the non-local term is bounded from below by $-\frac{c_{1,s}}2[\eta_0]_{H^s(\R)}^2$, and the right-hand side of \eqref{eq:theta-weak} is bounded by $\max_{[0,1]}f\,\|\eta_0\|_{L^2}^2$. We obtain
\begin{equation*}
\frac14\int_\R\eta^2|u'|^2\,dx\le\max_{[0,1]}f\,\|\eta_0\|_{L^2}^2+2\|\eta_0'\|_{L^2}^2+c^2\|\eta_0\|_{L^2}^2+\frac{c_{1,s}}2[\eta_0]_{H^s(\R)}^2=:\frac{\bar C^2}4.
\end{equation*}
Since $\eta=1$ on $(-R,-R+1)$ and $u(-R)=\nu$, the Cauchy--Schwarz inequality gives
\begin{equation*}
u(x)-\nu=\int_{-R}^xu'\,dt\le(x+R)^{1/2}\Bigl(\int_{-R}^{-R+1}|u'|^2\,dt\Bigr)^{1/2}\le \bar C(x+R)^{1/2},\qquad x\in[-R,-R+1].
\end{equation*}
\end{proof}

\begin{lemma}\label{lem:half-line}
Let $\nu\in(0,1)$. There is a nondecreasing function $u_\nu\in C(\R)\cap C^2((0,\infty))$ with values in $[\nu,1]$ such that $u_\nu=\nu$ on $(-\infty,0]$,
\begin{equation*}
\Lc u_\nu=f(u_\nu) \quad\text{in } (0,\infty), \qquad u_\nu(+\infty)=1,
\end{equation*}
and $u_\nu(x)-\nu\le \bar Cx^{1/2}$ for $x\in[0,1]$, where $\bar C$ is the constant of Lemma \ref{lem:theta-truncated}.
\end{lemma}

\begin{proof}
For $n\ge1$ let $\tilde u_n$ be the function given by Lemma \ref{lem:theta-truncated} with $R=n$, and $u_n:=\tilde u_n(\cdot-n)$. Then $u_n$ is nondecreasing with values in $[\nu,1]$, $u_n=\nu$ on $(-\infty,0]$, $\Lc u_n=f(u_n)$ in $(0,2n)$, and $u_n(x)-\nu\le \bar Cx^{1/2}$ for $x\in[0,1]$. By Helly's selection theorem, a subsequence converges pointwise in $\R$ to a nondecreasing function $u_\nu$ with values in $[\nu,1]$, which satisfies $u_\nu=\nu$ on $(-\infty,0]$ and the same bound on $[0,1]$. Let $K\subset(0,\infty)$ be compact. As in the proof of Proposition \ref{prop:combustion-existence}, \eqref{eq:uniform-bound} with $U=(0,2n)$ bounds $\|u_n\|_{C^{2,\alpha}(K)}$ independently of $n$ for $n$ large. By Corollary \ref{cor:compactness} with $U=(0,\infty)$, $u_\nu\in C^2((0,\infty))$ and $\Lc u_\nu=f(u_\nu)$ in $(0,\infty)$. The bound on $[0,1]$ gives the continuity of $u_\nu$ at $0$, so $u_\nu\in C(\R)$. Finally, $u_\nu\ge\nu>0$, and Lemma \ref{lem:limit-right} gives $u_\nu(+\infty)=1$.
\end{proof}

The next lemma is the point where the assumption $c\ge c^*$ is used. It excludes the collapse of the solutions of Lemma \ref{lem:half-line} as $\nu\to0$.

\begin{lemma}\label{lem:half-line-liouville}
Let $c\ge c^*$. Let $u\in C(\R)\cap C^2((0,\infty))$ be nondecreasing, with values in $[0,1]$, such that $u=0$ on $(-\infty,0]$ and $\Lc u=f(u)$ in $(0,\infty)$. Then $u\equiv0$.
\end{lemma}

\begin{proof}
Suppose that $u\not\equiv0$. By Lemma \ref{lem:limit-right}, $u(+\infty)=1$. We first show that $u<1$ in $\R$. This is clear on $(-\infty,0]$. If $u(x_0)=1$ for some $x_0>0$, then Lemma \ref{lem:touching}, applied with $v=u$, $w=1$ and $g=f$, gives $u\equiv1$, which is false. Since $f'(1)<0$, there is $\delta\in(0,1)$ such that $f$ is decreasing on $[1-\delta,1]$. For $\tau\in\R$ let $\psi_\tau:=u_*(\cdot+\tau)$ and $z_\tau:=\psi_\tau-u$.

Next we prove a comparison on the right tail. Let $x_+>0$ be such that $u\ge1-\delta$ on $[x_+,\infty)$, and let $\tau\in\R$ be such that
\begin{equation}\label{eq:half-tail-hyp}
z_\tau\ge0 \ \text{ on } [0,x_+] \qquad\text{and}\qquad \psi_\tau\ge1-\delta \ \text{ on } [x_+,\infty).
\end{equation}
We claim that $z_\tau\ge0$ in $\R$. On $(-\infty,0]$ we have $z_\tau=\psi_\tau>0$. Let $H:=(x_+,\infty)$, and let $d$ be defined in $H$ as in the proof of Lemma \ref{lem:comparison}, with $F$ and $w_\tau$ replaced by $f$ and $\psi_\tau$. Then $d\ge0$, because $\psi_\tau(x),u(x)\in[1-\delta,1]$ for $x\in H$. The function $z_\tau$ is bounded, of class $C^2$ in a neighborhood of $\overline H$, nonnegative in $\R\setminus H=(-\infty,x_+]$, and $z_\tau(x)\to0$ as $x\to+\infty$. By \eqref{eq:ustar-super}, $\Lc z_\tau\ge f(\psi_\tau)-f(u)=-d\,z_\tau$ in $H$. Theorem \ref{thm:maxprinciple} gives $z_\tau\ge0$.

Next we introduce the sliding set $\mathcal T:=\{\tau\in\R \mid z_\tau\ge0 \text{ in } \R\}$. Since $u_*$ is nondecreasing, $\tau\in\mathcal T$ and $\tau'>\tau$ imply $\tau'\in\mathcal T$. Fix $x_+$ as in the previous paragraph. Since $u$ is continuous and $u<1$, we have $\max_{[0,x_+]}u<1$, and since $u_*(+\infty)=1$, condition \eqref{eq:half-tail-hyp} holds for $\tau$ large. Hence $\mathcal T\ne\emptyset$. The set $\mathcal T$ is closed, by the continuity of $u_*$.

We now show that $\mathcal T=\R$. Otherwise $\mathcal T=[\tau^*,\infty)$ for some $\tau^*\in\R$. We claim that $z_{\tau^*}>0$ in $\R$. On $(-\infty,0]$ this follows from $u_*>0$. If $z_{\tau^*}(x_0)=0$ for some $x_0>0$, then $u$ and $\psi_{\tau^*}$ are of class $C^2$ near $x_0$, and by \eqref{eq:ustar-super} Lemma \ref{lem:touching} with $v=u$ and $w=\psi_{\tau^*}$ gives $u\equiv\psi_{\tau^*}$, which is false on $(-\infty,0]$. Choose $x_+>0$ such that $u\ge1-\delta$ and $\psi_{\tau^*-1}\ge1-\delta$ on $[x_+,\infty)$, and let $m:=\min_{[0,x_+]}z_{\tau^*}>0$. Since $u_*$ is uniformly continuous, there is $\varepsilon_0\in(0,1)$ such that $z_{\tau^*-\varepsilon}\ge m/2$ on $[0,x_+]$ for every $\varepsilon\in(0,\varepsilon_0)$. Moreover $\psi_{\tau^*-\varepsilon}\ge\psi_{\tau^*-1}\ge1-\delta$ on $[x_+,\infty)$. By the comparison on the right tail, $\tau^*-\varepsilon\in\mathcal T$, which contradicts the definition of $\tau^*$.

Therefore $u\le u_*(\cdot+\tau)$ in $\R$ for every $\tau\in\R$. Letting $\tau\to-\infty$ gives $u\le0$, which contradicts $u\not\equiv0$.
\end{proof}

\begin{theorem}\label{thm:all-speeds}
Let $p>2$ and $s\in[s(p),1)$. For every $c\ge c^*$, problem \eqref{eq:Pc} has a front.
\end{theorem}

\begin{proof}
Let $\nu_n\in(0,\frac12)$ with $\nu_n\to0$, and let $u_n:=u_{\nu_n}$ be given by Lemma \ref{lem:half-line}. Since $u_n$ is continuous, $u_n=\nu_n<\frac12$ on $(-\infty,0]$ and $u_n(+\infty)=1$, the number
\begin{equation*}
x_n:=\min\bigl\{x\in\R \mid u_n(x)=\tfrac12\bigr\}
\end{equation*}
is well defined, and $x_n>0$.

We first show that $x_n\to\infty$. Otherwise, up to a subsequence, $x_n\le X$ for some $X>0$, and $u_n(X)\ge\frac12$ because $u_n$ is nondecreasing. By Helly's selection theorem, a further subsequence converges pointwise in $\R$ to a nondecreasing function $u$ with values in $[0,1]$, and $u(X)\ge\frac12$. Since $\nu_n\to0$, we have $u=0$ on $(-\infty,0]$, and the bound of Lemma \ref{lem:half-line} gives $u(x)\le \bar Cx^{1/2}$ for $x\in[0,1]$. Each $u_n$ solves $\Lc u_n=f(u_n)$ in $(0,\infty)$ with $\|u_n\|_{L^\infty(\R)}\le1$, so for every compact set $K\subset(0,\infty)$ the norms $\|u_n\|_{C^{2,\alpha}(K)}$ are bounded independently of $n$ by \eqref{eq:uniform-bound}. By Corollary \ref{cor:compactness} with $U=(0,\infty)$, $u\in C^2((0,\infty))$ and $\Lc u=f(u)$ in $(0,\infty)$. In particular $u\in C(\R)$, and Lemma \ref{lem:half-line-liouville} gives $u\equiv0$, which contradicts $u(X)\ge\frac12$.

We now pass to the limit. Let $w_n:=u_n(\cdot+x_n)$. Then $w_n$ is nondecreasing with values in $[0,1]$, $w_n(0)=\frac12$, and $\Lc w_n=f(w_n)$ in $(-x_n,\infty)$. Since $x_n\to\infty$, for every compact set $K\subset\R$ the norms $\|w_n\|_{C^{2,\alpha}(K)}$ are bounded independently of $n$ for $n$ large, by \eqref{eq:uniform-bound}. By Helly's selection theorem and Corollary \ref{cor:compactness} with $U=\R$, a subsequence converges in $C^2_{\mathrm{loc}}(\R)$ to a nondecreasing function $w\in C^2(\R)$ with values in $[0,1]$, which satisfies $w(0)=\frac12$ and $\Lc w=f(w)$ in $\R$. By Corollary \ref{cor:fronts}(i), $f(w(\pm\infty))=0$. Since $w(-\infty)\le\frac12\le w(+\infty)$ and the only zeros of $f$ in $[0,1]$ are $0$ and $1$, $w$ is a front of speed $c$.
\end{proof}

\begin{remark}\label{rem:any-super}
In Lemma \ref{lem:half-line-liouville} and Theorem \ref{thm:all-speeds}, the front $u_*$ is used only through the following properties. The function $u_*$ belongs to $C^2(\R)$, it is uniformly continuous and nondecreasing, $0<u_*<1$, $u_*(-\infty)=0$, $u_*(+\infty)=1$ and $\Lc u_*\ge f(u_*)$ in $\R$. Hence every function with these properties, for a given speed $c$, yields a front of speed $c$.
\end{remark}

\section{Tails and the range of existence}\label{sec:tails-sharp}

In this section we study the decay of fronts at $-\infty$, we prove that fronts exist only in the range of Theorem \ref{thm:main}(a), and we complete the proof of Theorem \ref{thm:main}.

\subsection{Behavior of the tails}\label{sec:tails}

In this subsection we prove part (a)(iii) of Theorem \ref{thm:main}. The results hold for every front, whatever its speed, and those which do not involve $p$ also hold for combustion fronts.

For $(-\Delta)^s$ the next bound is \cite[Theorem~1.3(a)]{FQ}, with the same proof.

\begin{proposition}\label{prop:lower-tail}
Let $s\in(\frac12,1)$, let $g\in C^1(\R)$ be nonnegative on $[0,1]$ and positive somewhere in $(0,1)$, and let $u$ be a front of $\Lc u=g(u)$. Then $c>0$ and
\begin{equation*}
\liminf_{x\to-\infty}|x|^{2s-1}u(x)\ge\kappa(c).
\end{equation*}
\end{proposition}

\begin{proof}
By Corollary \ref{cor:fronts}(ii), $c>0$ and $c\,u(y)\ge\mathcal Pu(y)$ for every $y\in\R$. Fix $y_1>0$ and let $y<y_1$. All the contributions to \eqref{eq:primitive} are nonnegative, and $u(y+z)\ge u(y_1)$ for $z\ge y_1-y$. Hence
\begin{equation*}
c\,u(y)\ge\frac{c_{1,s}}{2s}\int_{y_1-y}^\infty\bigl(u(y+z)-u(y)\bigr)z^{-2s}\,dz\ge K_s\bigl(u(y_1)-u(y)\bigr)(y_1-y)^{1-2s}.
\end{equation*}
Multiplying by $|y|^{2s-1}/c$ and letting $y\to-\infty$, since $|y|/(y_1-y)\to1$ and $u(y)\to0$, we obtain
\begin{equation*}
\liminf_{y\to-\infty}|y|^{2s-1}u(y)\ge\kappa(c)\,u(y_1).
\end{equation*}
Letting $y_1\to\infty$ gives the claim.
\end{proof}

The next upper bound follows from the integrated equation and the monotonicity of the front. For $(-\Delta)^s$ and $s\ge s(p)$, the same bound was obtained in \cite[Theorem~1.3(b)]{FQ}. Our proof, through $\int u^p$, holds for every $s\in(\frac12,1)$, and this is used in Theorem \ref{thm:optimality}.

\begin{proposition}\label{prop:upper-tail}
Let $s\in(\frac12,1)$, $p>1$, $A>0$, $\theta_1\in(0,1)$, and let $g\in C^1(\R)$ be nonnegative on $[0,1]$ with $g(\tau)\ge A\tau^p$ on $[0,\theta_1]$. Let $u$ be a front of $\Lc u=g(u)$. Then there is $C>0$ such that
\begin{equation*}
u(x)\le C|x|^{-\gamma} \qquad\text{for every } x\le-1.
\end{equation*}
\end{proposition}

\begin{proof}
By Corollary \ref{cor:fronts}, $c>0$ and $g(u)\in L^1(\R)$. Let $x_1\le-1$ be such that $u\le\theta_1$ on $(-\infty,x_1]$, and for $y\le x_1$ let
\begin{equation*}
\mathcal U(y):=\int_{-\infty}^yu^p\,dx,
\end{equation*}
which is finite and positive, since $Au^p\le g(u)$ on $(-\infty,x_1]$ and $u>0$. By \eqref{eq:integrated}, with $u'\ge0$ and $\mathcal Pu\ge0$,
\begin{equation*}
c\,u(y)\ge\int_{-\infty}^yg(u)\,dx\ge A\mathcal U(y),\qquad y\le x_1.
\end{equation*}
Hence, with $k:=(A/c)^p$,
\begin{equation*}
\mathcal U'=u^p\ge k\mathcal U^p,\qquad\text{that is,}\qquad \bigl(\mathcal U^{1-p}\bigr)'\le-(p-1)k\quad\text{in }(-\infty,x_1).
\end{equation*}
Integrating over $(y,x_1)$ and using $\mathcal U(x_1)^{1-p}>0$,
\begin{equation*}
\mathcal U(y)\le\bigl((p-1)k\,(x_1-y)\bigr)^{-\gamma}, \qquad y<x_1.
\end{equation*}
Let $y\le4x_1$, so that $\frac y2\le2x_1<x_1$ and $x_1-\frac y2\ge\frac{|y|}4$. Since $u$ is nondecreasing,
\begin{equation*}
\frac{|y|}2u(y)^p\le\int_y^{y/2}u^p\,dx\le \mathcal U\bigl(\tfrac y2\bigr)\le C|y|^{-\gamma},
\end{equation*}
so $u(y)^p\le C|y|^{-\gamma p}$, since $\gamma+1=\gamma p$. For $4x_1<y\le-1$ the bound follows from $u\le1$.
\end{proof}

Next we average the integrated equation. On nondecreasing Lipschitz functions, the computation leading to \eqref{eq:P-Riesz}, with Tonelli's theorem in place of Fubini's since $u'\ge0$, gives
\begin{equation}\label{eq:P-convolution}
\mathcal Pu=K_s\,\bigl(u'*|\cdot|^{1-2s}\bigr).
\end{equation} The averaging argument below follows the proof of \cite[Theorem~1.3(b),(c)]{FQ}.

\begin{lemma}\label{lem:averaged}
Let $s\in(\frac12,1)$, let $g\in C^1(\R)$ be nonnegative on $[0,1]$ and positive somewhere in $(0,1)$, let $u$ be a front of $\Lc u=g(u)$ and $I(x):=\int_{-\infty}^xg(u)$. For $\varepsilon\in(0,\frac18]$, $X<0$ and $h:=\varepsilon|X|$,
\begin{equation}\label{eq:averaged-1}
c\,u(X)\le I(X+h)+\frac{u(X+h)}h+\frac1h\int_X^{X+h}\mathcal Pu\,dx,
\end{equation}
and
\begin{equation}\label{eq:averaged-2}
\limsup_{X\to-\infty}|X|^{2s-1}\,\frac1h\int_X^{X+h}\mathcal Pu\,dx\le K_s(1-\varepsilon)^{1-2s}.
\end{equation}
In particular, there are $C,X_0>0$ such that
\begin{equation}\label{eq:averaged-3}
c\,u(X)\le I\bigl(\tfrac X2\bigr)+C|X|^{1-2s} \qquad\text{for every } X\le-X_0.
\end{equation}
\end{lemma}

\begin{proof}
Since $u$ is nondecreasing, \eqref{eq:integrated} with $\ell^-=0$ gives
\begin{equation*}
c\,u(X)\le\frac ch\int_X^{X+h}u\,dx=\frac1h\int_X^{X+h}I\,dx+\frac{u(X+h)-u(X)}h+\frac1h\int_X^{X+h}\mathcal Pu\,dx,
\end{equation*}
and \eqref{eq:averaged-1} follows, because $I$ is nondecreasing and $u(X)\ge0$.

We prove \eqref{eq:averaged-2}. Fix $M>0$ and let $X<-2M$. Let $x\in[X,X+h]$, so that $(1-\varepsilon)|X|\le|x|\le|X|$, and split the convolution in \eqref{eq:P-convolution} at $|t-x|=\varepsilon|x|$. Since $1-2s<0$ and $\int_\R u'=1$, the part with $t\le x-\varepsilon|x|$ and the part with $t\ge x+\varepsilon|x|$, in which we separate $t\le-M$ and $t\ge-M$, satisfy
\begin{equation*}
\int_{-\infty}^{x-\varepsilon|x|}\frac{u'(t)\,dt}{|x-t|^{2s-1}}\le(\varepsilon|x|)^{1-2s}u(x),\qquad \int_{x+\varepsilon|x|}^\infty\frac{u'(t)\,dt}{|x-t|^{2s-1}}\le(\varepsilon|x|)^{1-2s}u(-M)+(|x|-M)^{1-2s}.
\end{equation*}
For the remaining part we have $|t-x|<h$, and $t\in(X-h,X+2h)$. By Tonelli's theorem,
\begin{equation*}
\begin{split}
\frac1h\int_X^{X+h}\int_{\{|t-x|<h\}}u'(t)|x-t|^{1-2s}\,dt\,dx&\le\frac1h\int_{X-h}^{X+2h}u'(t)\int_{\{|x-t|<h\}}|x-t|^{1-2s}\,dx\,dt\\
&\le\frac{h^{1-2s}}{1-s}\,u(X+2h).
\end{split}
\end{equation*}
Therefore, multiplying by $|X|^{2s-1}$ and using that $u(x)\le u(X+2h)\to0$ as $X\to-\infty$, so that the part with $t\le x-\varepsilon|x|$ and the part with $|t-x|<h$ vanish in the limit,
\begin{equation*}
\limsup_{X\to-\infty}|X|^{2s-1}\frac1h\int_X^{X+h}\bigl(u'*|\cdot|^{1-2s}\bigr)dx\le(\varepsilon(1-\varepsilon))^{1-2s}u(-M)+(1-\varepsilon)^{1-2s}.
\end{equation*}
Letting $M\to\infty$ we obtain \eqref{eq:averaged-2}. Finally, \eqref{eq:averaged-3} follows from \eqref{eq:averaged-1} and \eqref{eq:averaged-2} with $\varepsilon=\frac18$, since $X+h\le\frac X2$ and $h^{-1}\le C|X|^{1-2s}$ for $|X|\ge1$.
\end{proof}

\begin{proposition}\label{prop:exact}
Under the assumptions of Lemma \ref{lem:averaged}, if $I(x)=o(|x|^{1-2s})$ as $x\to-\infty$, then
\begin{equation*}
\lim_{x\to-\infty}|x|^{2s-1}u(x)=\kappa(c).
\end{equation*}
In particular this holds for every combustion front, with $c=c_F$, since $I$ vanishes near $-\infty$.
\end{proposition}

\begin{proof}
By Proposition \ref{prop:lower-tail} it suffices to bound the upper limit. In \eqref{eq:averaged-1} we have
\begin{equation*}
|X|^{2s-1}I(X+h)\to0\qquad\text{and}\qquad |X|^{2s-1}\frac{u(X+h)}h\le\varepsilon^{-1}|X|^{2s-2}\to0,
\end{equation*}
because $X+h=(1-\varepsilon)X$ and $I(x)=o(|x|^{1-2s})$. By \eqref{eq:averaged-2},
\begin{equation*}
\limsup_{X\to-\infty}|X|^{2s-1}u(X)\le\frac{K_s}c(1-\varepsilon)^{1-2s}.
\end{equation*}
Letting $\varepsilon\to0$ we obtain the claim, since $\kappa(c)=K_s/c$.
\end{proof}

\subsection{The range is sharp}\label{sec:sharp}

To exclude fronts outside the range of Theorem \ref{thm:main} we proceed in three steps. For $s\le\frac12$ we give a direct argument, and for $s\in(\frac12,s(p))$ we compare the lower bound of Proposition \ref{prop:lower-tail} with the upper bound of Proposition \ref{prop:upper-tail}. For monotone fronts of $(-\Delta)^s$, an argument based on the same identity is given in \cite[Proposition~1.5]{FQ}, where exponents are iterated. Nonmonotone solutions are then excluded by comparison with combustion fronts, whose speeds diverge. The divergence of the speeds of approximating fronts is as in \cite[Proposition~3.2]{CGZ}, where bistable approximations are used; here we use it to exclude nonmonotone solutions.

\begin{proposition}\label{prop:small-s}
Let $s\in(0,\frac12]$, $c\in\R$, and let $g\in C(\R)$ be nonnegative on $[0,1]$. Then the equation $\Lc u=g(u)$ has no solution $u\in C^2(\R)$ with values in $[0,1]$, $u(-\infty)=0$ and $u(+\infty)=1$.
\end{proposition}

For $(-\Delta)^s$ the corresponding result for monotone solutions is \cite[Theorem~1.1]{GH}, proved there with the $s$-harmonic extension.

\begin{proof}
Suppose that $u$ is such a solution.

We first prove a uniform H\"older bound. By Lemma \ref{lem:consistency}, $u$ is a local weak solution of $\Lc u=g(u)$ in every bounded interval, with $\|u\|_{L^\infty}\le1$ and $\|g(u)\|_{L^\infty}\le\max_{[0,1]}g$. Lemma \ref{lem:caccioppoli} with $r=1$ gives $\sup_{x_0\in\R}\|u'\|_{L^2(x_0-1,x_0+1)}\le C_0$, and by the Cauchy--Schwarz inequality
\begin{equation}\label{eq:holder-half}
|u(t)-u(\tau)|\le C_0|t-\tau|^{1/2} \qquad\text{whenever } |t-\tau|\le1.
\end{equation}

Next we integrate the equation. Since $u(-n)-u(-n-1)\to0$, the mean value theorem gives points $x_n\to-\infty$ with $u'(x_n)\to0$. Integrating the equation over $(x_n,0)$,
\begin{equation}\label{eq:small-s-identity}
c\bigl(u(0)-u(x_n)\bigr)-u'(0)+u'(x_n)+\int_{x_n}^0(-\Delta)^su\,dt=\int_{x_n}^0g\bigl(u(t)\bigr)\,dt\ge0.
\end{equation}

We now rewrite the non-local term. Let $x<-1$. Since the truncations of $(-\Delta)^su$ converge uniformly on $[x,0]$ by Lemma \ref{lem:pv},
\begin{equation*}
\int_x^0(-\Delta)^su\,dt=\lim_{\varepsilon\to0}c_{1,s}\int_x^0\int_{\{|t-\tau|>\varepsilon\}}\frac{u(t)-u(\tau)}{|t-\tau|^{1+2s}}\,d\tau\,dt.
\end{equation*}
For fixed $\varepsilon$, the part with $\tau\in(x,0)$ vanishes by antisymmetry. In the remaining part, by \eqref{eq:holder-half} the integrand is bounded by $C_0|t-\tau|^{-\frac12-2s}$ when $|t-\tau|\le1$, and this bound is integrable over the set of pairs with $t\in(x,0)$, $\tau\notin(x,0)$ and $|t-\tau|\le1$. Indeed, write $\tau=t+\sigma$ or $\tau=t-\sigma$ with $\sigma\in(0,1]$. The condition $\tau\notin(x,0)$ forces $t\in[-\sigma,0)$ in the first case and $t\in(x,x+\sigma]$ in the second, so that
\begin{equation*}
\iint_{\{t\in(x,0),\ \tau\notin(x,0),\ |t-\tau|\le1\}}\frac{C_0\,d\tau\,dt}{|t-\tau|^{\frac12+2s}}\le2C_0\int_0^1\sigma^{\frac12-2s}\,d\sigma<\infty,
\end{equation*}
because $\frac12-2s>-1$. When $|t-\tau|>1$ the integrand is bounded by $2|t-\tau|^{-1-2s}$, which is integrable over $(x,0)\times\{|t-\tau|>1\}$. By dominated convergence,
\begin{equation*}
\int_x^0(-\Delta)^su\,dt=c_{1,s}\bigl(I_+(x)+I_-(x)\bigr), \qquad I_\pm(x):=\int_x^0\int_{J_\pm}\frac{u(t)-u(\tau)}{|t-\tau|^{1+2s}}\,d\tau\,dt,
\end{equation*}
with $J_+:=(0,\infty)$ and $J_-:=(-\infty,x)$.

Next we estimate the term $I_+$. Fix $M>0$ with $u\ge\frac34$ on $[M,\infty)$ and $x_*<-1$ with $u\le\frac14$ on $(-\infty,x_*]$, and let $x<x_*$. We split the pairs $(t,\tau)\in(x,0)\times(0,\infty)$ into three groups. If $t\le x_*$ and $\tau\ge M$, then
\begin{equation*}
u(t)-u(\tau)\le-\frac12.
\end{equation*}
If $t\le x_*$ and $\tau\in(0,M)$, then $|u(t)-u(\tau)|\le1$ and $\tau-t\ge|t|$, so these pairs contribute at most
\begin{equation*}
M\int_{-\infty}^{x_*}|t|^{-1-2s}\,dt<\infty.
\end{equation*}
If $t\in(x_*,0)$ and $\tau>0$, then \eqref{eq:holder-half} for $\tau-t\le1$, together with the computation above, and $|u(t)-u(\tau)|\le1$ for $\tau-t>1$, show that these pairs contribute a finite quantity independent of $x$. Therefore, for $x<x_*$,
\begin{equation*}
I_+(x)\le C-\frac12\int_x^{x_*}\int_M^\infty\frac{d\tau}{(\tau-t)^{1+2s}}\,dt=C-\frac1{4s}J(x), \qquad J(x):=\int_x^{x_*}(M-t)^{-2s}\,dt.
\end{equation*}
As $x\to-\infty$,
\begin{equation*}
J(x)\ge C^{-1}|x|^{1-2s} \quad\text{if } s<\tfrac12, \qquad J(x)=\log\frac{M-x}{M-x_*} \quad\text{if } s=\tfrac12.
\end{equation*}
In both cases $J(x)\to\infty$, and
\begin{equation}\label{eq:J-compare}
1+\int_1^{|x|/2}h^{-2s}\,dh\le C\bigl(1+J(x)\bigr)
\end{equation}
for $|x|$ large, with $C$ independent of $x$.

We now estimate the term $I_-$, and we set $\bar u(y):=\sup_{(-\infty,y]}u$, which tends to $0$ as $y\to-\infty$. In $I_-$ we have $\tau<x<t$. By \eqref{eq:holder-half}, the pairs with $t-\tau\le1$ contribute at most
\begin{equation*}
C_0\int_x^{x+1}\int_{t-1}^{x}(t-\tau)^{-\frac12-2s}\,d\tau\,dt\le C_1,
\end{equation*}
with $C_1$ independent of $x$. For the pairs with $t-\tau>1$ we use $u(t)-u(\tau)\le u(t)$, which holds because $u\ge0$, and obtain the bound
\begin{equation*}
\int_x^0u(t)\int_{-\infty}^{\min\{x,t-1\}}\frac{d\tau}{(t-\tau)^{1+2s}}\,dt=\frac1{2s}\int_x^0u(t)\max\{t-x,1\}^{-2s}\,dt.
\end{equation*}
On $(x,\frac x2)$ we use $u(t)\le\bar u(\frac x2)$ and, by \eqref{eq:J-compare},
\begin{equation*}
\int_x^{x/2}\max\{t-x,1\}^{-2s}\,dt=1+\int_1^{|x|/2}h^{-2s}\,dh\le C\bigl(1+J(x)\bigr).
\end{equation*}
On $(\frac x2,0)$ we have $t-x\ge\frac{|x|}2$, and $\int_{x/2}^0u\,dt=o(|x|)$, because $u(t)\to0$ as $t\to-\infty$ and $u\le1$. Hence
\begin{equation*}
I_-(x)\le C_1+C\,\bar u\bigl(\tfrac x2\bigr)\bigl(1+J(x)\bigr)+o\bigl(|x|^{1-2s}\bigr)=o\bigl(J(x)\bigr) \qquad\text{as } x\to-\infty.
\end{equation*}

We can now conclude. Taking $x=x_n$ in \eqref{eq:small-s-identity}, the first three terms remain bounded, while
\begin{equation*}
\int_{x_n}^0(-\Delta)^su\,dt\le c_{1,s}\Bigl(C-\frac1{4s}J(x_n)+o\bigl(J(x_n)\bigr)\Bigr)\to-\infty.
\end{equation*}
This contradicts the nonnegativity of the right-hand side of \eqref{eq:small-s-identity}.
\end{proof}

In the rest of this subsection $f$ satisfies Hypothesis \ref{hyp:f}.

\begin{theorem}\label{thm:optimality}
Assume Hypothesis \ref{hyp:f}. If $p\le2$, or if $p>2$ and $s\in(0,s(p))$, then for no $c\in\R$ is there a solution $u\in C^2(\R)$ of $\Lc u=f(u)$ with values in $[0,1]$, $u(-\infty)=0$ and $u(+\infty)=1$. In particular, \eqref{eq:Pc} has no front.
\end{theorem}

\begin{proof}
If $p\le2$, then $s(p)\ge1$, so in all cases $s<s(p)$. The case $s\le\frac12$ is Proposition \ref{prop:small-s}. Let $s\in(\frac12,s(p))$.

We first exclude fronts. Suppose that $u$ is a front of \eqref{eq:Pc}. By Propositions \ref{prop:lower-tail} and \ref{prop:upper-tail}, with $g=f$, $A=A_1$ and $\theta_1=\theta$,
\begin{equation*}
\frac{\kappa(c)}2|x|^{-(2s-1)}\le u(x)\le C|x|^{-\gamma}\qquad\text{for } x \text{ close to } -\infty.
\end{equation*}
Since $s<s(p)$ is equivalent to $2s-1<\gamma$, by \eqref{eq:equiv-sp} if $s>\frac12$, this is a contradiction.

Next we show that the speeds $c_k$ of the functions $F_k$ of Section \ref{sec:existence} satisfy $c_k\to\infty$. The functions $F_k$ are of combustion type, and $(c_k)$ is nondecreasing, by the first part of the proof of Theorem \ref{thm:existence}, which does not use $s\ge s(p)$. If $(c_k)$ were bounded, the proof of Theorem \ref{thm:existence}(i), in which $s\ge s(p)$ is used only to bound $(c_k)$, would give a front of \eqref{eq:Pc}, which we have just excluded.

Finally, suppose that $u\in C^2(\R)$ solves $\Lc u=f(u)$, with values in $[0,1]$ and limits $0$ and $1$. Then $u$ is uniformly continuous. Choose $k$ with $c_k>c$. Since $\Lc u=f(u)\ge F_k(u)$, Corollary \ref{cor:order} gives $c\ge c_k$, a contradiction.
\end{proof}

The same argument applies to the case $p=1$, which is excluded by Hypothesis \ref{hyp:f}. For a concave reaction with $f'(0)>0$, the nonexistence of nonconstant traveling waves was proved in \cite{BPQ}, without any assumption at infinity. The next proposition does not require concavity.

\begin{proposition}\label{prop:p-one}
Let $s\in(0,1)$, and let $f\in C^1(\R)$ satisfy \eqref{eq:hyp-sign}, \eqref{eq:hyp-fprime} and $f(\tau)\ge A_1\tau$ on $[0,\theta]$, for some $A_1>0$ and $\theta\in(0,1)$. Then for no $c\in\R$ is there a solution $u\in C^2(\R)$ of $\Lc u=f(u)$ with values in $[0,1]$, $u(-\infty)=0$ and $u(+\infty)=1$.
\end{proposition}

\begin{proof}
For $s\le\frac12$ this is Proposition \ref{prop:small-s}. Let $s>\frac12$. If $u$ is a front, then \eqref{eq:integrated} gives, for $y$ close to $-\infty$,
\begin{equation*}
c\,u(y)\ge\int_{-\infty}^yf(u)\,dx\ge A_1\int_{-\infty}^yu\,dx,
\end{equation*}
while $u(x)\ge\frac{\kappa(c)}2|x|^{-(2s-1)}$ near $-\infty$ by Proposition \ref{prop:lower-tail}. Since $2s-1<1$, the last integral diverges, which is impossible. For a general solution we argue as in the proof of Theorem \ref{thm:optimality}. Lemma \ref{lem:approximation} holds with $A_2(2\rho_k)^p$ replaced by $2C\rho_k$ in part (c), since $f(\tau)\le C\tau$ on $[0,1]$ with $C:=\|f'\|_{L^\infty(0,1)}$, and in part (d) the factor $\rho_k^{-1}$ is compensated by $f(\tau)\le2C\rho_k$ on $[\rho_k,2\rho_k]$.
\end{proof}

\begin{proof}[Proof of Theorem \ref{thm:main}]
Part (a)(i) is Theorem \ref{thm:all-speeds}, and part (a)(ii) is Theorem \ref{thm:existence}(ii). Part (a)(iii) follows from Propositions \ref{prop:lower-tail} and \ref{prop:upper-tail} with $g=f$, and from Corollary \ref{cor:fronts}(ii) and Lemma \ref{lem:derivative}. Part (b) is Theorem \ref{thm:optimality}.
\end{proof}

\section{Speeds and tails of fronts}\label{sec:speeds-tails}

In this section we prove parts (a), (b) and (c) of Theorem \ref{thm:further}. We first bound the minimal speed from below, and then we describe the tails of the fronts when $f$ behaves like an exact power near $0$.

\subsection{Lower bounds for the minimal speed}\label{sec:speeds}

For $(-\Delta)^s$, a version of the second bound below, without the factor $\sigma_1^{-1}$, is \cite[Lemma~3.4(c)]{FQ}, and our proof follows that one, except that we evaluate $\mathcal Pu$ at the point where $u=\sigma_1$, which gives the factor $\sigma_1^{-1}$.

\begin{proposition}\label{prop:speed-lower}
Let $s\in(\frac12,1)$, let $g\in C^1(\R)$ be nonnegative on $[0,1]$ and positive somewhere in $(0,1)$, and let $u$ be a front of $\Lc u=g(u)$. Then $g(\tau)/\tau$ is integrable on $(0,1)$ and
\begin{equation}\label{eq:speed-integral}
c\ge\Bigl(\int_0^1\frac{g(\tau)}{\tau}\,d\tau\Bigr)^{\frac12}.
\end{equation}
Moreover, if $0<\sigma_1<\sigma_2<1$ and $m:=\min_{[\sigma_1,\sigma_2]}g>0$, then
\begin{equation}\label{eq:speed-kernel}
c\ge\Bigl(K_s\,m^{2s-1}\,\frac{\sigma_2-\sigma_1}{\sigma_1}\Bigr)^{\frac1{2s}}.
\end{equation}
\end{proposition}

\begin{proof}
By Lemma \ref{lem:derivative}, $u'>0$ in $\R$. By Corollary \ref{cor:fronts},
\begin{equation*}
c=\int_\R g(u)\,dx>0,\qquad u'\le c\,u\qquad\text{and}\qquad c\,u\ge\mathcal Pu\qquad\text{in }\R,
\end{equation*}
and $g(0)=0$. Hence $0\le g(\tau)\le\|g'\|_{L^\infty(0,1)}\tau$ for $\tau\in[0,1]$, and $g(\tau)/\tau$ is integrable on $(0,1)$.

We first prove \eqref{eq:speed-integral}. Since $u\in C^1(\R)$, $u'>0$, $u(-\infty)=0$ and $u(+\infty)=1$, the function $u$ is a diffeomorphism of $\R$ onto $(0,1)$. The change of variables $\tau=u(x)$ gives
\begin{equation*}
c=\int_\R g\bigl(u(x)\bigr)\,dx=\int_0^1\frac{g(\tau)}{u'\bigl(u^{-1}(\tau)\bigr)}\,d\tau.
\end{equation*}
Since $u'(u^{-1}(\tau))\le c\,u(u^{-1}(\tau))=c\tau$ and $g\ge0$ on $[0,1]$, we obtain
\begin{equation*}
c\ge\frac1c\int_0^1\frac{g(\tau)}{\tau}\,d\tau,
\end{equation*}
and \eqref{eq:speed-integral} follows, because $c>0$.

We now prove \eqref{eq:speed-kernel}. Let $u(x_i)=\sigma_i$ and $L:=x_2-x_1>0$. Since $g(u)\ge m$ on $[x_1,x_2]$,
\begin{equation*}
c=\int_\R g(u)\,dx\ge\int_{x_1}^{x_2}g(u)\,dx\ge mL.
\end{equation*}
As in the proof of Proposition \ref{prop:lower-tail}, all the contributions to \eqref{eq:primitive} are nonnegative, and $u(x_1+z)\ge\sigma_2$ for $z\ge L$. Hence
\begin{equation*}
c\,\sigma_1=c\,u(x_1)\ge\mathcal Pu(x_1)\ge\frac{c_{1,s}}{2s}\int_L^\infty\bigl(u(x_1+z)-u(x_1)\bigr)z^{-2s}\,dz\ge K_s(\sigma_2-\sigma_1)L^{1-2s}.
\end{equation*}
Since $1-2s<0$ and $L\le c/m$, we have $L^{2s-1}\le c^{2s-1}m^{1-2s}$, and therefore
\begin{equation*}
K_s(\sigma_2-\sigma_1)\le c\,\sigma_1L^{2s-1}\le c^{2s}m^{1-2s}\sigma_1,
\end{equation*}
which is \eqref{eq:speed-kernel}.
\end{proof}

Since $\int_0^1g(\tau)\tau^{-1}d\tau\ge\int_{\sigma_1}^{\sigma_2}g(\tau)\tau^{-1}d\tau\ge m\log\frac{\sigma_2}{\sigma_1}$, the bound \eqref{eq:speed-integral} gives in particular $c\ge(m\log\frac{\sigma_2}{\sigma_1})^{1/2}$.

The right-hand side of \eqref{eq:speed-kernel} depends on $\sigma_1$ and $\sigma_2$, and its supremum is attained.

\begin{corollary}\label{cor:speed-optimal}
Assume Hypothesis \ref{hyp:f}, $p>2$ and $s\in[s(p),1)$. Let $T:=\{(\sigma_1,\sigma_2)\in\R^2 \mid 0<\sigma_1<\sigma_2<1\}$ and
\begin{equation*}
\Phi(\sigma_1,\sigma_2):=\frac{\sigma_2-\sigma_1}{\sigma_1}\Bigl(\min_{[\sigma_1,\sigma_2]}f\Bigr)^{2s-1},\qquad (\sigma_1,\sigma_2)\in T.
\end{equation*}
Then $\Phi$ attains its supremum $M_f>0$ at a point of $T$, and
\begin{equation*}
c^*\ge\max\Bigl\{\Bigl(\int_0^1\frac{f(\tau)}{\tau}\,d\tau\Bigr)^{\frac12},\ \bigl(K_s\,M_f\bigr)^{\frac1{2s}}\Bigr\}.
\end{equation*}
\end{corollary}

\begin{proof}
Let $m(\sigma_1,\sigma_2):=\min_{[\sigma_1,\sigma_2]}f$. Since $f$ is uniformly continuous on $[0,1]$, the function $m$ is continuous on $\overline T=\{0\le\sigma_1\le\sigma_2\le1\}$. Hence $\Phi$ is continuous in $T$, and it is positive there by \eqref{eq:hyp-sign}.

We show that $\Phi(\sigma_1,\sigma_2)\to0$ as $(\sigma_1,\sigma_2)\in T$ approaches $\partial T$. Let $(\sigma_1,\sigma_2)\in T$. If $\sigma_1\le\theta$, then $m(\sigma_1,\sigma_2)\le f(\sigma_1)\le A_2\sigma_1^p$ by \eqref{eq:hyp-power}, and since $\sigma_2-\sigma_1<1$,
\begin{equation*}
\Phi(\sigma_1,\sigma_2)\le A_2^{2s-1}\sigma_1^{p(2s-1)-1}.
\end{equation*}
By \eqref{eq:equiv-sp}, $p(2s-1)\ge2s>1$, so the right-hand side tends to $0$ as $\sigma_1\to0$, uniformly in $\sigma_2$. If $\sigma_1\ge\delta$ for some $\delta\in(0,1)$, then $m(\sigma_1,\sigma_2)\le\min\{f(\sigma_2),\max_{[0,1]}f\}$, and
\begin{equation*}
\Phi(\sigma_1,\sigma_2)\le\delta^{-1}\min\Bigl\{(\sigma_2-\sigma_1)\bigl(\max_{[0,1]}f\bigr)^{2s-1},\ f(\sigma_2)^{2s-1}\Bigr\},
\end{equation*}
which tends to $0$ as $\sigma_2-\sigma_1\to0$ or as $\sigma_2\to1$, because $f(1)=0$.

Therefore $\Phi$, extended by $0$ to $\partial T$, is continuous on the compact set $\overline T$, and it attains its maximum $M_f$ at a point of $T$, where it is positive. Proposition \ref{prop:speed-lower} with $g=f$, applied to a front of speed $c^*$, gives the bound.
\end{proof}

\begin{proposition}\label{prop:critical}
Assume Hypothesis \ref{hyp:f}, $p>2$ and $s=s(p)$, and let $u$ be a front of \eqref{eq:Pc}. Then, with $A:=\liminf_{\tau\to0^+}f(\tau)/\tau^p$,
\begin{equation*}
c\ge(p-1)\,(pA)^{\frac1p}\,c_{1,s}^{\frac{p-1}p}.
\end{equation*}
\end{proposition}

\begin{proof}
At $s=s(p)$ we have $2s-1=\gamma$, $2s=\gamma p$ and $(2s-1)p=2s$. By Propositions \ref{prop:lower-tail} and \ref{prop:upper-tail}, $\ell:=\liminf_{x\to-\infty}|x|^{2s-1}u(x)\in(0,\infty)$. Note that $A\ge A_1>0$. Let $\varepsilon\in(0,\min\{A,\ell\})$. For $y$ close to $-\infty$,
\begin{equation*}
\int_{-\infty}^yf(u)\,dx\ge(A-\varepsilon)(\ell-\varepsilon)^p\int_{-\infty}^y|x|^{-2s}\,dx=\frac{(A-\varepsilon)(\ell-\varepsilon)^p}{2s-1}|y|^{1-2s}.
\end{equation*}
By \eqref{eq:integrated}, with $u'\ge0$, and the estimate of $\mathcal Pu$ in the proof of Proposition \ref{prop:lower-tail}, for $y_1>0$ and $y<y_1$,
\begin{equation*}
c\,u(y)\ge\int_{-\infty}^yf(u)\,dx+K_s\bigl(u(y_1)-u(y)\bigr)(y_1-y)^{1-2s}.
\end{equation*}
Multiplying by $|y|^{2s-1}$, taking the lower limit as $y\to-\infty$, and letting $\varepsilon\to0$ and $y_1\to\infty$,
\begin{equation*}
c\,\ell\ge\frac{A\ell^p}{2s-1}+K_s=(p-1)A\ell^p+\frac{(p-1)^2}p\,c_{1,s}.
\end{equation*}
Dividing by $\ell$, we obtain
\begin{equation*}
c\ge(p-1)\min_{\ell>0}\Bigl(A\ell^{p-1}+\frac{p-1}p\,\frac{c_{1,s}}\ell\Bigr).
\end{equation*}
The function in brackets is convex in $\ell$, its minimum is attained when $A\ell^p=\frac{c_{1,s}}p$, and its value there is
\begin{equation*}
\frac{c_{1,s}}\ell=(pA)^{\frac1p}c_{1,s}^{\frac{p-1}p}.\qedhere
\end{equation*}
\end{proof}

\begin{proof}[Proof of the bounds in Theorem \ref{thm:further}(b) and (c)]
Apply Propositions \ref{prop:speed-lower}, with $g=f$, and \ref{prop:critical} to a front of speed $c^*$.
\end{proof}

\subsection{Slow and fast fronts}\label{sec:fast-slow}

In this subsection $f$ satisfies Hypothesis \ref{hyp:f} and $p>2$. We first show that a front which is $O(|x|^{-q})$ for some $q>\gamma$ is fast. For $(-\Delta)^s$, this is \cite[Lemma~5.2]{FQ}, the limit in Lemma \ref{lem:bootstrap} is \cite[Theorem~1.3(c)]{FQ}, and Lemma \ref{lem:bootstrap} follows their proofs. Under Hypothesis \ref{hyp:fprime} we then describe the fast fronts by a weighted sliding argument. Proposition \ref{prop:weighted-sliding} is \cite[Proposition~5.1]{FQ}, with the term $-\psi''$ added. The Laplacian only contributes a term of lower order, and we include the proof for completeness. Finally we compute the tails when $f(\tau)/\tau^p$ has a limit as $\tau\to0^+$.

\begin{lemma}\label{lem:bootstrap}
Assume Hypothesis \ref{hyp:f}, $p>2$ and $s\in(s(p),1)$. Let $u$ be a front of \eqref{eq:Pc} such that $u(x)=O(|x|^{-q})$ as $x\to-\infty$, for some $q>\gamma$. Then $u$ is fast and
\begin{equation*}
\lim_{x\to-\infty}|x|^{2s-1}u(x)=\kappa(c).
\end{equation*}
\end{lemma}

\begin{proof}
Let $I(x):=\int_{-\infty}^xf(u)$. Since $pq>\gamma p=\gamma+1>1$, \eqref{eq:hyp-power} gives
\begin{equation*}
I(x)\le A_2\int_{-\infty}^xu^p\,dt=O\bigl(|x|^{1-pq}\bigr)\qquad\text{as } x\to-\infty,
\end{equation*}
and \eqref{eq:averaged-3} gives $u=O(|x|^{-q_1})$ with $q_1:=\min\{2s-1,pq-1\}$. Since $pq-1-\gamma=p(q-\gamma)$ and $p>1$, the difference $q_j-\gamma$ is multiplied at least by $p$ at each iteration, as long as $q_j<2s-1$. Since $2s-1>\gamma$ by \eqref{eq:equiv-sp}, after finitely many iterations we reach $q_j=2s-1$, so that $u$ is fast. Then $I(x)=O(|x|^{1-p(2s-1)})=o(|x|^{1-2s})$, because $(2s-1)p>2s$, and Proposition \ref{prop:exact} gives the limit.
\end{proof}

\begin{proposition}\label{prop:weighted-sliding}
Assume Hypotheses \ref{hyp:f} and \ref{hyp:fprime}, $p>2$ and $s\in(s(p),1)$. Let $u$ be a front of speed $c$ with $u(x)\le C_1|x|^{-q}$ for $x\le-1$, for some $q>\gamma$ and $C_1>0$, and let $v$ be a front of speed $c_v\le c$. Then $c_v=c$ and $v(\cdot+\tau^*)\equiv u$ for some $\tau^*\in\R$.
\end{proposition}

\begin{proof}
By Corollary \ref{cor:fronts}(ii), $0<c_v\le c$. Fix $\beta\in(0,\min\{q,2s-1\})$, and let $\psi\in C^\infty(\R)$ be nondecreasing, with $0<\psi\le1$ and
\begin{equation*}
\psi(x)=\begin{cases}|x|^{-\beta}, & x\le-2,\\ 1, & x\ge-1.\end{cases}
\end{equation*}
Write $\mathcal L:=\mathcal L_{c_v}$. For $x\le-4$, splitting the integral at $|x-y|=\frac{|x|}2$ gives $|(-\Delta)^s\psi(x)|\le C|x|^{-2s}$, and
\begin{equation*}
\mathcal L\psi(x)=c_v\beta|x|^{-\beta-1}-\beta(\beta+1)|x|^{-\beta-2}+(-\Delta)^s\psi(x).
\end{equation*}
The Laplacian gives a term of lower order. Since $\beta+1<2s$ and $q(p-1)>1$, there is $R_0\ge4$ with $C_1R_0^{-q}\le\theta$ such that
\begin{equation}\label{eq:weight-super}
\mathcal L\psi(x)-d\,\psi(x)>0 \qquad\text{for } x\le-R_0 \text{ and } d\le A_3\bigl(C_1|x|^{-q}\bigr)^{p-1}.
\end{equation}
For $\tau\in\R$ let $w_\tau:=v(\cdot+\tau)-u$. Since $u'\ge0$ and $c\ge c_v$,
\begin{equation}\label{eq:wtau}
\mathcal Lw_\tau=f\bigl(v(\cdot+\tau)\bigr)-f(u)+(c-c_v)u'\ge f\bigl(v(\cdot+\tau)\bigr)-f(u) \quad\text{in }\R.
\end{equation}
Since $w_\tau(0)\to-u(0)<0$ as $\tau\to-\infty$, there is $\tau_{\min}$ such that $w_\tau\not\ge0$ for $\tau\le\tau_{\min}$. Let $\tau_0:=\tau_{\min}-1$ and $\delta>0$ with $f'<0$ on $[1-\delta,1]$, and let $M\ge-1$ be such that $u\ge1-\delta$ on $[M,\infty)$ and $v\ge1-\delta$ on $[M+\tau_0,\infty)$.

We claim that if $\tau\ge\tau_0$ and $w_\tau\ge0$ on $[-R_0,M]$, then $w_\tau\ge0$ in $\R$. The function $w_\tau/\psi$ is continuous, it tends to $0$ at $+\infty$, and its lower limit at $-\infty$ is nonnegative, because $w_\tau\ge-u$ and $u/\psi\to0$ since $\beta<q$. Suppose that $m:=\inf_\R w_\tau/\psi<0$. It is attained at some $x_0\notin[-R_0,M]$. Let $z:=w_\tau-m\psi\ge0$. Then $z(x_0)=0$ and $z\not\equiv0$, because $z(x)\to-m>0$ as $x\to+\infty$, since $w_\tau\to0$ and $\psi\to1$ there, so by Lemma \ref{lem:min-point}, $\mathcal Lz(x_0)<0$. By the mean value theorem,
\begin{equation*}
f\bigl(v(x_0+\tau)\bigr)-f\bigl(u(x_0)\bigr)=d_0\,w_\tau(x_0),\qquad d_0:=f'(\xi),
\end{equation*}
for some $\xi$ between the two values. By \eqref{eq:wtau} and $w_\tau(x_0)=m\psi(x_0)$,
\begin{equation*}
\mathcal Lz(x_0)\ge d_0m\psi(x_0)-m\mathcal L\psi(x_0)=-m\bigl(\mathcal L\psi(x_0)-d_0\psi(x_0)\bigr).
\end{equation*}
If $x_0<-R_0$, then
\begin{equation*}
0<v(x_0+\tau)<u(x_0)\le C_1|x_0|^{-q}\le\theta,
\end{equation*}
so $d_0\le A_3(C_1|x_0|^{-q})^{p-1}$ by \eqref{eq:hyp-deriv-upper}, and the right-hand side is positive by \eqref{eq:weight-super}. If $x_0>M$, then $u(x_0),v(x_0+\tau)\ge1-\delta$, so $d_0<0$. Moreover $\psi'(x_0)=\psi''(x_0)=0$ and $(-\Delta)^s\psi(x_0)\ge0$, since $\psi(x_0)=\max\psi$, and again the right-hand side is positive. This contradiction proves the claim.

Since $u(M)<1$ and $v(+\infty)=1$, there is $\tau_1\ge\tau_0$ such that $w_\tau>0$ on $[-R_0,M]$ for $\tau\ge\tau_1$, hence $w_\tau\ge0$ in $\R$. Let
\begin{equation*}
\tau^*:=\inf\bigl\{\tau\in\R\mid w_{\tau'}\ge0\text{ in }\R\text{ for every }\tau'\ge\tau\bigr\}\in[\tau_{\min},\tau_1].
\end{equation*}
Then $w_{\tau^*}\ge0$. If $w_{\tau^*}>0$ in $\R$, then, since $v'$ is bounded, $w_\tau>0$ on $[-R_0,M]$ for $\tau<\tau^*$ close to $\tau^*$, and $\tau\ge\tau_0$ because $\tau^*\ge\tau_{\min}>\tau_0$. By the claim $w_\tau\ge0$ in $\R$, and since $v$ is nondecreasing, $w_{\tau'}\ge w_\tau\ge0$ for every $\tau'\ge\tau$, which contradicts the definition of $\tau^*$. Hence $w_{\tau^*}$ vanishes somewhere, and Lemma \ref{lem:touching}, with \eqref{eq:wtau}, gives $w_{\tau^*}\equiv0$. Then \eqref{eq:wtau} gives $(c-c_v)u'\equiv0$, so $c_v=c$.
\end{proof}

\begin{corollary}\label{cor:fast}
Assume Hypothesis \ref{hyp:f}, $p>2$ and $s\in(s(p),1)$. Then every front of \eqref{eq:Pc} is fast or slow. If moreover Hypothesis \ref{hyp:fprime} holds, then a fast front has speed $c^*$, every front of speed $c^*$ is a translate of it, and every front of speed $c>c^*$ is slow. In particular, for every $c>c^*$ problem \eqref{eq:Pc} has a slow front.
\end{corollary}

\begin{proof}
If a front $u$ is not slow, then $u=O(|x|^{-q})$ for some $q>\gamma$, and $u$ is fast by Lemma \ref{lem:bootstrap}. Let now $u$ be a fast front of speed $c$. Since $2s-1>\gamma$, Proposition \ref{prop:weighted-sliding} applies with $q=2s-1$. Taking as $v$ a front of speed $c^*\le c$, given by Theorem \ref{thm:existence}(i), we obtain $c=c^*$, and every front of speed $c^*$ is a translate of $u$. In particular, every front of speed $c>c^*$ is slow. By Theorem \ref{thm:all-speeds}, such fronts exist for every $c>c^*$.
\end{proof}

We now compute the tails when the reaction has an exact power behavior.

\begin{proposition}\label{prop:exact-tails}
Assume Hypothesis \ref{hyp:f}, $p>2$, $s\in[s(p),1)$ and $f(\tau)/\tau^p\to A>0$ as $\tau\to0^+$. Let $u$ be a front of speed $c$. Then $\ell:=\lim_{x\to-\infty}|x|^\gamma u(x)$ exists. If $s=s(p)$, then $\ell$ is a root of
\begin{equation*}
c\,\ell=(p-1)A\ell^p+K_s.
\end{equation*}
If $s>s(p)$, then either $\ell=0$ and $|x|^{2s-1}u(x)\to\kappa(c)$, or $\ell=(\frac c{(p-1)A})^\gamma$.
\end{proposition}

\begin{proof}
Let $I(x):=\int_{-\infty}^xf(u)$ and $E:=c\,u-I$. By \eqref{eq:integrated}, $E=u'+\mathcal Pu\ge0$. Let
\begin{equation*}
\mathcal E_\infty:=\begin{cases}K_s, & s=s(p),\\ 0, & s>s(p).\end{cases}
\end{equation*} Note that $\gamma\le2s-1$, with equality exactly when $s=s(p)$, and that $\gamma p=\gamma+1$.

We first show that $|x|^\gamma E(x)\to \mathcal E_\infty$. By the proof of Proposition \ref{prop:lower-tail}, $\liminf_{x\to-\infty}|x|^{2s-1}\mathcal Pu(x)\ge K_s$, which gives the lower bound. For the upper bound, let $\varepsilon\in(0,\frac18]$, $X<0$ and $h:=\varepsilon|X|$. By \eqref{eq:averaged-1},
\begin{equation*}
E(X)\le I(X+h)-I(X)+\frac{u(X+h)}h+\frac1h\int_X^{X+h}\mathcal Pu\,dx.
\end{equation*}
By \eqref{eq:hyp-power} and Proposition \ref{prop:upper-tail}, for $|X|$ large,
\begin{equation*}
I(X+h)-I(X)\le A_2h\,u(X+h)^p\le C\varepsilon|X|^{-\gamma}\qquad\text{and}\qquad \frac{u(X+h)}h\le C\varepsilon^{-1}|X|^{-\gamma-1},
\end{equation*}
with $C$ independent of $\varepsilon$. Using \eqref{eq:averaged-2} and letting $X\to-\infty$ and then $\varepsilon\to0$, we obtain
\begin{equation*}
\limsup_{x\to-\infty}|x|^\gamma E(x)\le \mathcal E_\infty.
\end{equation*}

Next we derive an asymptotically autonomous equation. With $t:=\log|x|$ we set
\begin{equation*}
j(t):=|x|^\gamma I(x),\qquad \mathcal E(t):=|x|^\gamma E(x),\qquad\text{so that}\qquad c|x|^\gamma u(x)=j(t)+\mathcal E(t).
\end{equation*} Since $I\le cu$, Proposition \ref{prop:upper-tail} shows that $j$ is bounded. Since $I'=f(u)$ and $\gamma+1=\gamma p$,
\begin{equation}\label{eq:j-ode}
j'(t)=\gamma j-|x|^{\gamma+1}f(u)=\gamma j-B(t)\,\bigl(j+\mathcal E\bigr)^p, \qquad B(t):=\frac{f(u)}{(cu)^p}\to Ac^{-p}.
\end{equation}
Hence $j'=\mathcal K(j)+o(1)$ as $t\to\infty$, where
\begin{equation*}
\mathcal K(\sigma):=\gamma\sigma-Ac^{-p}(\sigma+\mathcal E_\infty)^p,\qquad\sigma\ge0.
\end{equation*}
The function $\mathcal K$ is strictly concave on $[0,\infty)$, so it has at most two zeros. If $\liminf j<\limsup j$, we choose a value $\sigma$ between them with $\mathcal K(\sigma)\ne0$. Then $j$ crosses $\sigma$ in both directions at arbitrarily large times, which is impossible because $j'$ has the sign of $\mathcal K(\sigma)$ near such crossings. Thus $j$ has a limit $j_\infty$, and since $j$ is bounded, $\mathcal K(j_\infty)=0$. Therefore $\ell=\frac{j_\infty+\mathcal E_\infty}c$, and $\mathcal K(j_\infty)=0$ means
\begin{equation*}
\gamma\bigl(c\ell-\mathcal E_\infty\bigr)=A\ell^p,\qquad\text{that is,}\qquad c\ell=\mathcal E_\infty+(p-1)A\ell^p.
\end{equation*} This proves the statement if $s=s(p)$. If $s>s(p)$, then $\ell=0$ or $\ell=(\frac c{(p-1)A})^\gamma$.

Finally, let $s>s(p)$ and $\ell=0$, and put
\begin{equation*}
\omega(t):=j(t)+\mathcal E(t),\qquad \delta:=2s-1-\gamma>0,\qquad M(T):=\sup_{t\ge T}\omega(t),
\end{equation*}
so that $M(T)\to0$ as $T\to\infty$. Since $(e^{-\gamma t}j)'=-e^{-\gamma t}B\omega^p$ by \eqref{eq:j-ode}, and $j$ is bounded, integrating over $(t,\infty)$ gives
\begin{equation*}
j(t)=\int_t^\infty e^{-\gamma(r-t)}B(r)\omega(r)^p\,dr\le CM(t)^p.
\end{equation*} By \eqref{eq:averaged-2} with $\varepsilon=\frac18$, and since $(\frac87)^{2s-1}<2$, we have
\begin{equation*}
|X|^{2s-1}\,\frac1h\int_X^{X+h}\mathcal Pu\,dx\le2K_s\qquad\text{for } |X| \text{ large}.
\end{equation*}
Together with the estimate of $E$ above, with $\varepsilon=\frac18$, this gives, for $t\ge T$ and $T$ large,
\begin{equation*}
\mathcal E(t)\le CM(T-1)^p+Ce^{-T}M(T-1)+Ce^{-\delta T}.
\end{equation*}
Since $M(T)\to0$ and $p>1$, this gives, for $T$ large,
\begin{equation*}
M(T)\le\tfrac12M(T-1)+Ce^{-\delta T},
\end{equation*}
and iterating, $M(T)\le Ce^{-\eta T}$ for every $\eta<\min\{\delta,\log2\}$. Thus $u(x)\le C|x|^{-\gamma-\eta}$, and Lemma \ref{lem:bootstrap} gives $|x|^{2s-1}u\to\kappa(c)$.
\end{proof}

\begin{proof}[Proof of the limits in Theorem \ref{thm:further}(b) and of Theorem \ref{thm:further}(a)]
Parts (a)(i) and (a)(ii) are Corollary \ref{cor:fast}, and the first statement of (a)(iii) is Lemma \ref{lem:bootstrap} with $q=2s-1$. Let $f(\tau)/\tau^p\to A$. The limit in (b)(ii) is Proposition \ref{prop:exact-tails}, and it is positive by Proposition \ref{prop:lower-tail}. If $s>s(p)$, by Proposition \ref{prop:exact-tails} either $|x|^{2s-1}u(x)\to\kappa(c)$, and then $u$ is fast, or $|x|^\gamma u(x)\to(\frac c{(p-1)A})^\gamma>0$, and then $u$ is slow, since $|x|^qu(x)\to+\infty$ for every $q>\gamma$. Since no front is both fast and slow, this gives (a)(iii). For (b)(iii), dividing by $\ell$, equation \eqref{eq:root-critical} reads $c=\mathcal V(\ell)$, with
\begin{equation*}
\mathcal V(\ell):=(p-1)A\ell^{p-1}+\frac{K_s}\ell,\qquad\ell>0.
\end{equation*}
The function $\mathcal V$ is strictly convex, since $p-1>1$, and it tends to $+\infty$ as $\ell\to0^+$ and as $\ell\to\infty$. Since $K_s=\frac{(p-1)^2}pc_{1,s}$ when $s=s(p)$, by the computation in the proof of Proposition \ref{prop:critical} its minimum value is $(p-1)(pA)^{1/p}c_{1,s}^{(p-1)/p}$, and it is attained at exactly one point. This gives the number of roots. At a root both terms on the right-hand side of the equation are positive, so that $c\,\ell>K_s$ and $c\,\ell>(p-1)A\ell^p$, which are the bounds for $\ell_\pm$.
\end{proof}

\section{Dependence on the two diffusions}\label{sec:vanishing}

In this section we prove Theorem \ref{thm:further}(d). Up to now we have taken $a=b=1$. Here $a,b>0$ are arbitrary, we use the operator $\mathcal L^{a,b}_c$ of \eqref{eq:Pab}, so that $\Lc=\mathcal L^{1,1}_c$, and, for $p>2$ and $s\in[s(p),1)$, we denote by $c^*(a,b)$ the minimal speed of the fronts of $\mathcal L^{a,b}_cu=f(u)$. We first collect the results of Sections \ref{sec:prelim}--\ref{sec:speeds-tails} which we need for general coefficients. Then we compare $c^*(a,b)$ with $\max\{a^{1/2},b^{1/(2s)}\}$, and we study the limit in which the Laplacian dominates, by comparison with the local fronts.

\begin{remark}\label{rem:general-coefficients}
Let $a,b>0$. As explained after \eqref{eq:Pab}, the proofs of Sections \ref{sec:prelim}--\ref{sec:speeds-tails} apply to $\mathcal L^{a,b}_c$ once the local terms are multiplied by $a$ and the non-local terms by $b$. In particular Theorem \ref{thm:main} holds for $\mathcal L^{a,b}_c$, which defines $c^*(a,b)$. We use the following versions of these results.
\begin{enumerate}
\item[(i)] Proposition \ref{prop:Gamma-super} holds with \eqref{eq:Gamma-super} replaced by
\begin{equation*}
-a\Gamma''(x)+b(-\Delta)^s\Gamma(x)+c\,\Gamma'(x)-g\bigl(\Gamma(x)\bigr)\ge0
\end{equation*}
and with $c_\Gamma$ replaced by
\begin{equation*}
c_\Gamma(s,A,a,b):=\max\Bigl\{\frac1{2s-1}\Bigl(b\Bigl(\frac{c_{1,s}}{2s}+\frac14\Bigr)+A+1\Bigr),\ \frac{\Lambda_1^{2s}}{2s-1}\bigl(2as(2s-1)+bD_\Gamma+A\bigr)\Bigr\},
\end{equation*}
where $\Lambda_1:=\max\{\Lambda_0,8as(2s-1)\}$. Indeed, in the proof of Proposition \ref{prop:Gamma-super} the terms $2s(2s-1)|x|^{-2s-1}$ and $2s(2s-1)$, which come from $\Gamma''$, are multiplied by $a$, and the terms which come from $(-\Delta)^s\Gamma$ are multiplied by $b$. The constant $c_\Gamma(s,A,a,b)$ is nondecreasing with respect to each of $A$, $a$ and $b$, and $c_\Gamma(s,A,1,1)=c_\Gamma(s,A)$. As in \eqref{eq:ck-bound}, we obtain $c^*(a,b)\le c_\Gamma(s,\bar A,a,b)$.
\item[(ii)] Every front $u$ of $\mathcal L^{a,b}_cu=g(u)$ satisfies $c\,u\ge b\,\mathcal Pu$ and $a\,u'\le c\,u$ in $\R$, as in Corollary \ref{cor:fronts}(ii). Consequently, the conclusion of Proposition \ref{prop:speed-lower} becomes
\begin{equation*}
c\ge\Bigl(a\int_0^1\frac{g(\tau)}{\tau}\,d\tau\Bigr)^{\frac12} \qquad\text{and}\qquad c\ge\Bigl(b\,K_s\,m^{2s-1}\,\frac{\sigma_2-\sigma_1}{\sigma_1}\Bigr)^{\frac1{2s}}.
\end{equation*}
\item[(iii)] Remark \ref{rem:any-super} holds for $\mathcal L^{a,b}_c$, with $\Lc u_*\ge f(u_*)$ replaced by $\mathcal L^{a,b}_cu_*\ge f(u_*)$.
\end{enumerate}
\end{remark}

\subsection{Scaling and the size of the minimal speed}

If $u$ solves $\mathcal L^{a,b}_cu=f(u)$ and $\mu>0$, then $v(y):=u(\mu y)$ solves
\begin{equation}\label{eq:scaling}
-a\mu^{-2}v''+b\mu^{-2s}(-\Delta)^sv+c\mu^{-1}v'=f(v),
\end{equation}
because $v'(y)=\mu u'(\mu y)$, $v''(y)=\mu^2u''(\mu y)$ and $(-\Delta)^sv(y)=\mu^{2s}\bigl((-\Delta)^su\bigr)(\mu y)$. Hence $u$ is a front of speed $c$ of $\mathcal L^{a,b}_cu=f(u)$ if and only if $v$ is a front of speed $c\mu^{-1}$ of $\mathcal L^{a\mu^{-2},b\mu^{-2s}}_{c\mu^{-1}}v=f(v)$, and therefore
\begin{equation}\label{eq:speed-scaling}
c^*(a,b)=\mu\,c^*\bigl(a\mu^{-2},b\mu^{-2s}\bigr)\qquad\text{for every }\mu>0.
\end{equation}
In particular $c^*(a,b)=a^{1/2}c^*(1,ba^{-s})$.

\begin{proposition}\label{prop:scales}
Assume Hypothesis \ref{hyp:f}, $p>2$ and $s\in[s(p),1)$, and let $\mu:=\max\{a^{1/2},b^{1/(2s)}\}$. Then $C_1\mu\le c^*(a,b)\le C_2\mu$, where $C_1,C_2>0$ depend only on $s$ and $f$.
\end{proposition}

\begin{proof}
We first prove the lower bound. Let $m:=\min_{[1/3,2/3]}f$, which is positive by \eqref{eq:hyp-sign}. Remark \ref{rem:general-coefficients}(ii) with $\sigma_1=\frac13$ and $\sigma_2=\frac23$, so that $(\sigma_2-\sigma_1)/\sigma_1=1$, gives
\begin{equation*}
c^*(a,b)\ge\Bigl(\int_0^1\frac{f(\tau)}{\tau}\,d\tau\Bigr)^{\frac12}a^{\frac12}\qquad\text{and}\qquad c^*(a,b)\ge\bigl(K_s\,m^{2s-1}\bigr)^{\frac1{2s}}b^{\frac1{2s}},
\end{equation*}
and the lower bound holds with $C_1$ the smaller of the two coefficients.

We now prove the upper bound. Let $a':=a\mu^{-2}$ and $b':=b\mu^{-2s}$, so that $a',b'\in(0,1]$ by the choice of $\mu$. By Remark \ref{rem:general-coefficients}(i), applied with the coefficients $a'$ and $b'$,
\begin{equation*}
c^*(a',b')\le c_\Gamma(s,\bar A,a',b')\le c_\Gamma(s,\bar A,1,1),
\end{equation*}
where the last inequality follows from the monotonicity of $c_\Gamma(s,\bar A,a,b)$ with respect to $a$ and $b$. By \eqref{eq:speed-scaling}, $c^*(a,b)=\mu\, c^*(a',b')$, and the upper bound holds with $C_2:=c_\Gamma(s,\bar A,1,1)=c_\Gamma(s,\bar A)$, which depends only on $s$ and $f$.
\end{proof}

\subsection{Local fronts}

For $a=1$ and $b=0$ we obtain the local equation $-\phi''+c\phi'=f(\phi)$. We collect the properties of its fronts which we need. A local front of speed $c$ is a nondecreasing function $\phi\in C^2(\R)$ with $\phi(-\infty)=0$, $\phi(+\infty)=1$ and $-\phi''+c\phi'=f(\phi)$ in $\R$.

\begin{lemma}\label{lem:local-phase}
Assume Hypothesis \ref{hyp:f}. There is $c^*_{\mathrm{loc}}>0$ such that the local equation has a front of speed $c$ if and only if $c\ge c^*_{\mathrm{loc}}$, and this front is unique up to translation. For $\tilde c\ge c^*_{\mathrm{loc}}$ there is a function $\Pi_{\tilde c}\in C([0,1])\cap C^1((0,1))$, positive in $(0,1)$, with $\Pi_{\tilde c}(0)=\Pi_{\tilde c}(1)=0$, such that the front $\phi$ of speed $\tilde c$ satisfies $\phi'=\Pi_{\tilde c}(\phi)$ and
\begin{equation}\label{eq:phase}
\Pi_{\tilde c}'=\tilde c-\frac f{\Pi_{\tilde c}}\quad\text{in }(0,1).
\end{equation}
The functions $1-\phi$, $\phi'$ and $\phi''$ decay exponentially as $x\to+\infty$. If moreover $\tilde c>c^*_{\mathrm{loc}}$, then $\Pi_{\tilde c}(\tau)/\tau\to0$ as $\tau\to0^+$.
\end{lemma}

\begin{proof}
The existence of $c^*_{\mathrm{loc}}$, the uniqueness of the fronts up to translation and their description in the phase plane are classical, see \cite{AW1,AW2}, and \eqref{eq:phase} follows from $\phi''=\Pi_{\tilde c}'(\phi)\,\Pi_{\tilde c}(\phi)$. At $(1,0)$ the linearization of the equation for $1-\phi$ has the characteristic roots $\frac12(\tilde c\pm(\tilde c^2+4|f'(1)|)^{1/2})$, so $(1,0)$ is a hyperbolic saddle, $1-\phi$, $\phi'$ and $\phi''$ decay like $e^{-\vartheta(\tilde c)x}$, with
\begin{equation*}
\vartheta(\tilde c):=\frac{(\tilde c^2+4|f'(1)|)^{1/2}-\tilde c}2,
\end{equation*}
and $\Pi_{\tilde c}(\tau)=\vartheta(\tilde c)(1-\tau)+o(1-\tau)$ as $\tau\to1^-$. Note that $\vartheta$ is decreasing in $\tilde c$.

Let now $\tilde c>c^*_{\mathrm{loc}}$, and let $r:=\Pi_{\tilde c}/\tau$, so that, by \eqref{eq:phase},
\begin{equation*}
\tau r'=\tilde c-\frac{f(\tau)}{\tau r}-r\quad\text{in }(0,1).
\end{equation*}
Since $f>0$ in $(0,1)$, \eqref{eq:phase} gives $\Pi_{\tilde c}'\le\tilde c$, and since $\Pi_{\tilde c}(0)=0$, we get $0<r\le\tilde c$. By \eqref{eq:hyp-power} and $p>1$, $f(\tau)/\tau\to0$ as $\tau\to0^+$. Hence, for every fixed $\eta\in(0,\tilde c)$, we have $\tau r'>0$ at every small $\tau$ with $r(\tau)=\eta$, so that, for small $\tau$, $r$ crosses the value $\eta$ only upward as $\tau$ increases. Thus $r-\eta$ has a constant sign for small $\tau$, and $r$ has a limit $r_0\in[0,\tilde c]$ as $\tau\to0^+$. If $r_0\in(0,\tilde c)$, then $\tau r'\ge\frac{\tilde c-r_0}2$ for small $\tau$, and integrating,
\begin{equation*}
r(\tau)\le r(\tau_0)-\frac{\tilde c-r_0}2\log\frac{\tau_0}{\tau}\to-\infty \quad\text{as } \tau\to0^+,
\end{equation*}
which is impossible. Hence $r_0\in\{0,\tilde c\}$.

Suppose that $r_0=\tilde c$, and write $\Pi_*:=\Pi_{c^*_{\mathrm{loc}}}$. Since $\Pi_*'\le c^*_{\mathrm{loc}}$ and $\Pi_*(0)=0$, we have $\Pi_*(\tau)\le c^*_{\mathrm{loc}}\tau$, so that $\Pi_{\tilde c}>\Pi_*$ near $0$. On the other hand, $\vartheta(\tilde c)<\vartheta(c^*_{\mathrm{loc}})$ gives $\Pi_{\tilde c}<\Pi_*$ near $1$. Hence the difference $\Pi_{\tilde c}-\Pi_*$ changes from positive to negative values in $(0,1)$, and it vanishes at a point where its derivative is nonpositive. This is impossible, because at every point where the two functions coincide, \eqref{eq:phase} gives
\begin{equation*}
\bigl(\Pi_{\tilde c}-\Pi_*\bigr)'=\tilde c-c^*_{\mathrm{loc}}>0.
\end{equation*}
Therefore $r_0=0$.
\end{proof}

\begin{lemma}\label{lem:local-tail}
Assume Hypothesis \ref{hyp:f}, and let $\phi$ be a local front of speed $\tilde c>c^*_{\mathrm{loc}}$. Then there are $k,C>0$ such that
\begin{equation*}
k|x|^{-\gamma-1}\le\phi'(x)\le C|x|^{-\gamma-1}\qquad\text{and}\qquad|\phi''(x)|\le C|x|^{-\gamma-1},\qquad x\le-1.
\end{equation*}
\end{lemma}

\begin{proof}
Let $\Pi:=\Pi_{\tilde c}$. We first show that
\begin{equation}\label{eq:P-two-sided}
\sigma_-\tau^p\le \Pi(\tau)\le\sigma_+\tau^p\quad\text{near } 0,\qquad\text{where}\quad \sigma_-:=\frac{A_1}{2\tilde c},\quad \sigma_+:=\frac{2^{p+1}A_2}{\tilde c}.
\end{equation}

We prove the upper bound. By Lemma \ref{lem:local-phase}, $\Pi(\tau)/\tau\to0$ as $\tau\to0^+$. Let $\tau_1\in(0,\frac\theta2)$ be so small that $\Pi(\tau)<\frac{\tilde c}4\tau$ on $(0,2\tau_1]$, and suppose that $\Pi(\tau_1)\ge\sigma_+\tau_1^p$. For $\tau\in[\tau_1,2\tau_1]$ we have $f(\tau)\le A_2(2\tau_1)^p=\frac{\tilde c}2\sigma_+\tau_1^p$, so that, at every such $\tau$ with $\Pi(\tau)\ge\sigma_+\tau_1^p$, \eqref{eq:phase} gives $\Pi'(\tau)=\tilde c-\frac{f(\tau)}{\Pi(\tau)}\ge\frac{\tilde c}2>0$. Hence $\Pi\ge\sigma_+\tau_1^p$ on $[\tau_1,2\tau_1]$, and integrating, $\Pi(2\tau_1)\ge\Pi(\tau_1)+\frac{\tilde c}2\tau_1>\frac{\tilde c}4\,2\tau_1$, a contradiction. Hence $\Pi(\tau)<\sigma_+\tau^p$ for every small $\tau>0$.

We prove the lower bound. Let $\tau_*\in(0,\theta)$ be such that $\tau_*+\sigma_-\tau_*^p/\tilde c<\theta$, and suppose that $\Pi(\tau_3)<\sigma_-\tau_3^p$ at some $\tau_3\in(0,\tau_*)$. At every $\tau\in(0,\theta)$ with $\Pi(\tau)<\sigma_-\tau^p$, \eqref{eq:hyp-power} gives $\Pi(\tau)<\frac{f(\tau)}{2\tilde c}$, and \eqref{eq:phase} gives $\Pi'(\tau)<\tilde c-2\tilde c=-\tilde c$. Since $\Pi$ then decreases while $\sigma_-\tau^p$ increases, the inequality $\Pi<\sigma_-\tau^p$ is preserved for larger $\tau$ in $(0,\theta)$, and $\Pi$ vanishes before $\tau_3+\Pi(\tau_3)/\tilde c\le\tau_*+\sigma_-\tau_*^p/\tilde c<\theta$. This is impossible, because $\Pi>0$ in $(0,1)$, and \eqref{eq:P-two-sided} is proved.

Next we estimate $\phi$ and its derivatives. Since $\phi'=\Pi(\phi)$, \eqref{eq:P-two-sided} gives, for $x$ close to $-\infty$,
\begin{equation*}
\sigma_-\phi^p\le\phi'\le\sigma_+\phi^p,\qquad\text{that is,}\qquad (p-1)\sigma_-\le-\bigl(\phi^{1-p}\bigr)'\le(p-1)\sigma_+.
\end{equation*}
Integrating, $\phi^{1-p}(x)$ lies between two positive multiples of $|x|$ for $x$ close to $-\infty$, so that $\phi$ lies between two positive multiples of $|x|^{-\gamma}$, and $\phi'$ between two positive multiples of $|x|^{-\gamma p}=|x|^{-\gamma-1}$. Since $\phi''=\tilde c\phi'-f(\phi)$ and $0\le f(\phi)\le A_2\phi^p$ near $-\infty$, also $|\phi''|\le C|x|^{-\gamma-1}$ there. On a compact interval $[-X,-1]$ the bounds follow from the continuity of $\phi''$ and the positivity of $\phi'$.
\end{proof}

\subsection{The limit in which the Laplacian dominates}

\begin{proof}[Proof of Theorem \ref{thm:further}(d)]
The two-sided bound is Proposition \ref{prop:scales}. Since $a^{-1/2}c^*(a,b)=c^*(1,ba^{-s})$ by \eqref{eq:speed-scaling}, it remains to show that $c^*(1,b)\to c^*_{\mathrm{loc}}$ as $b\to0^+$, and we write $\mathcal L^b_c:=\mathcal L^{1,b}_c$ and $c^*(b):=c^*(1,b)$.

We first prove that $\limsup_{b\to0}c^*(b)\le c^*_{\mathrm{loc}}$. Let $c>\tilde c>c^*_{\mathrm{loc}}$ and let $\phi$ be a local front of speed $\tilde c$. Then
\begin{equation*}
\mathcal L^b_c\phi-f(\phi)=(c-\tilde c)\phi'+b(-\Delta)^s\phi,
\end{equation*}
and we show that the right-hand side is nonnegative for $b$ small. Let $x\le-4$, and write
\begin{equation*}
(-\Delta)^s\phi(x)=\frac{c_{1,s}}2\int_\R\frac{2\phi(x)-\phi(x+z)-\phi(x-z)}{|z|^{1+2s}}\,dz.
\end{equation*}
We use the bounds of Lemma \ref{lem:local-tail}, and that $|y|\ge\frac{|x|}2$ for $y\le\frac x2$. For $|z|<1$, the numerator is bounded by $z^2\sup_{[x-1,x+1]}|\phi''|\le Cz^2|x|^{-\gamma-1}$. For $1\le|z|\le\frac{|x|}2$, since $\phi$ is nondecreasing, the numerator is at least $-(\phi(x+|z|)-\phi(x))\ge-|z|\sup_{[x,x/2]}\phi'\ge-C|z||x|^{-\gamma-1}$, and $\int_{\{|z|\ge1\}}|z|^{-2s}dz<\infty$ because $2s>1$. For $|z|>\frac{|x|}2$, the numerator is at least $-2$. Hence, since $\gamma+1=2s(p)\le2s$,
\begin{equation*}
(-\Delta)^s\phi(x)\ge-C|x|^{-\gamma-1}-C|x|^{-2s}\ge-C|x|^{-\gamma-1}\qquad\text{and}\qquad\phi'(x)\ge k|x|^{-\gamma-1},\qquad x\le-4.
\end{equation*}
Therefore the right-hand side is nonnegative for $x\le-4$ if $bC\le(c-\tilde c)k$.

Let now $x>0$, and let $\delta:=\frac{1-\phi(0)}2$. By Lemma \ref{lem:local-phase}, there is $C>0$ such that
\begin{equation*}
1-\phi(x)\le Ce^{-\vartheta(\tilde c)x}\qquad\text{and}\qquad|\phi''(x)|\le Ce^{-\vartheta(\tilde c)x},\qquad x>0.
\end{equation*} For $x$ large, $\phi(x)\ge1-\delta$, so that $\phi(x)-\phi(y)\ge\delta$ for $y\le0$, and $\phi(x)-\phi(y)\ge0$ for $0<y<x$. The contribution of $\{|x-y|<1\}$ is bounded by $C\sup_{[x-1,x+1]}|\phi''|$, and the contribution of $\{y>x+1\}$ by $C(1-\phi(x))$. Hence
\begin{equation*}
(-\Delta)^s\phi(x)\ge c_{1,s}\,\delta\int_{-\infty}^0(x-y)^{-1-2s}dy-Ce^{-\vartheta(\tilde c)x}=\frac{c_{1,s}\delta}{2s}x^{-2s}-Ce^{-\vartheta(\tilde c)x}>0
\end{equation*}
for $x$ large. On the remaining compact interval, $\phi'$ has a positive lower bound and $(-\Delta)^s\phi$ is bounded. Hence there is $b_0>0$ such that $\mathcal L^b_c\phi\ge f(\phi)$ in $\R$ for $b\in(0,b_0]$. Moreover $\phi$ is of class $C^2$, uniformly continuous, increasing, with values in $(0,1)$ and limits $0$ and $1$. By Remark \ref{rem:general-coefficients}(iii), that is, by Remark \ref{rem:any-super} applied with the coefficients $1$ and $b$, there is a front of $\mathcal L^b_cu=f(u)$, so $c^*(b)\le c$. Since $c>c^*_{\mathrm{loc}}$ is arbitrary, $\limsup_{b\to0}c^*(b)\le c^*_{\mathrm{loc}}$.

We now prove that $\liminf_{b\to0}c^*(b)\ge c^*_{\mathrm{loc}}$. Let $b_n\in(0,1]$ with $b_n\to0$ and $c_n:=c^*(b_n)\to c_\infty$, which is possible because $c^*(b_n)\le C_2$ by Proposition \ref{prop:scales}, and let $u_n$ be a front of $\mathcal L^{b_n}_{c_n}u=f(u)$ with $u_n(0)=\frac12$. By Remark \ref{rem:general-coefficients}(ii) with $a=1$, $0<u_n'\le c_nu_n\le c_n$, so the functions $u_n$ are uniformly Lipschitz, and, up to a subsequence, they converge locally uniformly to a nondecreasing Lipschitz function $u$ with $u(0)=\frac12$ and values in $[0,1]$. For $\eta\in C^\infty_c(\R)$, by Lemma \ref{lem:consistency},
\begin{equation*}
-\int_\R u_n\eta''\,dx+b_n\frac{c_{1,s}}2\iint_{\R\times\R}\frac{(u_n(x)-u_n(y))(\eta(x)-\eta(y))}{|x-y|^{1+2s}}\,dx\,dy-c_n\int_\R u_n\eta'\,dx=\int_\R f(u_n)\eta\,dx.
\end{equation*}
The double integral is bounded independently of $n$, by the Lipschitz bound for $|x-y|<1$ and by $0\le u_n\le1$ for $|x-y|\ge1$, so its product with $b_n$ tends to $0$. Hence $-u''+c_\infty u'=f(u)$ in the sense of distributions. Since the right-hand side of $u''=c_\infty u'-f(u)$ is bounded, $u'$ is Lipschitz, then $u''$ is continuous, and $u$ is a classical solution. The translates $u(\cdot+m)$ converge in $C^1_{\mathrm{loc}}(\R)$ to the constants $u(\pm\infty)$ as $m\to\pm\infty$, and the equation gives $f(u(\pm\infty))=0$. Since $u(-\infty)\le\frac12\le u(+\infty)$, $u$ is a local front of speed $c_\infty$, and Lemma \ref{lem:local-phase} gives $c_\infty\ge c^*_{\mathrm{loc}}$.
\end{proof}

The proof also shows the convergence of the fronts. If $b_n\to0$, $c_n\to c_\infty$ and $u_n$ are fronts of $\mathcal L^{b_n}_{c_n}u=f(u)$ with $u_n(0)=\frac12$, then $u_n$ converges to the local front of speed $c_\infty$ with the same normalization, which is unique, and the convergence is uniform in $\R$, because these functions are monotone and the limit is continuous, with the same limits at $\pm\infty$.

\subsection{The model nonlinearity}

\begin{proof}[Proof of Corollary \ref{cor:model}]
We first check the hypotheses. Since $p>1$, we have $f\in C^1(\R)$, $f>0$ in $(0,1)$, $f(0)=f(1)=0$ and $f'(1)=-1$. For $\tau\in(0,1)$,
\begin{equation*}
f'(\tau)=\tau^{p-1}\bigl(p-(p+1)\tau\bigr),
\end{equation*}
so that, with $\tau_p:=\frac p{p+1}$, the function $f$ is increasing on $[0,\tau_p]$ and $f'(\tau)\le p\tau^{p-1}$ in $(0,1)$. For $\theta\in(0,\tau_p)$ we have $(1-\theta)\tau^p\le f(\tau)\le\tau^p$ on $[0,\theta]$. Thus Hypothesis \ref{hyp:f} holds with $A_1:=1-\theta$ and $A_2:=1$, Hypothesis \ref{hyp:fprime} holds with $A_3:=p$, and $f(\tau)/\tau^p\to1$.

We prove (i). By Proposition \ref{prop:speed-lower} with $g=f$, applied to a front of speed $c^*$,
\begin{equation*}
(c^*)^2\ge\int_0^1\tau^{p-1}(1-\tau)\,d\tau=\frac1p-\frac1{p+1}=\frac1{p(p+1)}.
\end{equation*}
For the second bound we take $\sigma_1:=\frac{\tau_p}2$ and $\sigma_2:=\tau_p$ in \eqref{eq:speed-kernel}, so that $(\sigma_2-\sigma_1)/\sigma_1=1$. Since $f$ is increasing on $[0,\tau_p]$,
\begin{equation*}
\min_{[\sigma_1,\sigma_2]}f=f\Bigl(\frac p{2(p+1)}\Bigr)=\Bigl(\frac p{2(p+1)}\Bigr)^p\,\frac{p+2}{2(p+1)}=m_p.
\end{equation*}
The first bound also holds for $c^*_{\mathrm{loc}}$. Let $\varphi$ be a front of speed $c^*_{\mathrm{loc}}$ of the local equation given by Lemma \ref{lem:local-phase}, so that $\varphi'=\Pi_{c^*_{\mathrm{loc}}}(\varphi)>0$ and $\varphi'(\pm\infty)=0$. Integrating $-\varphi''+c^*_{\mathrm{loc}}\varphi'=f(\varphi)$ over $(-\infty,x)$ gives $c^*_{\mathrm{loc}}\varphi-\varphi'=\int_{-\infty}^xf(\varphi)\ge0$ and $c^*_{\mathrm{loc}}=\int_\R f(\varphi)$, so that $\varphi'\le c^*_{\mathrm{loc}}\varphi$, and the change of variables $\tau=\varphi(x)$ gives $c^*_{\mathrm{loc}}\ge(p(p+1))^{-1/2}$.

Parts (ii) and (iii) are Theorem \ref{thm:further}(b) and (a) with $A=1$ and $A_3=p$.
\end{proof}

\section{Open problems}\label{sec:final}\label{sec:open}

We finish with some properties of fronts which are not covered by our results.

The uniqueness up to translation is known only for the fast fronts. For the other fronts, the weighted sliding argument of Proposition \ref{prop:weighted-sliding} does not apply. When $f'>0$ near $0$, the linearized operator $\Lc-f'(u)$ has a negative zeroth order coefficient on the left tail, and a weight as in Proposition \ref{prop:weighted-sliding} must decay more slowly than the front. The uniqueness of the slow fronts, and of the fronts for $s=s(p)$, remains open, although, when $f(\tau)/\tau^p$ has a limit at $0$, the leading term of the tail is the same for all the slow fronts of the same speed, by Theorem \ref{thm:further}(a)(iii).

For $s>s(p)$ we do not know whether the front of speed $c^*$ is fast, as the rapid decay of the local front of minimal speed would suggest. This question is also open for $(-\Delta)^s$, see \cite[Remark~5.4(a)]{FQ}. We also do not know whether the bound for $c^*$ in Theorem \ref{thm:further}(b) is an equality, nor, at $s=s(p)$, which root is taken by the fronts of each speed. The barrier $\Gamma$ does not give the bound $u(x)\le C|x|^{-(2s-1)}$ for the front of speed $c^*$, because it cannot be placed above a front with a slower tail.

Concerning the two diffusions, we expect that the lower limit of $b^{-1/(2s)}c^*(a,b)$ as $ba^{-s}\to\infty$ is at least the minimal speed of $(-\Delta)^s$, which is attained by \cite[Proposition~2.1]{FQ} under the hypotheses there, but this requires estimates which are uniform in the coefficient of $-u''$, and we do not prove it. The upper limit would follow from a bound $|\psi''|\le C\psi'$ for the fractional fronts $\psi$, which we do not prove. We also do not know the rate of the convergence $c^*(1,b)\to c^*_{\mathrm{loc}}$ as $b\to0$, or whether $c^*(a,b)$ is monotone in $a$ or in $b$. The constant $k$ in Lemma \ref{lem:local-tail} degenerates as $\tilde c\to c^*_{\mathrm{loc}}$, so that our proof gives no explicit rate.

\subsection*{Acknowledgments}
B.~Barrios and A.~Quaas were partially supported by the project \emph{An\'alisis de Fourier y Ecuaciones no locales en Derivadas Parciales}, grant PID2023-148028NB-I00, funded by MICIU/AEI/10.13039/501100011033 and by ERDF/EU.
B.~Pichucho was supported by ANID through the National Doctoral Scholarship No.~21220159 and by the PIIC program of the Direcci\'on de Postgrado y Programas, Universidad T\'ecnica Federico Santa Mar\'ia, No.~059/2025. A.~Quaas was partially supported by FONDECYT grant 1231585.


\begin{thebibliography}{99}

\bibitem{AC} M. Alfaro and J. Coville, \emph{Propagation phenomena in monostable integro-differential equations: acceleration or not?}, J. Differential Equations \textbf{263} (2017), 5727--5758.

\bibitem{AW1} D. G. Aronson and H. F. Weinberger, \emph{Multidimensional nonlinear diffusion arising in population genetics}, Adv. Math. \textbf{30} (1978), 33--76.

\bibitem{AW2} D. G. Aronson and H. F. Weinberger, \emph{Nonlinear diffusion in population genetics, combustion, and nerve pulse propagation}, in: Partial Differential Equations and Related Topics, Lecture Notes in Math. \textbf{446}, Springer, Berlin, 1975, 5--49.

\bibitem{BPQ} B. Barrios, B. Pichucho and A. Quaas, \emph{Propagation in the Fisher-KPP equation with mixed operator}, Z. Angew. Math. Phys., to appear, arXiv:2508.21151.

\bibitem{BH02} H. Berestycki and F. Hamel, \emph{Front propagation in periodic excitable media}, Comm. Pure Appl. Math. \textbf{55} (2002), 949--1032.

\bibitem{BHN05} H. Berestycki, F. Hamel and N. Nadirashvili, \emph{The speed of propagation for KPP type problems. I. Periodic framework}, J. Eur. Math. Soc. \textbf{7} (2005), 173--213.

\bibitem{BLL} H. Berestycki, B. Larrouturou and P.-L. Lions, \emph{Multi-dimensional travelling-wave solutions of a flame propagation model}, Arch. Rational Mech. Anal. \textbf{111} (1990), 33--49.

\bibitem{BN91} H. Berestycki and L. Nirenberg, \emph{On the method of moving planes and the sliding method}, Bol. Soc. Brasil. Mat. \textbf{22} (1991), 1--37.

\bibitem{BN} H. Berestycki and L. Nirenberg, \emph{Travelling fronts in cylinders}, Ann. Inst. H. Poincar\'e Anal. Non Lin\'eaire \textbf{9} (1992), 497--572.

\bibitem{BDVV1} S. Biagi, S. Dipierro, E. Valdinoci and E. Vecchi, \emph{Mixed local and nonlocal elliptic operators: regularity and maximum principles}, Comm. Partial Differential Equations \textbf{47} (2022), 585--629.

\bibitem{BDVV2} S. Biagi, S. Dipierro, E. Valdinoci and E. Vecchi, \emph{A Faber-Krahn inequality for mixed local and nonlocal operators}, J. Anal. Math. \textbf{150} (2023), 405--448.

\bibitem{BPV} S. Biagi, F. Punzo and E. Vecchi, \emph{Global solutions to semilinear parabolic equations driven by mixed local-nonlocal operators}, Bull. Lond. Math. Soc. \textbf{57} (2025), 265--284.

\bibitem{BC} E. Bouin and J. Coville, \emph{Travelling waves in nonlocal reaction-dispersion equations with diffuse L\'evy measures}, preprint, arXiv:2503.20381 (2025).

\bibitem{BCL} E. Bouin, J. Coville and G. Legendre, \emph{Sharp exponent of acceleration in general non-local equations with a weak Allee effect}, Ann. Fac. Sci. Toulouse Math. (6) \textbf{34} (2025), 1475--1540.

\bibitem{Brezis} H. Brezis, \emph{Functional Analysis, Sobolev Spaces and Partial Differential Equations}, Universitext, Springer, New York, 2011.

\bibitem{CR} X. Cabr\'e and J.-M. Roquejoffre, \emph{The influence of fractional diffusion in Fisher-KPP equations}, Comm. Math. Phys. \textbf{320} (2013), 679--722.

\bibitem{CC} J. Carr and A. Chmaj, \emph{Uniqueness of travelling waves for nonlocal monostable equations}, Proc. Amer. Math. Soc. \textbf{132} (2004), 2433--2439.

\bibitem{Coville} J. Coville, \emph{On uniqueness and monotonicity of solutions of non-local reaction diffusion equation}, Ann. Mat. Pura Appl. \textbf{185} (2006), 461--485.

\bibitem{CovilleThesis} J. Coville, \emph{\'Equation de r\'eaction diffusion non-locale}, PhD thesis, Universit\'e Pierre et Marie Curie (Paris VI), 2003. HAL: tel-00004313.

\bibitem{CD} J. Coville and L. Dupaigne, \emph{On a non-local equation arising in population dynamics}, Proc. Roy. Soc. Edinburgh Sect. A \textbf{137} (2007), 727--755.

\bibitem{CDM} J. Coville, J. D\'avila and S. Mart\'inez, \emph{Nonlocal anisotropic dispersal with monostable nonlinearity}, J. Differential Equations \textbf{244} (2008), 3080--3118.

\bibitem{CGZ} J. Coville, C. Gui and M. Zhao, \emph{Propagation acceleration in reaction diffusion equations with anomalous diffusions}, Nonlinearity \textbf{34} (2021), 1544--1576.

\bibitem{CEF} C. Cowan, M. El Smaily and P. A. Feulefack, \emph{The principal eigenvalue of a mixed local and nonlocal operator with drift}, J. Differential Equations \textbf{441} (2025), Paper No.~113480.

\bibitem{DPV} E. Di Nezza, G. Palatucci and E. Valdinoci, \emph{Hitchhiker's guide to the fractional Sobolev spaces}, Bull. Sci. Math. \textbf{136} (2012), 521--573.

\bibitem{DSVZ} S. Dipierro, X. Su, E. Valdinoci and J. Zhang, \emph{Qualitative properties of positive solutions of a mixed order nonlinear Schr\"odinger equation}, Discrete Contin. Dyn. Syst. \textbf{45} (2025), 1948--2000.

\bibitem{DV} S. Dipierro and E. Valdinoci, \emph{Description of an ecological niche for a mixed local/nonlocal dispersal: an evolution equation and a new Neumann condition arising from the superposition of Brownian and L\'evy processes}, Phys. A \textbf{575} (2021), 126052.

\bibitem{Ferrari} F. Ferrari, \emph{Weyl and Marchaud derivatives: a forgotten history}, Mathematics \textbf{6} (2018), no.~1, Paper No.~6.

\bibitem{Fisher} R. A. Fisher, \emph{The wave of advance of advantageous genes}, Ann. Eugenics \textbf{7} (1937), 355--369.

\bibitem{FQ} J. Fuentealba and A. Quaas, \emph{Traveling fronts for the generalized Fisher-KPP equation with non-local diffusion}, preprint, arXiv:2104.12830v2 (2026).

\bibitem{FQa} J. Fuentealba and A. Quaas, \emph{Traveling fronts for the generalized Fisher-KPP equation with nonlocal diffusion}, preprint, arXiv:2104.12830v1 (2021).

\bibitem{GH} C. Gui and T. Huan, \emph{Traveling wave solutions to some reaction diffusion equations with fractional Laplacians}, Calc. Var. Partial Differential Equations \textbf{54} (2015), 251--273.

\bibitem{KPP} A. N. Kolmogorov, I. G. Petrovsky and N. S. Piskunov, \emph{\'Etude de l'\'equation de la diffusion avec croissance de la quantit\'e de mati\`ere et son application \`a un probl\`eme biologique}, Bull. Univ. \'Etat Moscou, S\'er. Int. A \textbf{1} (1937), 1--25.

\bibitem{Marchaud} A. Marchaud, \emph{Sur les d\'eriv\'ees et sur les diff\'erences des fonctions de variables r\'eelles}, J. Math. Pures Appl. (9) \textbf{6} (1927), 337--425.

\bibitem{MRS} A. Mellet, J.-M. Roquejoffre and Y. Sire, \emph{Existence and asymptotics of fronts in non local combustion models}, Commun. Math. Sci. \textbf{12} (2014), 1--11.

\bibitem{SKM} S. G. Samko, A. A. Kilbas and O. I. Marichev, \emph{Fractional Integrals and Derivatives. Theory and Applications}, Gordon and Breach, Yverdon, 1993.

\bibitem{SV} R. Song and Z. Vondra\v cek, \emph{Parabolic Harnack inequality for the mixture of Brownian motion and stable process}, Tohoku Math. J. \textbf{59} (2007), 1--19.

\bibitem{SVWZ1} X. Su, E. Valdinoci, Y. Wei and J. Zhang, \emph{Regularity results for solutions of mixed local and nonlocal elliptic equations}, Math. Z. \textbf{302} (2022), 1855--1878.

\bibitem{SVWZ2} X. Su, E. Valdinoci, Y. Wei and J. Zhang, \emph{On some regularity properties of mixed local and nonlocal elliptic equations}, J. Differential Equations \textbf{416} (2025), 576--613.

\end{thebibliography}
\end{document}